\documentclass[11pt,reqno]{amsart}
\usepackage[margin=1.05in]{geometry}
\usepackage{amsmath,amssymb,amsthm,mathrsfs}
\usepackage{enumitem}
\usepackage{booktabs}
\usepackage{array}
\usepackage[colorlinks=true,linkcolor=blue,citecolor=blue,urlcolor=blue]{hyperref}

\theoremstyle{plain}
\newtheorem{theorem}{Theorem}[section]
\newtheorem{mainthm}{Theorem}

\newtheorem{proposition}[theorem]{Proposition}
\newtheorem{lemma}[theorem]{Lemma}
\newtheorem{corollary}[theorem]{Corollary}

\theoremstyle{definition}
\newtheorem{definition}[theorem]{Definition}
\newtheorem{example}[theorem]{Example}
\newtheorem{remark}[theorem]{Remark}

\newcommand{\C}{\mathbb{C}}
\newcommand{\R}{\mathbb{R}}
\newcommand{\Z}{\mathbb{Z}}
\newcommand{\N}{\mathbb{N}}
\renewcommand{\P}{\mathbb{P}}
\newcommand{\Iop}{\mathcal{I}}
\newcommand{\adds}{\boxplus}
\newcommand{\muls}{\boxtimes}
\newcommand{\conv}{\boxdot}
\newcommand{\mfq}{\mathfrak{q}}
\newcommand{\ffrac}[2]{#1^{\underline{#2}}}
\DeclareMathOperator{\Span}{span}
\DeclareMathOperator{\End}{End}
\DeclareMathOperator{\spec}{spec}
\DeclareMathOperator{\mesh}{mesh}
\DeclareMathOperator{\lmesh}{lmesh}
\DeclareMathOperator{\ee}{e}
\DeclareMathOperator{\Nil}{Nil}

\newcommand*\pFq[5]{%
 {\ }_{#1}{F}_{#2}{\left(\genfrac..{0pt}{}{#3}{#4};#5\right)}%
}
\newcommand*\pQq[6]{%
 {\ }_{#1}{\phi}_{#2}{\left(\genfrac..{0pt}{}{#3}{#4};#5,#6\right)}%
}
\newcommand{\qraising}[3]{\left(#1;#2\right)_{#3}}

\numberwithin{equation}{section}

\begin{document}
\title[Polynomial convolutions from cyclic operators]{Finite free polynomial convolutions from cyclic operators}

\author[A. Mart\'{\i}nez-Finkelshtein]{Andrei Mart\'{\i}nez-Finkelshtein$^{*}$}
\thanks{$^{*}$Corresponding author.}

\address[AMF]{Department of Mathematics, Baylor University, TX, USA, and Department of Mathematics, University of Almer\'{\i}a, Spain}

\email{a\_martinez-finkelshtein@baylor.edu}

\author[R.~Morales]{Rafael Morales}

\address[RM]{School of Mathematics and Statistics, The University of Melbourne, Australia}

\email{rafael.moralesjimenez@unimelb.edu.au}

\author[D.~Perales]{Daniel Perales}

\address[DP]{School of Mathematics and Statistical Sciences, University of Texas Rio Grande Valley, TX, USA}

\email{daniel.peralesanaya@utrgv.edu}

\author[T.~Wolfs]{Thomas Wolfs}

\address[TW]{Department of Mathematics, KTH, Sweden}

\email{wolfs@kth.se}



\begin{abstract}
We develop a general theory of convolutions of polynomials that places the finite free additive and multiplicative convolutions, together with their rectangular, $\mathfrak{q}$-, finite difference, hypergeometric, and classical differential-operator variants, in a single framework. It also leads to several new convolutions, including those that naturally involve Jacobi, Laguerre, and Hermite polynomials. The basic object is a cyclic pair $(D,e)$, consisting of a linear operator on the polynomials of degree at most $n$ and a cyclic vector. Every polynomial has a unique representation $p=\hat p(D)e$, and multiplication of the symbols defines a convolution
\[
p\boxdot q=(\hat p\hat q)(D)e.
\]
We also prove a converse: every commutative, associative, bilinear product with an identity and a generator arises from such a cyclic pair.

This correspondence yields several complementary classifications. Up to algebra isomorphism, these convolution products are determined entirely by the eigenvalue multiplicities of $D$; their intertwining classes are governed by the characteristic polynomial of $D$; and, for a fixed operator, changes of the convolution identity are described by its commutant. In particular, the principal convolutions above 
realize only two extreme algebraic types: the additive type, corresponding to a single eigenvalue, and the multiplicative type, corresponding to a simple spectrum, with arbitrary spectral multiplicities interpolating between them.

The common framework lets us derive a variety of properties of all such convolutions at once. In particular, for cyclic operators preserving the polynomial flag, we also obtain a general degree-lowering principle: convolution with the identity in the preceding degree is precisely the natural lowering operator $D-\lambda_n I$, and this operator is a homomorphism between the convolutions in consecutive degrees. This simultaneously generalizes the differential, polar-differential, finite difference, and related identities associated with the classical finite convolutions.

Finally, we construct a hybrid finite transform for arbitrary spectral multiplicities. It linearizes the
convolutions in this framework and recovers the known finite $S$- and $R$-transforms as the two extreme cases.
Thus the algebraic classification of finite convolutions, their degree-lowering relations, and the transforms that linearize them are all governed by the same spectral data.
\end{abstract}

\maketitle

\tableofcontents

\section{Introduction}\label{sec:intro}

The finite free additive and multiplicative convolutions of polynomials, denoted by $\adds_n$ and $\muls_n$, occupy an unusual position between classical analysis, algebra, and free probability. Their origins go back to the work of Walsh and Szeg\H{o} \cite{Szego1922, Walsh1922}, while their modern interpretation arose from the realization in \cite{MSS} that they describe expected characteristic polynomials of sums and products of randomly rotated matrices. This interpretation made them finite-dimensional counterparts of the free additive and multiplicative convolution and initiated the study of a considerably larger family of related operations. Among these are rectangular finite free convolutions, $\mfq$-deformations, finite difference versions, finite $R$- and $S$-transforms and finite free cumulants, hypergeometric convolutions, and convolutions associated with classical differential operators \cite{AF, AFPU, AP, Gri, gribinski2022rectangular, LR, Ma21, MFMPq}. Despite their different origins and formulas, these constructions share a striking amount of structure. Their coefficient formulas have closely related forms; differential, difference, or polar-differential operators interact naturally with convolution; convolutions in successive degrees are connected by canonical lowering maps; and their finite transforms display an apparent dichotomy between additive $R$-type and multiplicative $S$-type coordinates. In many examples these parallels have been established separately, using the particular form of the convolution under consideration.

The purpose of this paper is to show that these phenomena have a common source. More precisely, we give a structural theory and classification of a broad class of finite polynomial convolutions that contains the standard finite free examples and their principal variants. The same spectral data simultaneously determine the convolution algebra, its kernel realization, the relations between successive degrees, and the finite transforms that linearize it.

The basic construction is elementary. Let
\[
\P_n:=\C[x]_{\le n},
\]
let $D\in\End(\P_n)$, and suppose that $e_n\in\P_n$ is cyclic for $D$, that is,
\[
e_n,De_n,\ldots,D^ne_n
\]
form a basis of $\P_n$. Every polynomial $p\in\P_n$ then has a unique representation
\[
p=\hat p(D)e_n,
\]
where $\hat p$ is a polynomial of degree at most $n$, which we call the \emph{symbol} of $p$. Multiplication of symbols induces a convolution
\begin{equation}\label{eq:introconv}
	p\conv_{D,e_n}q := (\hat p\hat q)(D)e_n.
\end{equation}
If $\omega$ is the characteristic polynomial of $D$, then $D$ is cyclic precisely when its minimal polynomial is also $\omega$, and the symbol map identifies
\[
(\P_n,\conv_{D,e_n}) \cong \C[z]/(\omega).
\]
Thus finite polynomial convolution is, at its most basic level, multiplication in a one-generator finite-dimensional algebra written in polynomial coordinates.

This simple observation already contains the two motivating examples. For
\[
D=\partial_x,\qquad e_n=x^n,
\]
formula~\eqref{eq:introconv} is the finite free additive convolution $\adds_n$. For
\[
D=x\partial_x,\qquad e_n=(x-1)^n,
\]
it is the Schur--Szeg\H{o}, or finite free multiplicative, convolution $\muls_n$. The rectangular convolution is obtained from the rectangular derivative
\[
D=x\partial_x^2+(\beta+1)\partial_x,
\]
and difference, $\mfq$-difference, hypergeometric, Jacobi, Laguerre, and Hermite operators lead to further examples developed below.

The point of the paper, however, is not merely that many known convolutions can be produced by the same formula. The construction is universal: every commutative, associative, bilinear product on $\P_n$ with an identity and a generator arises from a cyclic pair. Once this is recognized, the various similarities among finite convolutions become consequences of elementary spectral structure rather than coincidences between individual formulas.

There are several complementary levels to this structure.

First, the convolution algebra is classified by the multiplicities of the eigenvalues of $D$. If
\begin{equation}\label{eq:intronodal}
	\omega(z) = \prod_{k=0}^{r}(z-\alpha_k)^{m_k}, \qquad \sum_{k=0}^{r}m_k=n+1,
\end{equation}
then the Chinese remainder theorem gives
\begin{equation}\label{eq:introCRT}
	(\P_n,\conv_{D,e_n}) \cong \bigoplus_{k=0}^{r}\C[u]/(u^{m_k}).
\end{equation}
Consequently its isomorphism class depends only on the spectral multiplicity partition
\[
(m_0,\ldots,m_r),
\]
and not on the actual locations of the nodes $\alpha_k$.

Second, keeping more of the operator structure leads to finer notions of equivalence. Intertwining is governed by the nodal polynomial $\omega$, while for a fixed operator the freedom to change the identity is controlled by its commutant. This distinguishes algebraic isomorphism, equivalence through the operator, and the more rigid relation obtained by changing only the cyclic vector. We call the last operation a \emph{twist}. These distinctions become especially important when one studies zeros, since polynomial geometry is not preserved by an arbitrary algebra isomorphism.

Third, the cyclic construction has a natural analytic realization in terms of eigenfunction kernels. If
\[
D\psi_z=z\psi_z
\]
and the appropriate spectral jets of $\psi_z$ span $\P_n$, then the symbol algebra is transported to polynomials by a confluent divided-difference operator
\[
\Iop(f) = \frac{1}{2\pi i} \oint_C f(z)\frac{\psi_z}{\omega(z)}\,dz.
\]
In particular,
\[
e_n=\Iop(1), \qquad p\conv q=\Iop(\hat p\,\hat q).
\]
Thus the quotient-algebra model and the kernel model are two realizations of the same convolution. The former makes the algebra and classification transparent; the latter produces explicit identities, divided-difference formulas, coefficient formulas, and the kernels that connect different degrees.

Finally, when $D$ preserves the polynomial flag
\[
\P_0\subset\P_1\subset\cdots,
\]
the convolutions form a coherent tower. The natural degree-lowering operator is itself convolution with the identity in the preceding degree, and it is a homomorphism between consecutive convolution algebras. In the kernel realization the identities in successive degrees are precisely the coefficients of a Newton expansion in the spectral variable. This unifies the familiar derivative identity for $\adds_n$, the polar-derivative identity for $\muls_n$, and their difference, $\mfq$-, rectangular, and classical-operator analogs.

The same spectral decomposition also produces the finite transforms. At every node, the value of a symbol is a multiplicative coordinate; at a node of higher multiplicity, the local symbol is a truncated power series, and the logarithm of its normalized jet gives, in addition, additive coordinates. The finite $S$- and $R$-transforms therefore correspond to the two extreme spectral configurations. Arbitrary multiplicities produce a hybrid transform containing both kinds of coordinates. In this sense, the classification of finite convolutions and the classification of the transforms that linearize them are two aspects of the same result.

We now describe these statements more precisely.

\subsection{Main results}

\subsubsection*{A universal construction and classification}

Let $(D,e_n)$ be a cyclic pair in $\P_n$, and let
\[
\omega(z) = \prod_{k=0}^{r}(z-\alpha_k)^{m_k}
\]
be the characteristic, equivalently minimal, polynomial of $D$. The map
\[
[a]\longmapsto a(D)e_n
\]
identifies $\C[z]/(\omega)$ with $\P_n$, and under this identification convolution is multiplication modulo $\omega$.

The converse shows that this model is intrinsic rather than a particular construction.

\begin{mainthm}\label{thmA}
	\leavevmode
	\begin{enumerate}[label=\textup{(\roman*)},leftmargin=2.4em]
		\item \textup{(Characterization.)} Let $\star$ be a bilinear, commutative, associative product on $\P_n$ with an identity $1_\star$, and let $g\in\P_n$ be an element whose $\star$-powers span $\P_n$. Then $\star$ is the convolution of exactly one cyclic pair $(D,e_n)$ with $De_n=g$, namely
		\[
		e_n=1_\star,\qquad Dp=g\star p.
		\]
		Every cyclic pair arises in this way.

		\item \textup{(Structure.)} Taylor coefficients of symbols at the nodes give an algebra isomorphism
		\[
		(\P_n,\conv_{D,e_n}) \cong \bigoplus_{k=0}^{r}\C[u]/(u^{m_k}).
		\]

		\item \textup{(Classification and twists.)} Let $\conv_1$ and $\conv_2$ be the convolutions of cyclic pairs $(D_1,e_1)$ and $(D_2,e_2)$. They are isomorphic through a linear change of coordinates in $\P_n$ if and only if their spectral multiplicity partitions agree up to order.

		Moreover, the two convolutions differ only by a change of identity,
		\[
		p\conv_2q = p\conv_1q\conv_1e_2^{\conv_1(-1)}, \qquad p,q\in\P_n,
		\]
		with the inverse of $e_2$ taken for $\conv_1$, if and only if $D_1D_2=D_2D_1$. In this case $\conv_2$ is a twist of $\conv_1$.
	\end{enumerate}
\end{mainthm}

Part~(i) is Theorem~\ref{thm:cyclic} and Proposition~\ref{lem:generator}, part~(ii) is Theorem~\ref{cor:structure}, and part~(iii) follows from Corollary~\ref{cor:invariant} and Theorem~\ref{prop:commtwist}.

The algebra behind this theorem is classical: cyclic operators, polynomial functional calculus, and the Chinese remainder theorem. What is new is the way in which it organizes the finite free convolution theory. Operations introduced from apparently different matrix, differential, difference, or special function constructions become instances of a single classification.

Two spectral types are particularly important:
\begin{itemize}
    \item The \emph{Lagrange case}, when all the nodes are simple, so that
\[
\omega(z)=\prod_{j=0}^{n}(z-\alpha_j), \qquad \alpha_i\neq \alpha_j,\quad i\neq j,
\]
and a symbol is determined by the values
\[
\hat p(\alpha_0),\ldots,\hat p(\alpha_n).
\]
Convolution is coordinatewise multiplication of these values, and
\[
(\P_n,\conv)\cong\C^{n+1}.
\]

\item At the opposite extreme, the \emph{Taylor case}, when $\omega(z)=(z-\alpha)^{n+1}$, a symbol is determined by its Taylor jet at the single node $\alpha$, and convolution is the truncated Cauchy product of these jets:
\[
(\P_n,\conv) \cong \C[u]/(u^{n+1}).
\]
\end{itemize}

The examples considered in this paper display a remarkable collapse to these two extreme classes. The convolutions in the Taylor case, constructed from $\partial_x$, the forward difference operator, the $\mfq$-difference operator, the rectangular derivative, and their hypergeometric extensions are algebraically of ``additive type.'' The convolutions in the Lagrange case, namely the finite free multiplicative convolution, its $\mfq$- and discrete analogs, and the convolutions attached to the Jacobi, Laguerre, and Hermite operators are of ``multiplicative type.'' In particular, many operations whose defining formulas look unrelated represent the same finite-dimensional algebra in different polynomial coordinates.

The classification by multiplicities is only the coarsest level. Within one algebraic class, twists distinguish convolutions having the same operator algebra but different identities. For example, the finite difference additive convolution is a twist of $\adds_n$, since $\ee^{\partial_x}-I$ commutes with $\partial_x$, whereas the rectangular and $\mfq$-additive convolutions are not twists of $\adds_n$; see Remark~\ref{rem:notwist}. This finer distinction is invisible to the abstract algebra but becomes essential when zero geometry is considered.

\subsubsection*{Kernel realizations}

The quotient description
\[
\C[z]/(\omega)
\]
is algebraically canonical, but for concrete operators there is a second realization that is equally important. Suppose that $D$ admits a family of eigenfunctions
\[
D\psi_z=z\psi_z,
\]
holomorphic in $z$ near the nodes $\alpha_0,\ldots,\alpha_r$, and assume that the spectral jets
\[
\left. \frac{1}{\ell!}\partial_z^\ell\psi_z \right|_{z=\alpha_k}, \qquad 0\le k\le r,\quad 0\le\ell<m_k,
\]
span $\P_n$. For a contour $C$ surrounding the nodes, define
\begin{equation}\label{eq:introIop}
	\Iop(f) := \frac{1}{2\pi i} \oint_C f(z)\frac{\psi_z}{\omega(z)}\,dz.
\end{equation}
Then
\begin{equation}\label{eq:introkernel}
	e_n=\Iop(1), \qquad \Iop(a)=a(D)e_n,
\end{equation}
and hence
\begin{equation}\label{eq:introkernelconv}
	p\conv_{D,e_n}q = \Iop(\hat p\,\hat q) = \frac{1}{2\pi i} \oint_C \hat p(z)\hat q(z) \frac{\psi_z}{\omega(z)}\,dz.
\end{equation}

The kernel realization is therefore not an auxiliary representation of a previously defined product: it is an analytic incarnation of the same symbol algebra. It also makes several pieces of the structure explicit. The identity is the confluent divided difference
\[
e_n = \psi_\bullet [\alpha_0^{(m_0)},\ldots,\alpha_r^{(m_r)}],
\]
the spectral jets of $\psi_z$ form the Jordan chains of $D$, and $\Iop(f)$ depends only on the Hermite interpolation data of $f$ at the nodes. Primitive spectral components can be isolated by taking contours around individual nodes; inversion corresponds to reciprocal symbols, and changes of cyclic vector have a natural interpretation as gauge changes of the kernel.

The two extreme spectral cases again acquire familiar forms. In the Lagrange case, the eigenfunctions
\[
\psi_{\alpha_0},\ldots,\psi_{\alpha_n}
\]
form an eigenbasis, and convolution becomes a weighted Hadamard product of the corresponding coefficients. In the Taylor case, the successive spectral derivatives of $\psi_z$ at the unique node form the relevant basis, and convolution becomes a truncated Cauchy product of jets. These are the abstract mechanisms behind the classical coefficient formulas for $\muls_n$ and $\adds_n$, respectively; see Theorems~\ref{thm:hadamard} and~\ref{thm:confhadamard}.

Conversely, this analytic picture is not restricted to differential or special function examples: every cyclic
pair admits a canonical polynomial kernel satisfying the eigenfunction equation modulo $\omega$, for which the
preceding contour formulas hold (Proposition~\ref{prop:kernelvector}). Thus the operator and kernel descriptions are equivalent realizations of the same structure. The operator formulation is particularly suited to algebra and classification, while the kernel formulation connects the theory to divided differences, interpolation, explicit formulas, and classical special functions.

\subsubsection*{Convolutions in consecutive degrees}

A further unification appears when a single operator acts coherently on the full polynomial flag. Suppose
\[
D\P_j\subseteq\P_j, \qquad j\ge0,
\]
and every restriction $D|_{\P_j}$ is cyclic. Write
\[
Dx^j = \lambda_jx^j+\text{terms of lower degree}.
\]
The numbers $\lambda_j$ are the spectral nodes added as the degree increases.

For the finite free additive convolution, convolution with $x^{n-1}$ is a scalar multiple of differentiation, and differentiation is a homomorphism from degree $n$ convolution to degree $n-1$ convolution. For the finite free multiplicative convolution, the corresponding operator is a polar derivative. The following theorem shows that these identities are instances of one general phenomenon.

\begin{mainthm}\label{thmB}
	Let $D$ be a linear operator on $\C[x]$ such that $D\P_j\subseteq\P_j$ and $D|_{\P_j}$ is cyclic for every $j\ge0$, and let $\lambda_j$ be the coefficient of $x^j$ in $Dx^j$. Then there are cyclic vectors $e_j$ of $D|_{\P_j}$ satisfying
	\[
	(D-\lambda_jI)e_j=e_{j-1}, \qquad j\ge1,
	\]
	and $e_N$ can be prescribed for any one $N$. If
	\[
	\conv_j:=\conv_{D|_{\P_j},e_j},
	\]
	then for $p,q\in\P_n$, $n\ge1$,
	\[
	(D-\lambda_nI)p=e_{n-1}\conv_np,
	\]
	and
	\[
	(D-\lambda_nI)(p\conv_nq) = \bigl((D-\lambda_nI)p\bigr) \conv_{n-1} \bigl((D-\lambda_nI)q\bigr).
	\]
\end{mainthm}

This is Theorem~\ref{thm:phi} and Proposition~\ref{thm:tower}. It provides at once the differential, polar-differential, difference, $\mfq$-difference, rectangular, and related identities appearing in the examples.

The result is particularly transparent on symbols. Passing from degree $n$ to degree $n-1$ amounts to reducing modulo
\[
\frac{\omega_n(z)}{z-\lambda_n},
\]
so one spectral node, counted with multiplicity, is deleted. Thus the lowering operator $D-\lambda_nI$ is simultaneously convolution with the unit of the previous degree and the quotient homomorphism induced by spectral truncation.

The kernel realization gives a parallel description. The coherent cyclic vectors are divided differences
\[
e_j = \psi_\bullet[\lambda_0,\ldots,\lambda_j],
\]
with confluent interpretation when nodes repeat, and they occur as the coefficients of the Newton expansion
\begin{equation}\label{eq:intronewton}
	\sum_{j\ge0} e_j \prod_{i<j}(z-\lambda_i).
\end{equation}
Its partial sums are precisely the kernels of the successive degrees; see Proposition~\ref{prop:newtonkernel}. Hence lowering the degree has three equivalent interpretations: convolution with $e_{n-1}$, removal of one spectral node from the symbol algebra, and truncation of the Newton kernel. For $D=\partial_x$, the sequences $(j!\,e_j)$ are exactly the Appell sequences (Example~\ref{ex:appell}).

This compatibility between the algebraic and kernel pictures is one of the reasons the cyclic-operator viewpoint is effective: identities that look specific to differentiation or polar differentiation become consequences of the same quotient map between successive spectral algebras.

\subsubsection*{Finite transforms}

The classification also explains the finite transforms associated with these convolutions.

In free probability, the $R$-transform linearizes additive free convolution and the $S$-transform multiplicative free convolution. Finite analogs of both have been introduced independently. In the present framework, they arise from the same local decomposition \eqref{eq:introCRT}.

Let $p$ be invertible for $\conv_{D,e_n}$, equivalently,
\[
\hat p(\alpha_k)\ne0 \qquad\text{for every }k.
\]
At a node $\alpha_k$ of multiplicity $m_k$, write
\[
\hat p(\alpha_k+u) = \hat p(\alpha_k) \exp\bigl(\mathcal C_{p,k}(u)\bigr) \pmod{u^{m_k}},
\]
where
\[
\mathcal C_{p,k}(u) := \log \frac{\hat p(\alpha_k+u)}{\hat p(\alpha_k)} \pmod{u^{m_k}}.
\]
Under convolution, the scalar factors multiply and the logarithmic jets add. This yields the following general transform.

\begin{mainthm}\label{thmC}
	Let $(D,e_n)$ be a cyclic pair, $\conv=\conv_{D,e_n}$, and let $p,q\in\P_n$ be invertible. For $0\le k\le r$ define
	\[
	\mathcal C_{p,k}(u) := \log \frac{\hat p(\alpha_k+u)}{\hat p(\alpha_k)} \bmod u^{m_k}.
	\]
	Then:
	\begin{enumerate}[label=\textup{(\roman*)},leftmargin=2.4em]
		\item
		\[
		\widehat{p\conv q}(\alpha_k) = \hat p(\alpha_k)\hat q(\alpha_k), \qquad \mathcal C_{p\conv q,k} = \mathcal C_{p,k}+\mathcal C_{q,k},
		\]
		for every $k$, and $p$ is determined by the numbers $\hat p(\alpha_k)$ together with the polynomials $\mathcal C_{p,k}$.

		\item \textup{(Finite $R$-transform.)} If $\alpha_0$ is the only node, then
		\[
		\mathcal R_p:=-\mathcal C_{p,0}'
		\]
		satisfies
		\[
		\mathcal R_{p\conv q} = \mathcal R_p+\mathcal R_q, \qquad \mathcal R_{e_n}=0,
		\]
		and $p$ is determined by $\mathcal R_p$ and $\hat p(\alpha_0)$.

		\item \textup{(Finite $S$-transform.)} If $D$ preserves the spaces $\P_j$, $j\le n$, and the nodes $\lambda_0,\ldots,\lambda_n$, ordered as in Theorem~\ref{thmB}, are simple, then
		\[
		S_p(j) := \frac{\hat p(\lambda_{j-1})} {\hat p(\lambda_j)}, \qquad 1\le j\le n,
		\]
		satisfies
		\[
		S_{p\conv q}=S_pS_q, \qquad S_{e_n}\equiv1,
		\]
		and $p$ is determined by $S_p$ together with its leading coefficient.

        \item In the setting of Theorem~\ref{thmB}, the data of $(D-\lambda_nI)p$ in degree $n-1$ are obtained
from those of $p$ by reducing the multiplicity of the node $\lambda_n$ by one: if this node is simple, its
data are deleted; otherwise, its scalar coordinate is retained and its logarithmic jet is truncated accordingly.
	\end{enumerate}
\end{mainthm}

See Theorems~\ref{thm:hybrid-SR}, \ref{thm:finiteR-confluent}, and~\ref{thm:finiteS}, and Proposition~\ref{prop:hybridflow}.

The theorem gives a finite transform for arbitrary spectral multiplicities. Every node contributes a multiplicative coordinate, the nodal value of the symbol; at simple nodes these are the coordinates of $S$-type. Every multiple node contributes, in addition, additive logarithmic-jet coordinates of $R$-type. A general multiplicity partition gives a hybrid of the two. Thus the distinction between finite $R$- and $S$-transforms is not imposed externally: it is dictated by the local algebra at the spectral nodes.

The familiar transforms occur as the two extremal cases. For $\muls_n$, the function $S_p$ agrees, up to the natural reciprocal and indexing conventions, with the finite $S$-transform of \cite{AFPU}; see Remark~\ref{rem:Smean}. For $\adds_n$, the function $\mathcal R_p$ agrees up to normalization with the finite $R$-transform of Marcus \cite[Section~4.1]{Ma21}, also considered in \cite{AF}; see Remark~\ref{rem:marcus}. Its normalized coefficients are the finite free cumulants of \cite{AP}.

There is also a direct relation with zeros. When $D$ preserves the polynomial flag, $S_p(j)$ is an affine function of the sum of the zeros of the degree-$j$ polynomial obtained by lowering $p$ successively; see Theorem~\ref{thm:finiteS-zeros}. In the Taylor case, $\mathcal R_p(0)$ records, up to normalization, the displacement of the sum of the zeros of $p$ relative to that of the identity; see \eqref{eq:firstR-zero-sum-boxed}.

The same definitions therefore apply, without relying on a matrix model or a special coefficient formula, to the additive and multiplicative families and to arbitrary mixed spectral multiplicities. Moreover, the transform data are compatible with the degree-lowering maps of Theorem~\ref{thmB}. This suggests a unified route to asymptotic questions for large degree, although we do not pursue that direction here; see Remark~\ref{rem:SR-conceptual}. One may summarize the preceding results as follows: the spectral multiplicity partition controls both the convolution algebra and the form of the finite transform that linearizes it. Simple blocks produce multiplicative coordinates, nontrivial local blocks produce additive logarithmic coordinates, and arbitrary partitions combine the two. The algebraic classification and the finite-transform classification are therefore the same spectral classification viewed in different coordinates.

\subsubsection*{Zeros and the geometry of the realization}

The structural classification also reveals its own limitation. Zeros are not invariants of the abstract convolution algebra. They depend on the particular realization of that algebra inside $\P_n$.

This distinction is important because real-rootedness is one of the properties that originally made finite free convolution remarkable. The finite free additive convolution preserves real-rootedness for arbitrary real-rooted inputs \cite{Walsh1922}; the multiplicative convolution has the corresponding preservation property under the usual sign condition by the Malo--Schur--Szeg\H{o} theorem \cite[\S5.5]{RS}. Such statements, however, cannot be transported through an arbitrary algebra isomorphism: a linear change of coordinates in $\P_n$ need not preserve real zeros.

The finer notion of a twist lets us analyze this issue more precisely. For twists of $\adds_n$, we determine exactly when convolution preserves real-rootedness (Corollaries~\ref{cor:addtwistreal} and~\ref{cor:realtwists}). If $n\ge2$ and $u$ has degree $n$, then
\[
p\adds_nq\adds_nu^{\adds_n(-1)}
\]
takes every pair of real-rooted polynomials of degree $n$ to a real-rooted polynomial if and only if $u^{\adds_n(-1)}$ is real-rooted. If $u$ itself is real-rooted, this can occur only when
\[
u=c(x-\lambda)^n.
\]
An analogous statement holds for twists of $\muls_n$; see Corollary~\ref{cor:multrealtwists}.

These results immediately distinguish algebraically equivalent convolutions with very different zero behavior. In particular, the finite difference convolution, whose identity
\[
x(x-1)\cdots(x-n+1)
\]
has simple real zeros, does not preserve real-rootedness for any $n\ge2$ (Corollary~\ref{cor:realtwists}; see also \cite[Remark~1.5]{LR}). Similarly, the $\mfq$-analog of $\muls_n$ sends $(x-1)^n$ convolved with itself to a polynomial having nonreal zeros (Remark~\ref{cor:qmultnotclosed}). Conversely, there are twists of $\adds_n$ that preserve real-rootedness although their identities have nonreal zeros (Proposition~\ref{prop:heattwistzeros}). The more limited information that can be inferred directly from the identity is developed in the unit test of Section~\ref{sec:unittest}.

Thus the theory naturally separates two kinds of information. The spectral algebra controls the convolution, its classification, its kernel representation, its degree-lowering maps, and its finite transforms. The geometry of the particular realization in $\P_n$ controls the location of zeros. Keeping these two levels distinct explains both the strong equivalences among the known convolutions and the sharply different zero behavior that can occur within a single algebraic class.

\subsection{Examples and organization of the paper}\label{sec:guide}

The remainder of the paper develops the different descriptions in parallel.

Sections~\ref{sec:background} and~\ref{sec:relating} develop the cyclic-operator construction, prove the universality and classification results of Theorem~\ref{thmA}, and establish the coherent degree-lowering structure of Theorem~\ref{thmB}. Sections~\ref{sec:ana-properties} and~\ref{sec:particularcases} develop the kernel realizations, divided-difference formulas, and explicit coefficient formulas. Section~\ref{sec:transforms} constructs the hybrid finite transform and proves Theorem~\ref{thmC}. Section~\ref{sec:unittest} studies real-rootedness, twists, and the limitations of purely algebraic information about zeros.

Section~\ref{sec:examples1} applies the general theory to a broad collection of concrete operators. Besides the finite free additive, multiplicative, and rectangular convolutions, we consider finite difference and $\mfq$-difference analogs, hypergeometric families, discrete multiplicative convolutions, the Jacobi, Laguerre, and Hermite operators, and examples related to heat flow. The point of these examples is not simply to enlarge the list of convolutions. They show explicitly how apparently different formulas are organized by the same spectral classification and how their operators, kernels, identities, transforms, and zero behavior fit together.

Tables~\ref{tab:examples-taylor}, \ref{tab:relations-taylor}, \ref{tab:examples-lagrange} and~\ref{tab:relations-lagrange} summarize this ``periodic table'' of examples. Tables~\ref{tab:examples-taylor} and~\ref{tab:examples-lagrange} record the operator, kernel, spectral nodes, and identity attached to each convolution in the Taylor and Lagrange cases, respectively; Tables~\ref{tab:relations-taylor} and~\ref{tab:relations-lagrange} record their relation to the additive or multiplicative model and the corresponding information about zeros.

\section{The general convolution}\label{sec:background}

For a fixed $D$, the first question is whether a single polynomial $e_n$ and its iterates under $D$ suffice to represent every $p\in\P_n$. Once such an $e_n$ is chosen, the product is forced: the symbol of $p\conv q$ is the remainder of $\hat p\hat q$ modulo $\omega$. We begin with the linear algebra behind this observation.

\subsection{Some algebraic background. Cyclic vectors}\label{sec:conventions}

Throughout, $n\ge0$ and $\P_n:=\C[x]_{\le n}$, so $\dim_\C\P_n=n+1$. We use $x$ for polynomial elements and $z$ for symbols and spectral polynomials. For $K\subseteq\C$, the class $\P_n(K)$ consists of the nonzero polynomials whose zeros belong to $K$. Thus $\P_n(\R)$, $\P_n(\R_{>0})$, and $\P_n(\R_{<0})$ specify polynomials of degree $\le n$ with real, positive, and negative zeros, respectively.  For $q\in\C[x]$, we write $[x^j]q$ for the coefficient of $x^j$ in $q$. We also write $(a)_k:=a(a+1)\cdots(a+k-1)$ and $\ffrac{a}{k}:=a(a-1)\cdots(a-k+1)$, with $(a)_0=\ffrac{a}{0}:=1$, for the rising (Pochhammer) and falling factorials.

Unless stated otherwise, our algebras are commutative, associative, unital algebras over $\C$. We denote the identity of $A$ by $1_A$. Homomorphisms preserve the identity. In $\End(V)$ the product is composition, and the identity is $I$. For a polynomial $a$ we use $a(h)$ and $a(T)$ for evaluation at an algebra element or a linear operator, respectively.

We write $(b)=b\C[z]$ and denote residue classes by $[a]$. For monic $b$ of positive degree, each class modulo $b$ has a unique representative of degree less than $\deg b$. The minimal polynomial of $h$ is the monic generator of its annihilating ideal, provided the ideal is nonzero, as it always is in finite dimension. We say that $h$ generates $A$ if its powers, including $h^0=1_A$, span $A$.

\begin{definition}[Cyclic pairs] \label{def:cyclicpair}
	Let $V$ be a $\C$-vector space of finite dimension $N\ge1$ and $T\in\End(V)$. For $v\in V$, the \textbf{Krylov space} is
	\begin{equation*}\label{eq:krylov}
		\mathcal K(T,v):=\Span\{v,Tv,\dots,T^{N-1}v\}.
	\end{equation*}
	The vector $v$ is \textbf{cyclic} for $T$ if $\mathcal K(T,v)=V$. If such a vector exists, $T$ is called \textbf{cyclic} (or \textbf{nonderogatory}), and $(T,v)$ is a \textbf{cyclic pair}.
\end{definition}

The multiplication operator $M_hb:=hb$ acts on the underlying vector space of $A$.
\begin{lemma}\label{lem:regular}
	Let $A$ be a finite-dimensional $\C$-algebra.
	\begin{enumerate}[label=\textup{(\roman*)},leftmargin=2.4em]
		\item The map $A\to\End(A)$, $h\mapsto M_h$, is an injective algebra homomorphism, and $a(M_h)=M_{a(h)}$ for every $h\in A$ and $a\in\C[z]$.
		\item For $h\in A$ and $a\in\C[z]$, $a(h)=0$ if and only if $a(M_h)=0$; in particular, $h$ (in $A$) and $M_h$ (in $\End(A)$) have the same minimal polynomial.
		\item $a(M_h)1_A=a(h)$ for every $h\in A$ and $a\in\C[z]$; in particular $M_h^j1_A=h^j$, and
		\[
		\mathcal K(M_h,1_A)=\Span\{h^j:\ j\ge0\}.
		\]
		Consequently, the element $h$ generates the algebra $A$ if and only if the vector $1_A$ is cyclic for the operator $M_h$.
	\end{enumerate}
\end{lemma}
\begin{proof}
Associativity gives $M_hM_k=M_{hk}$ and $M_{1_A}=I$. The map $h\mapsto M_h$ is linear and evaluation at $1_A$ recovers $h$, so it is injective. In particular $a(M_h)=M_{a(h)}$, with both sides zero precisely when $a(h)=0$. Finally, $M_h^j1_A=h^j$, which gives the assertion about cyclicity.
\end{proof}

For $D\in\End(\P_n)$ let $\chi_D(z)=\det(zI-D)$ and denote its minimal polynomial by $\mathfrak m_D$. By Cayley--Hamilton, $\mathfrak m_D\mid\chi_D$. Write
\[
       \chi_D(z)=\prod_{k=0}^r(z-\alpha_k)^{m_k}, \qquad \spec(D)=\{\alpha_0,\ldots,\alpha_r\},
\]
where the $\alpha_k$ are distinct. On the generalized eigenspaces put
\begin{equation}\label{eq:geneigen}
	V_k:=\ker(D-\alpha_k I)^{m_k}, \qquad N_k:=(D-\alpha_k I)\big|_{V_k}.
\end{equation}
Each $V_k$ is invariant under $D$, and $N_k^{m_k}=0$. Thus
\begin{equation}\label{eq:scalarplusnilp}
	D\big|_{V_k}=\alpha_k I+N_k .
\end{equation}
The primary decomposition gives $\P_n=\bigoplus_k V_k$, with $\dim V_k=m_k$. The nilpotency index of $N_k$ is the size of its largest Jordan block. In particular, there is just one block at $\alpha_k$ precisely when $N_k^{m_k-1}\ne0$. Formula~\eqref{eq:scalarplusnilp} makes polynomial functions of $D$ especially easy to compute.

\begin{lemma}\label{lem:localcalc}
	Let $a\in\C[z]$. Each $V_k$ is $a(D)$-invariant, and
	\begin{equation}\label{eq:localtaylor}
		a(D)\big|_{V_k}=\sum_{j=0}^{m_k-1}\frac{a^{(j)}(\alpha_k)}{j!}\,N_k^{\,j}, \qquad k=0,\dots,r.
	\end{equation}
	Consequently, the characteristic polynomial of $a(D)$ is
	\begin{equation}\label{eq:charpolyaD}
		\chi_{a(D)}(z)=\prod_{k=0}^{r}\bigl(z-a(\alpha_k)\bigr)^{m_k},
	\end{equation}
	and $\spec a(D)=\{a(\alpha_0),\dots,a(\alpha_r)\}$, where the values $a(\alpha_k)$ need not be distinct.
\end{lemma}
\begin{proof}
Expand $a$ at $\alpha_k$ and substitute $D|_{V_k}=\alpha_kI+N_k$. The expansion stops at $j=m_k-1$, giving \eqref{eq:localtaylor}. The constant term is $a(\alpha_k)I$ and the remainder is nilpotent. Taking the characteristic polynomial on each $V_k$ and multiplying gives \eqref{eq:charpolyaD}.
\end{proof}

\begin{lemma}[Criteria for cyclicity]\label{lem:cycliccriteria}
	The following are equivalent:
	\begin{enumerate}[label=\textup{(\alph*)},leftmargin=2.4em]
		\item $D$ is cyclic;
		\item $\deg \mathfrak m_D=n+1$;
		\item $\mathfrak m_D=\chi_D$;
		\item $D$ has exactly one Jordan block for each eigenvalue; equivalently, $N_k^{m_k-1}\neq0$ for every $k$.
	\end{enumerate}
	Moreover, if $D$ is cyclic, a vector $e$ is cyclic for $D$ if and only if the only polynomials $a$ with $a(D)e=0$ are the multiples of $\mathfrak m_D$.
\end{lemma}
\begin{proof}
For any $e$, the kernel of $a\mapsto a(D)e$ is a principal ideal $(b_e)$ containing $(\mathfrak m_D)$. Its image has dimension $\deg b_e$. Thus $e$ is cyclic precisely when $\deg b_e=n+1$, which forces $b_e=\mathfrak m_D=\chi_D$. This also proves the last assertion for a cyclic operator.

At $\alpha_k$ the multiplicities in $\mathfrak m_D$ and $\chi_D$ are, respectively, the largest Jordan block size and the sum of the block sizes. Hence the two monic polynomials coincide exactly in case~(d). In that case choose a top vector $f_k$ in each block and put $e=\sum_k f_k$. A polynomial annihilates $e$ precisely when it annihilates every $f_k$, that is, when it is divisible by every $(z-\alpha_k)^{m_k}$. Thus $b_e=\chi_D$ and $e$ is cyclic.
\end{proof}

\begin{definition}[Nodal polynomial and spectral multiplicity partition]\label{def:nodalpoly}
	The \textbf{nodal polynomial} of the cyclic operator $D \in \End(\P_n)$ is
	\begin{equation}\label{eq:nodalD}
		\omega:=\mathfrak m_D=\chi_D=\prod_{k=0}^{r}(z-\alpha_k)^{m_k},\qquad \deg\omega=n+1 ;
	\end{equation}
	its distinct roots $\alpha_0,\dots,\alpha_r$ are the \textbf{nodes}, $m_k$ is the \textbf{multiplicity} of $\alpha_k$, and $\mathbf m=(m_0,\dots,m_r)$, with $\sum_{k}m_k=n+1$, is the \textbf{spectral multiplicity partition} of $D$, understood up to permutation of its entries when the nodes are not ordered.
\end{definition}

The nodal polynomial depends only on $D$, not on the choice of cyclic vector.

A very important case is when $D$ preserves the flag $\P_0\subset\P_1\subset\cdots\subset\P_n$, i.e.\ $D(\P_j)\subseteq\P_j$ for $0\le j\le n$. Equivalently, its matrix in the monomial basis is triangular:
\begin{equation}\label{eq:triangularD}
	Dx^k=\lambda_kx^k+(\text{terms of degree }<k),\qquad 0\le k\le n .
\end{equation}
Then $\chi_D(z)=\prod_{k=0}^{n}(z-\lambda_k)$. Triangularity alone does not imply cyclicity (for $n\ge1$, $D=I$ is triangular but not cyclic). Two cases, however, are automatic.
\begin{enumerate}[label=\textup{(\alph*)},leftmargin=2.4em]
	\item If $\lambda_0,\dots,\lambda_n$ are pairwise distinct, then $D$ is cyclic: each root of $\chi_D$ is simple and is also a root of $\mathfrak m_D$, so $\deg\mathfrak m_D=n+1$ and Lemma~\ref{lem:cycliccriteria} applies.

		This is the case of the operator $D=x\partial_x$, for which $\lambda_k=k$, hence the nodes $0,1,\dots,n$ are simple.
	\item If $D$ lowers degrees by exactly one, i.e.\ $D1=0$ and $\deg Dx^k=k-1$ for $1\le k\le n$, then $\deg D^jx^n=n-j$ for $0\le j\le n$, so $x^n$ is a cyclic vector; moreover all $\lambda_k=0$, so $\omega(z)=z^{n+1}$.

	This is the case of the operator $D=\partial_x$.
\end{enumerate}

Motivated by these observations, we introduce the following definition:
\begin{definition} \label{def:twocases}
We say that the cyclic pair $(D,e)$ belongs to the \textbf{Lagrange case} if all nodes are simple (in \eqref{eq:nodalD}, $r=n$, all $m_k=1$). We say that it belongs to the \textbf{Taylor case} if we have a single node ($r=0$, $m_0=n+1$).
\end{definition}
The names refer to evaluation at distinct nodes and to Taylor expansion at a single node, respectively (cf.\ Theorem~\ref{cor:structure} below).

\subsection{The convolution induced by a cyclic pair}\label{sec:cyclicconv}

For reference, the two products motivating our construction are \cite[Eqs.~(2), (5)]{MSS}
\begin{equation} \label{eq:originaldef}
 p\adds_n q =\hat{p}(\partial_x)\hat{q}(\partial_x) x^n \qquad \text{and}\qquad p\muls_n q =\bar{p}(x\partial_x)\bar{q}(x\partial_x) (x-1)^n.
\end{equation}
Here $p=\hat p(\partial_x)x^n=\bar p(x\partial_x)(x-1)^n$, and likewise for $q$. In both formulas the cyclic vector identifies the polynomial with its symbol. Let us make this identification explicit for an arbitrary cyclic pair $(D,e_n)$.

\begin{proposition}\label{prop:Phi}
	Let $(D,e_n)$ be a cyclic pair in $\P_n$ with nodal polynomial $\omega$. The map
	\begin{equation} \label{eq:defPhi1}
	\Phi_{e_n}\colon \C[z]/(\omega)\longrightarrow \P_n, \qquad [a]\longmapsto a(D)e_n,
\end{equation}
	is a well-defined linear isomorphism. It sends the identity $[1]$ of $\C[z]/(\omega)$ to
	\begin{equation}\label{eq:Phione}
		\Phi_{e_n}([1])=I\,e_n=e_n,
	\end{equation}
	and it satisfies
	\begin{equation}\label{eq:Phiintertwine}
		\Phi_{e_n}([z a])=D\,\Phi_{e_n}([a]),\qquad a\in\C[z];
	\end{equation}
equivalently, with the notation of the multiplication operator $M_{[z]}$ of $\C[z]/(\omega)$,
	\begin{equation*}\label{eq:PhiMz}
		\Phi_{e_n}\circ M_{[z]}=D\circ\Phi_{e_n}.
	\end{equation*}
\end{proposition}
\begin{proof}
Since $\omega(D)=0$, evaluation descends to the quotient. Cyclicity gives surjectivity, and both spaces have dimension $n+1$. The remaining identities follow by applying $1$ and $za$ to $e_n$.
\end{proof}

\begin{definition}[Symbol]\label{def:symbol}
	The \textbf{symbol} of $p\in\P_n$ with respect to $(D,e_n)$ is the unique $\hat p\in\C[z]$ with $\deg\hat p\le n$ and $[\hat p]=\Phi_{e_n}^{-1}(p)$, i.e.\ $p=\hat p(D)e_n$.
\end{definition}

For $a\in\C[z]$, we write $a\bmod\omega$ for the remainder of $a$ on division by $\omega$, that is, the unique representative of degree at most $n$ of the class $[a]$. Thus, if $p=a(D)e_n$ with $a\in\C[z]$ of arbitrary degree, then $\hat p=a\bmod\omega$.

Next, we use $\Phi_{e_n}$ to transport the product of $\C[z]/(\omega)$ to $\P_n$ (cf.~\eqref{eq:originaldef}).

\begin{theorem}[Cyclic operator convolution]\label{thm:cyclic}
	Let $(D,e_n)$ be a cyclic pair in $\P_n$, and for $p,q\in\P_n$ define
	\begin{equation}\label{eq:transport-product}
		p\conv_{D,e_n}q := \Phi_{e_n}\!\left(\Phi_{e_n}^{-1}(p)\,\Phi_{e_n}^{-1}(q)\right).
	\end{equation}
	Then $(\P_n,\conv_{D,e_n})$ is a commutative, associative $\C$-algebra with identity $e_n$, and $\Phi_{e_n}\colon\C[z]/(\omega)\to(\P_n,\conv_{D,e_n})$ is an algebra isomorphism. In terms of symbols,
	\begin{equation}\label{eq:operator-product}
		p\conv_{D,e_n}q = \hat p(D)\,\hat q(D)\,e_n =(\hat p\hat q)(D)\,e_n ,
	\end{equation}
	and the symbol of the product is
	\begin{equation}\label{eq:symbolproduct}
		\widehat{p\conv_{D,e_n}q}=\hat p\,\hat q\bmod\omega .
	\end{equation}
	More generally, \eqref{eq:operator-product} holds with $\hat p$, $\hat q$ replaced by any $a,b\in\C[z]$ such that $p=a(D)e_n$ and $q=b(D)e_n$.
\end{theorem}
\begin{proof}
Under $\Phi_{e_n}$ the classes $[a]$, $[b]$, and $[ab]$ correspond to $a(D)e_n$, $b(D)e_n$, and $(ab)(D)e_n$. This gives \eqref{eq:operator-product} for arbitrary representatives. The product inherits the algebra laws of the quotient and its identity is $\Phi_{e_n}([1])=e_n$. Taking the representative of $[ab]$ of degree at most $n$ gives \eqref{eq:symbolproduct}.
\end{proof}

When the pair is fixed, we abbreviate $\conv_n:=\conv_{D,e_n}$. Convolution powers are $p^{\conv_n0}:=e_n$ and $p^{\conv_n(j+1)}:=p\conv_n p^{\conv_n j}$.

\begin{example}[Differentiation]\label{ex:differentiation}
Let $D=\partial_x$ and $e_n=x^n$. Since $D^je_n=\frac{n!}{(n-j)!}x^{n-j}$ for $0\le j\le n$, this is a cyclic pair with $\omega(z)=z^{n+1}$: the Taylor case at the node $0$. The symbols of the monomials are
\[
\widehat{x^i}(z)=\frac{i!}{n!}z^{n-i},\qquad 0\le i\le n,
\]
and \eqref{eq:operator-product} gives
\[
x^i\conv_nx^j=
\begin{cases}
\dfrac{i!\,j!}{n!\,(i+j-n)!}\,x^{i+j-n},&i+j\ge n,\\[6pt]
0,&i+j<n.
\end{cases}
\]
This is the finite free additive convolution from \cite[Definition 1.1]{MSS}, cf.\ \eqref{eq:originaldef}, first studied in \cite{Walsh1922}. Throughout, we write $\adds_n:=\conv_{\partial_x,x^n}$.
\end{example}

\begin{example}[Euler operator]\label{ex:euler}
Let $D=x\partial_x$ and $e_n=(x-1)^n=\sum_{i=0}^n(-1)^{n-i}\binom ni x^i$. Since $Dx^i=ix^i$, given $p(x)=\sum_{i=0}^n p_ix^i$ the identity $p=\hat p(D)e_n$ means $\hat p(i)=(-1)^{n-i}\frac{p_i}{\binom ni}$, for $0\le i\le n$. Lagrange interpolation at these distinct nodes gives a unique symbol of degree at most $n$; hence the pair is cyclic, $\omega(z)=\prod_{i=0}^n(z-i)$, and we are in the Lagrange case. Moreover,
\begin{equation}\label{eq:ssnorm}
p\conv_n q=\sum_{i=0}^n(-1)^{n-i}\frac{p_iq_i}{\binom ni}\,x^i .
\end{equation}
This is better known as the Schur--Szeg\H o composition \cite{Szego1922}, or the finite free multiplicative convolution \cite[Definition 1.4]{MSS}, cf.\ \eqref{eq:originaldef}; throughout, we write $\muls_n:=\conv_{x\partial_x,(x-1)^n}$.
\end{example}

\subsection{The structure of the convolution algebra}\label{sec:structure}

The combination of \eqref{eq:localtaylor} and \eqref{eq:operator-product} shows that the Taylor coefficients of the symbols at the nodes give coordinates in which the convolution becomes multiplication in truncated polynomial algebras: multiplication modulo $\omega$ reduces to a separate multiplication of truncated Taylor series at each root of $\omega$. The natural language for this is that of jet algebras.

For $m\ge1$, let $\mathcal J_m:=\C^m$, with elements written as $a=(a_0,\dots,a_{m-1})$, and equip it with the \emph{truncated Cauchy product}
\begin{equation}\label{eq:jetprod}
	(a\ast b)_j:=\sum_{i+i'=j}a_ib_{i'},\qquad 0\le j\le m-1 .
\end{equation}
Under the linear bijection $a\leftrightarrow a(u)=\sum_{k=0}^{m-1}a_ku^k$, the element $a\ast b$ corresponds to $a(u)b(u)$ with all terms of order $\ge m$ discarded; that is, $\mathcal J_m\cong\C[u]/(u^m)$, where $u$ is a local variable. The identity of $\mathcal J_m$ is $(1,0,\dots,0)$, and $\mathcal J_1=\C$. Since a \emph{jet} usually denotes the truncated Taylor data of an analytic function, we call $\mathcal J_m$ the \textbf{jet algebra of order $m$}. Its basic property is
\begin{equation}\label{eq:jetlocal}
	a\ \text{is invertible in }\mathcal J_m\iff a_0\neq0, \qquad\text{and otherwise } a^{\ast m}:=\underbrace{a*a*\dots*a}_{m \text{ times}}=0 ,
\end{equation}
by the terminating geometric series and by \eqref{eq:jetprod}, respectively. Thus every element of $\mathcal J_m$ is invertible or nilpotent, and the non-invertible ones form the ideal $\{a:a_0=0\}$. An algebra is \textbf{local} if it has a unique maximal ideal; for finite-dimensional commutative $\C$-algebras this is equivalent to every element being invertible or nilpotent, so $\mathcal J_m$ is local. The \textbf{nilradical} of a commutative ring $R$,
\[
\Nil(R)=\left\{a\in R: a^{N}=0\ \text{for some }  N\ge1\right\},
\]
is an ideal; $R$ is \textbf{reduced} when $\Nil(R)=0$.

For $[a]\in\C[z]/(\omega)$ let
\begin{equation}\label{eq:CRT}
	\mathcal J^{\omega}([a]) :=\Bigl(\bigl(\tfrac{1}{j!}\,a^{(j)}(\alpha_k)\bigr)_{0\le j<m_k}\Bigr)_{0\le k\le r} \ \in\ \bigoplus_{k=0}^{r}\mathcal J_{m_k}.
\end{equation}

\begin{lemma}\label{lem:CRT}
	The map $\mathcal J^{\omega}\colon\C[z]/(\omega)\to\bigoplus_k\mathcal J_{m_k}$ is a well-defined algebra isomorphism.
\end{lemma}
\begin{proof}
The $k$-th component sends $a$ to $a(\alpha_k+u)\bmod u^{m_k}$. This is a unital homomorphism with kernel $((z-\alpha_k)^{m_k})$. The intersection of these ideals is $(\omega)$, since the nodes are distinct. The induced homomorphism is therefore injective, and its source and target both have dimension $\sum_k m_k=n+1$.
\end{proof}

Applying this map to the symbol of $p$ gives coordinates on $\P_n$.
\begin{definition} \label{def:Jetmap}
	Let $(D,e_n)$ be a cyclic pair in $\P_n$; with the linear maps \eqref{eq:defPhi1} and \eqref{eq:CRT}, the corresponding \textbf{jet map} is
\begin{equation}\label{eq:jetmap}
	\mathcal J:=\mathcal J^{\omega}\circ\Phi_{e_n}^{-1}\colon \P_n\longrightarrow\bigoplus_{k=0}^{r}\mathcal J_{m_k}, \qquad \mathcal J(p)=\left(\left(\frac{1}{j!}\,\hat p^{(j)}(\alpha_k)\right)_{0\le j<m_k}\right)_{0\le k\le r}.
\end{equation}
\end{definition}

Note that these are Taylor coefficients of the symbol $\hat p$, not of the polynomial $p$ itself. Comparing with \eqref{eq:localtaylor}, the $k$-th block of $\mathcal J(p)$ lists the coefficients of the operator $\hat p(D)|_{V_k}$ in powers of $N_k$; since $D$ is cyclic, $N_k$ has nilpotency index $m_k$ (Lemma~\ref{lem:cycliccriteria}(d)), so $I,N_k,\dots,N_k^{m_k-1}$ are linearly independent and these coefficients are uniquely determined by $\hat p(D)|_{V_k}$.

\begin{theorem}[Structure]\label{cor:structure}
	The jet map \eqref{eq:jetmap} is an algebra isomorphism
	\[
	\bigl(\P_n,\conv_n\bigr)\ \cong\ \bigoplus_{k=0}^{r}\mathcal J_{m_k},
	\]
	carrying $e_n$ to the tuple of identities. Thus $\conv_n$ decouples across the nodes: at $\alpha_k$ it is multiplication of the Taylor expansions of the symbols, truncated at order $m_k$. In particular, the isomorphism type of $(\P_n,\conv_n)$ depends only on the tuple $\mathbf m$, up to permutation of its entries, and not on the nodes.
\end{theorem}
\begin{proof}
$\mathcal J$ is a composition of the algebra isomorphisms $\Phi_{e_n}^{-1}$ (Theorem~\ref{thm:cyclic}) and $\mathcal J^{\omega}$ (Lemma~\ref{lem:CRT}), and $\Phi_{e_n}^{-1}(e_n)=[1]$ by \eqref{eq:Phione}.
\end{proof}

In these coordinates, invertibility can be read off from the constant terms of the local expansions.

\begin{proposition}[Invertible elements]\label{prop:invertible}
	An element $p\in\P_n$ is invertible in $(\P_n,\conv_n)$ if and only if $\hat p(\alpha_k)\ne0$ for all $k=0,\dots,r$. The inverse is then unique; we denote it by $p^{\conv_n(-1)}$, so that $p\conv_n p^{\conv_n(-1)}=e_n$.
\end{proposition}
\begin{proof}
In a direct sum an inverse is obtained by inverting each component. By \eqref{eq:jetlocal} this is possible precisely when each constant term $\hat p(\alpha_k)$ is nonzero.
\end{proof}

\begin{remark}\label{rem:local}
	By \eqref{eq:jetlocal}, an element $p\in\P_n$ is nilpotent, that is, $p^{\conv_n N}=0$ for some $N\ge1$, if and only if $\hat p(\alpha_k)=0$ for every $k=0,\dots,r$; in that case $p^{\conv_n M}=0$ with $M:=\max_k m_k$. Hence
	\[
	\Nil(\P_n,\conv_n)=\{p\in\P_n:\ \hat p(\alpha_0)=\cdots=\hat p(\alpha_r)=0\}, \qquad \dim_\C\Nil(\P_n,\conv_n)=\sum_{k=0}^{r}(m_k-1)=n-r .
	\]
	This characterizes the two extreme cases of Definition~\ref{def:twocases} in terms of the product alone. The algebra $(\P_n,\conv_n)$ is reduced if and only if every $m_k=1$ (the Lagrange case); then $\mathcal J(p)=(\hat p(\alpha_0),\dots,\hat p(\alpha_n))$, and $(\P_n,\conv_n)\cong\C^{n+1}$ with the coordinatewise product. It is local if and only if $r=0$ (the Taylor case): each block $\mathcal J_{m_k}$ is local, while in a direct sum of $r+1\ge2$ blocks an element invertible in one block and nilpotent in another is neither invertible nor nilpotent.
\end{remark}

\subsection{Idempotents} \label{subsec:idempotents}
The two model convolutions behave very differently in one respect. For $\muls_n$, convolution with a suitable multiple $E_k$ of the monomial $x^k$ extracts from $p$ its term of degree $k$ (Example~\ref{ex:multidempotents} below), while the only $p\in\P_n$ with $p\adds_np=p$ are $0$ and the unit $x^n$ (Lemma~\ref{lem:modelidempotents}). The general case lies between these two extremes: there is one such $E_k$ for each node $\alpha_k$, and convolution with it extracts from $p$ its component in the generalized eigenspace $V_k$ of $D$ (Proposition~\ref{prop:idempotents}). This is what allows us to read the multiplicities $m_k=\dim V_k$ off the product alone (Corollary~\ref{cor:invariant}).

Let us fix the terminology. An element $a$ of an algebra is \textbf{idempotent} if $a^2=a$; two idempotents $a,b$ are \textbf{orthogonal} if $ab=0$; and a nonzero idempotent is \textbf{primitive} if it is not the sum of two nonzero orthogonal idempotents. The idempotents of the jet algebras are explicit: for $0\le k\le r$, let
\begin{equation}\label{eq:modelidempotents}
	\epsilon_k :=\bigl( \vec 0,\dots,\vec 0,\underbrace{(1,0,\dots,0)}_{\text{block }k},\vec 0,\dots,\vec 0\bigr) \in\bigoplus_{j=0}^{r}\mathcal J_{m_j}
\end{equation}
be the tuple whose $k$-th block is the identity $(1,0,\dots,0)$ of $\mathcal J_{m_k}$ and whose other blocks vanish.

\begin{lemma}[Idempotents of the model]\label{lem:modelidempotents}
	The idempotents of $\bigoplus_{j=0}^{r}\mathcal J_{m_j}$ are exactly the sums $\epsilon_S:=\sum_{k\in S}\epsilon_k$, $S\subseteq\{0,\dots,r\}$, and the primitive ones are $\epsilon_0,\dots,\epsilon_r$.
\end{lemma}
\begin{proof}
	An idempotent $a$ of $\mathcal J_m$ has $a_0\in\{0,1\}$. If $a_0=0$, then $a$ is nilpotent by \eqref{eq:jetlocal}, so $a=a^{\ast m}=0$; if $a_0=1$, the same applies to the idempotent $1-a$, so $a=1$. Since idempotency in a direct sum is tested block by block, the idempotents are the $\epsilon_S$. Moreover, $\epsilon_S\ast\epsilon_T=\epsilon_{S\cap T}$, so $\epsilon_S$ and $\epsilon_T$ are orthogonal if and only if $S\cap T=\emptyset$, and then $\epsilon_S+\epsilon_T=\epsilon_{S\cup T}$. Hence $\epsilon_S$ is primitive if and only if $S$ has exactly one element.
\end{proof}

We now locate the primitive idempotents of $(\P_n,\conv_n)$ inside $\P_n$. By Lemma~\ref{lem:CRT}, for each $0\le k\le r$ there is a unique $\varepsilon_k\in\C[z]$ with $\deg\varepsilon_k\le n$ and $\mathcal J^{\omega}([\varepsilon_k])=\epsilon_k$, that is,
\begin{equation}\label{eq:epsiloncongruence}
	\varepsilon_k\equiv1\bmod(z-\alpha_k)^{m_k}, \qquad \varepsilon_k\equiv0\bmod(z-\alpha_j)^{m_j}\quad(j\neq k).
\end{equation}
Explicitly, with
\begin{equation}\label{primitiveidemp1}
	\varrho_k(z):=\frac{\omega(z)}{(z-\alpha_k)^{m_k}},
\end{equation}
$\varepsilon_k$ is $\varrho_k$ times the Taylor polynomial of $1/\varrho_k$ at $\alpha_k$ of degree $m_k-1$:
\begin{equation*}
	\varepsilon_k(z)=\varrho_k(z) \sum_{j=0}^{m_k-1}\frac{1}{j!} \left(\frac{1}{\varrho_k}\right)^{(j)}(\alpha_k)\,(z-\alpha_k)^j ;
\end{equation*}
in the Lagrange case these are the basic Lagrange polynomials
\[
\varepsilon_k(z)=\frac{\omega(z)}{\omega'(\alpha_k)\,(z-\alpha_k)} .
\]

\begin{proposition}[Primitive idempotents]\label{prop:idempotents}
	Let $(D,e_n)$ be a cyclic pair on $\P_n$, and put
	\begin{equation}\label{eq:Ek}
		E_k:=\varepsilon_k(D)\,e_n=\Phi_{e_n}([\varepsilon_k]), \qquad 0\le k\le r .
	\end{equation}
	\begin{enumerate}[label=\textup{(\roman*)},leftmargin=2.4em]
		\item The operator $\varepsilon_k(D)$ is the projection $P_k$ of $\P_n$ onto the generalized eigenspace $V_k$, defined in \eqref{eq:geneigen}, along $\bigoplus_{j\neq k}V_j$. Thus $E_k=P_ke_n$ is the component of $e_n$ in $V_k$, and $e_n=E_0+\dots+E_r$.
		\item $\mathcal J(E_k)=\epsilon_k$. Consequently,
		\begin{equation}\label{eq:Ekrelations}
			E_j\conv_nE_k=\delta_{jk}E_k ,
		\end{equation}
		the elements $E_0,\dots,E_r$ are the primitive idempotents of $(\P_n,\conv_n)$, and its idempotents are exactly the sums $\sum_{k\in S}E_k$, $S\subseteq\{0,\dots,r\}$.
		\item $E_k\conv_np=P_kp$ for every $p\in\P_n$. Hence $V_k=E_k\conv_n\P_n$ is an ideal of $(\P_n,\conv_n)$, and every $p\in\P_n$ has the expansion
		\begin{equation}\label{eq:jetbasis}
			p=\sum_{k=0}^{r}\sum_{j=0}^{m_k-1} \frac{\hat p^{(j)}(\alpha_k)}{j!}\,(D-\alpha_kI)^jE_k ,
		\end{equation}
		whose coefficients are the entries of $\mathcal J(p)$.
		\item In the Lagrange case, $E_0,\dots,E_n$ is a basis of eigenvectors of $D$, $DE_k=\alpha_kE_k$; it is the unique such basis whose elements sum to $e_n$. In this basis,
		\[
		p=\sum_{k=0}^{n}\hat p(\alpha_k)\,E_k, \qquad p\conv_nq=\sum_{k=0}^{n}\hat p(\alpha_k)\,\hat q(\alpha_k)\,E_k .
		\]
	\end{enumerate}
\end{proposition}
\begin{proof}
By \eqref{eq:epsiloncongruence} the jet of $\varepsilon_k$ is $1$ on the $k$-th block and zero on every other block. Thus $\mathcal J(E_k)=\epsilon_k$, and the assertions about idempotents follow from Lemma~\ref{lem:modelidempotents}. The same congruences, applied to \eqref{eq:localtaylor}, give $\varepsilon_k(D)|_{V_j}=\delta_{jk}I$. Hence $E_k=P_ke_n$ and $E_k\conv_np=\varepsilon_k(D)p=P_kp$.

Now $P_kp=\hat p(D)E_k$. Expanding $\hat p$ at $\alpha_k$ on $V_k$ and summing over $k$ gives \eqref{eq:jetbasis}. In the simple-node case each $V_k$ is a line. The component $P_ke_n=E_k$ is then forced in any decomposition of $e_n$ into eigenvectors, and the two formulas in (iv) follow by evaluation at the nodes.
\end{proof}

\begin{example}[The idempotents of $\muls_n$]\label{ex:multidempotents}
	For the pair $(x\partial_x,(x-1)^n)$ of Example~\ref{ex:euler} the nodes are $\alpha_k=k$, $0\le k\le n$, and the polynomials \eqref{eq:epsiloncongruence} are the basic Lagrange polynomials for these nodes,
	\[
	\varepsilon_k(z)=\prod_{j\neq k}\frac{z-j}{k-j},\qquad \varepsilon_k(i)=\delta_{ik},\qquad 0\le i,k\le n .
	\]
	Since $x\partial_x\,x^i=i\,x^i$, the operator $P_k=\varepsilon_k(x\partial_x)$ maps $x^i$ to $\delta_{ik}x^k$: it sends $p(x)=\sum_ip_ix^i$ to its term $p_kx^k$, and $V_k$ is the line spanned by $x^k$. Applying $P_k$ to the unit we get
	\[
	E_k(x)=(-1)^{n-k}\binom nk\,x^k,\qquad E_0+\dots+E_n=(x-1)^n ,
	\]
	so that the decomposition of the unit into primitive idempotents is just the binomial formula, and assertion \textup{(iii)} of Proposition~\ref{prop:idempotents} reads $p\muls_nE_k=p_kx^k$. Since $\hat p(k)=(-1)^{n-k}p_k/\binom nk$, the two formulas in \textup{(iv)} are the expansion of $p$ in monomials and \eqref{eq:ssnorm}: in the basis $E_0,\dots,E_n$, the convolution $\muls_n$ is the coordinatewise product. The remaining idempotents are the partial sums $E_S=\sum_{k\in S}E_k$ of the binomial expansion, $S\subseteq\{0,\dots,n\}$, with $p\muls_nE_S=\sum_{k\in S}p_kx^k$. For instance, the sum over the even indices is
	\[
	E_{\mathrm{ev}}=\tfrac12\bigl[(x-1)^n+(-1)^n(x+1)^n\bigr], \qquad p\muls_nE_{\mathrm{ev}}=\tfrac12\bigl[p(x)+p(-x)\bigr],
	\]
	the even part of $p$. Notice that $E_{\mathrm{ev}}=x^2+1$ for $n=2$: an idempotent need not be real-rooted, even though the unit is.
\end{example}

We close the section with the converse of the last assertion of Theorem~\ref{cor:structure}.

\begin{corollary}[The multiplicities are an invariant]\label{cor:invariant}
	Let $m_0,\dots,m_r\ge1$ and $m'_0,\dots,m'_{r'}\ge1$. If the algebras $\bigoplus_{j=0}^{r}\mathcal J_{m_j}$ and $\bigoplus_{j=0}^{r'}\mathcal J_{m'_j}$ are isomorphic, then $r'=r$ and $(m'_0,\dots,m'_r)$ is a reordering of $(m_0,\dots,m_r)$. In particular, two such algebras $(\P_n,\conv_n)$ are isomorphic if and only if their tuples of multiplicities agree up to permutation of the entries.
\end{corollary}

\begin{proof}
	By Lemma~\ref{lem:modelidempotents}, an algebra isomorphism $\phi$ maps the primitive idempotents $\epsilon_0,\dots,\epsilon_r$ of the first algebra bijectively onto the primitive idempotents $\epsilon'_0,\dots,\epsilon'_{r'}$ of the second. Hence $r'=r$ and $\phi(\epsilon_k)=\epsilon'_{\sigma(k)}$ for a permutation $\sigma$. Moreover, $\phi$ maps the ideal generated by $\epsilon_k$, which is the summand of index $k$ and has dimension $m_k$, onto the ideal generated by $\epsilon'_{\sigma(k)}$, of dimension $m'_{\sigma(k)}$. Thus $m'_{\sigma(k)}=m_k$ for all $k$. The last assertion follows from Theorem~\ref{cor:structure}.
\end{proof}

\subsection{Distinguished generators}\label{sec:markedgen}

The multiplicities determine the algebra up to isomorphism. To recover the nodes themselves one needs to specify a generator. Let $\star$ be a commutative, associative product on $\P_n$ with identity $1_\star$, and write $M_g^\star p=g\star p$. By Lemma~\ref{lem:regular}(iii), $g$ generates this algebra precisely when
\[
\P_n=\Span\{g^{\star j}:0\le j\le n\},\qquad g^{\star0}:=1_\star,
\]
and these $n+1$ elements form a basis (and thus, the minimal polynomial of $g$ has degree $n+1$).

\begin{definition} \label{def:marked}
	A \textbf{marked algebra} on $\P_n$ is a pair $(\star,g)$ formed by a bilinear, commutative, associative product $\star$ on $\P_n$ with identity $1_\star\in\P_n$, and an element $g\in\P_n$ that generates $(\P_n,\star)$. We call $g$ the \textbf{distinguished generator} of the marked algebra.
\end{definition}

For a cyclic pair $(D,e_n)$, the distinguished generator of $(\P_n,\conv_n)$ is
\begin{equation}\label{eq:distgen}
	g:=De_n ;
\end{equation}
Proposition~\ref{lem:generator} below justifies the terminology. Furthermore, in this case, by \eqref{eq:Phiintertwine},  $g=\Phi_{e_n}([z])$, which shows that the symbol of $g$ is the remainder of $z$ modulo $\omega$:
\begin{equation}\label{eq:remainderG}
\hat g(z)=\begin{cases}
z, &  \text{if } n\ge1,  \\
\alpha_0, & \text{if } n=0,
\end{cases}
\end{equation}
or in jet coordinates,
\begin{equation}\label{eq:jetgen}
	\mathcal J(g)=\bigl((\alpha_k,1,0,\dots,0)\bigr)_{0\le k\le r},
\end{equation}
where the $k$-th block is to be read as $(\alpha_k)$ when $m_k=1$.

\begin{proposition} \label{lem:generator}
	\leavevmode
	\begin{enumerate}[label=\textup{(\roman*)},leftmargin=2.4em]
		\item Let $(D,e_n)$ be a cyclic pair and $g:=De_n$. Then $D$ is $\conv_n$-multiplication by $g$, that is, $D=M_g$; equivalently,
		\begin{equation}\label{eq:centroid}
			D(p\conv_n q)=(Dp)\conv_n q=p\conv_n(Dq),\qquad p,q\in\P_n .
		\end{equation}
		Consequently,
		\begin{equation}\label{eq:powersg}
			g^{\conv_n j}=D^je_n\qquad(j\ge0),
		\end{equation}
		so $g$ generates $(\P_n,\conv_n)$, the pair $(\conv_n,g)$ is a marked algebra, and the minimal polynomial of $g$ in $(\P_n,\conv_n)$ is the nodal polynomial $\omega$ of $D$. In particular, the nodes and their multiplicities are determined by the marked algebra $(\conv_n,g)$ alone, with no further reference to $D$.
		\item \textup{(Uniqueness.)} With $(D,e_n)$ and $g$ as in \textup{(i)}, $\conv_n$ is the only bilinear, commutative, associative product on $\P_n$ with identity $e_n$ for which $D$ is multiplication by $g$.
		\item \textup{(Exhaustiveness.)} Conversely, let $(\star,g)$ be a marked algebra on $\P_n$. Then $(M^\star_g,1_\star)$ is a cyclic pair, $M^\star_g1_\star=g$, and the convolution of this pair is $\star$. Hence the assignments
		\[
		(D,e_n)\longmapsto(\conv_{D,e_n},\,De_n), \qquad (\star,g)\longmapsto(M^\star_g,\,1_\star),
		\]
		are mutually inverse bijections between cyclic pairs on $\P_n$ and marked algebras on $\P_n$.
	\end{enumerate}
\end{proposition}
\begin{proof}
	(i) For $p=\hat p(D)e_n$, equation~\eqref{eq:operator-product} gives $g\conv_np=(z\hat p)(D)e_n=Dp$, so $M_g=D$. Associativity and commutativity then imply \eqref{eq:centroid}; conversely, \eqref{eq:centroid} with $p=e_n$ reads $Dq=g\conv_nq$. Lemma~\ref{lem:regular}(iii) gives \eqref{eq:powersg}, and cyclicity shows that these powers span $\P_n$. Finally, by Lemma~\ref{lem:regular}(ii), the minimal polynomial of $g$ is that of $M_g=D$, namely $\omega$ (Definition~\ref{def:nodalpoly}).

	(ii) Any product $\star$ satisfying the hypotheses has $D^je_n=g^{\star j}$ and hence $D^je_n\star D^ke_n=D^{j+k}e_n$. The vectors $\{D^je_n:0\le j\le n\}$ form a basis, so bilinearity determines the product uniquely. The convolution has these same basis products.

	(iii) Lemma~\ref{lem:regular}(iii) makes $1_\star$ cyclic for $M_g^\star$, and $M_g^\star1_\star=g$. Applying (ii) to this pair identifies its convolution with $\star$. The assignments return their initial data because $M_g=D$ by (i) and $M_g^\star1_\star=g$.
\end{proof}

	The word ``distinguished'' refers to a generator retained as part of the data: the product alone does not single one out, since $(\P_n,\conv_n)$ has other generators (Proposition~\ref{prop:generators} below), and replacing $g$ by one of them moves the nodes while keeping the multiplicities (Corollary~\ref{cor:changegen} below). Note also that the correspondence in Proposition~\ref{lem:generator}(iii) concerns structures on the fixed vector space $\P_n$, before any quotient by isomorphism or similarity is taken.

The element $g$ defined by \eqref{eq:distgen} is not the only generator of $(\P_n,\conv_n)$. The jet coordinates describe all of them.

\begin{proposition}[Generators]\label{prop:generators}
	For $h\in\P_n$, the following are equivalent:
	\begin{enumerate}[label=\textup{(\alph*)},topsep=2pt,itemsep=1pt]
		\item $h$ generates $(\P_n,\conv_n)$, i.e.\ $\P_n=\Span\{h^{\conv_n j}:0\le j\le n\}$;
		\item the values $\hat h(\alpha_0),\dots,\hat h(\alpha_r)$ are pairwise distinct, and $\hat h'(\alpha_k)\neq0$ for every $k$ with $m_k\ge2$:
		\begin{equation}\label{eq:gencondition}
			\hat h(\alpha_j)\neq\hat h(\alpha_k)\quad(j\neq k), \qquad \hat h'(\alpha_k)\neq0\quad\text{if } m_k\ge2 .
		\end{equation}
				\item the operator $M_h=\hat h(D)$ is cyclic on $\P_n$.
	\end{enumerate}
\end{proposition}
	In jet coordinates \eqref{eq:jetmap}, \textup{(b)} says that the constant terms of the blocks of $\mathcal J(h)$ are pairwise distinct and that the first-order term of every block of length $\ge2$ is nonzero.
\begin{proof}
Let $\mu_h$ be the minimal polynomial of $h$. Its degree is the dimension of the subalgebra generated by $h$. Since $M_hp=\hat h(D)p$ by \eqref{eq:operator-product}, and $M_h$ has the same minimal polynomial as $h$ (Lemma~\ref{lem:regular}), both (a) and (c) say that $\deg\mu_h=n+1$.

To decide when this happens, write the $k$-th jet of $\hat h$ as $c_k+v_k(u)$, where $c_k=\hat h(\alpha_k)$. Let $\nu_k$ be the order of $v_k$, taking $\nu_k=m_k$ for the zero jet. A nonzero jet of order $\nu_k$ is $u^{\nu_k}$ times a unit, so the nilpotency index of $v_k$ is $d_k=\lceil m_k/\nu_k\rceil$, also when $v_k=0$. The minimal polynomial on this block is therefore $(z-c_k)^{d_k}$. Taking the least common multiple over all blocks gives
\[
 \mu_h(z)=\prod_{c\in\{c_0,\ldots,c_r\}} (z-c)^{\max_{k:\,c_k=c}d_k}.
\]
Its degree is at most $\sum_k d_k\le\sum_k m_k=n+1$. Equality in the first bound requires all $c_k$ to be distinct. Equality in the second requires $\nu_k=1$ at every multiple node, or equivalently $\hat h'(\alpha_k)\ne0$ there. Together these are exactly \eqref{eq:gencondition}.
\end{proof}

In the two extreme cases of Definition~\ref{def:twocases}, Proposition~\ref{prop:generators} reads as follows: in the Lagrange case, $h$ generates $(\P_n,\conv_n)$ if and only if the $n+1$ coordinates $\hat h(\alpha_k)$ of $\mathcal J(h)$ are pairwise distinct; in the Taylor case with $n\ge1$, if and only if $\hat h'(\alpha_0)\neq0$. For $n=0$ both conditions in (b) are vacuous, and indeed every element of the one-dimensional algebra, including $0$, generates it, since $h^{\conv_0 0}=e_0$.

\subsection{Flag-preserving operators and coherent units}\label{sec:newnode}

The finite free convolutions of different degrees are linked by degree-lowering identities. For the additive convolution, \cite[Lemma 1.16]{MSS} and \cite[Remark 3.3]{AFPU} give, for $p,q\in\P_n$,
\begin{equation}\label{eq:mssadd}
	p\adds_nx^{n-1}=\tfrac1n\,\partial_xp, \qquad \tfrac1n\,\partial_x(p\adds_nq) =\bigl(\tfrac1n\,\partial_xp\bigr)\adds_{n-1}\bigl(\tfrac1n\,\partial_xq\bigr).
\end{equation}
For the multiplicative convolution, let $\mathcal D_0p:=np-x\partial_xp$ be the polar derivative of $p$ at the origin with respect to the degree $n$. From \cite[Lemma 4.9]{MSS} one deduces that
\begin{equation}\label{eq:mssmult}
	p\muls_n(x-1)^{n-1}=-\tfrac1n\,\mathcal D_0p, \qquad -\tfrac1n\,\mathcal D_0(p\muls_nq) =\bigl(-\tfrac1n\,\mathcal D_0p\bigr)\muls_{n-1} \bigl(-\tfrac1n\,\mathcal D_0q\bigr).
\end{equation}
In each formula the second factor, $x^{n-1}$ or $(x-1)^{n-1}$, is the unit in the preceding degree. Convolution by this polynomial is the normalized operator $(D-\lambda_nI)/n$, with $\lambda_n=0$ for differentiation and $\lambda_n=n$ for the Euler operator. The reason why it is a homomorphism becomes clear on symbols: dropping from degree $n$ to degree $n-1$ amounts to reducing modulo a divisor of the nodal polynomial. To see this directly, it is convenient to choose the units in successive degrees with compatible normalizations.

Throughout this subsection, let $D\in\End(\C[x])$ preserve every $\P_n$, where $\P_{-1}:=\{0\}$. Then the matrix of $D|_{\P_n}$ in the basis $1,x,\dots,x^n$ is upper triangular, with diagonal entries $\lambda_k=[x^k](Dx^k)$, $k=0, 1, \dots, n$. Hence
\begin{equation*}
	\omega_n(z):=\prod_{k=0}^{n}(z-\lambda_k)=\chi_{D|_{\P_n}}(z), \qquad \omega_{-1}:=1,
\end{equation*}
so that
\begin{equation}\label{eq:nested}
	\omega_n(z)=\omega_{n-1}(z)\,(z-\lambda_n), \qquad (D-\lambda_nI)\,\P_n\subseteq\P_{n-1}.
\end{equation}
In contrast with the distinct nodes $\alpha_k$ of Section~\ref{sec:conventions}, the list $\lambda_0,\lambda_1,\dots$ may contain repetitions, and its order is prescribed by the flag.

\begin{definition}\label{def:coherent}
	A sequence $(e_n)_{n\ge0}$, $e_n\in\P_n$, is \textbf{coherent} for $D$ if each $e_n$ is cyclic for $D|_{\P_n}$ and
	\[
	(D-\lambda_nI)\,e_n=e_{n-1},\qquad n\ge0,
	\]
	with $e_{-1}:=0$. For a coherent sequence we write $\conv_n:=\conv_{D|_{\P_n},e_n}$.
\end{definition}

\begin{lemma}\label{lem:coherentdegree}
	Let $e_n\in\P_n$, $n\ge0$, satisfy $(D-\lambda_nI)\,e_n=e_{n-1}$ for every $n\ge0$, with $e_{-1}:=0$. Then $(e_n)_{n\ge0}$ is coherent if and only if $\deg e_n=n$ for every $n\ge0$.
\end{lemma}
\begin{proof}
	A cyclic vector for $D|_{\P_n}$ does not lie in the invariant subspace $\P_{n-1}$, so it has degree $n$. Conversely, the recurrence places $e_0,\dots,e_n$ in the Krylov space of $e_n$, and these polynomials form a basis of $\P_n$ if their degrees are $0,\dots,n$.
\end{proof}

\begin{theorem}\label{thm:phi}
	Let $(e_n)_{n\ge0}$ be a coherent sequence for $D$. For $n\ge1$, define
	\[
	\Psi_n:=(D-\lambda_nI)|_{\P_n}\colon\P_n\to\P_{n-1}.
	\]
	Then:
	\begin{enumerate}[label=\textup{(\roman*)},leftmargin=2.4em]
		\item $\Psi_n$ is convolution with the unit of degree $n-1$:
\begin{equation}\label{eq:phi}
	\Psi_n\,p=(D-\lambda_nI)\,p=e_{n-1}\conv_np,\qquad p\in\P_n .
\end{equation}
The element $e_{n-1}\in\P_n$ has symbol $z-\lambda_n$ with respect to $(D|_{\P_n},e_n)$ and generates $(\P_n,\conv_n)$.
\item $\Psi_n$ is a surjective homomorphism of unital algebras $(\P_n,\conv_n)\to(\P_{n-1},\conv_{n-1})$: for all $p,q\in\P_n$,
\begin{equation}\label{eq:identt}
	\Psi_n(p\conv_n q)=(\Psi_n p)\conv_{n-1}(\Psi_n q), \qquad \Psi_ne_n=e_{n-1}.
\end{equation}
On symbols it is reduction modulo $\omega_{n-1}$: if $\hat p$ is the symbol of $p$ with respect to $(D|_{\P_n},e_n)$, then the symbol of $\Psi_np$ with respect to $(D|_{\P_{n-1}},e_{n-1})$ is $\hat p\bmod\omega_{n-1}$. Its kernel is the eigenline of $D|_{\P_n}$ for $\lambda_n$, spanned by $\omega_{n-1}(D)\,e_n$. In particular, $\conv_{n-1}$ is determined by $\conv_n$ and $e_{n-1}$.
	\end{enumerate}
\end{theorem}
\begin{proof}
	Since $\Psi_n$ commutes with $D$, the coherence relation gives
	\begin{equation}\label{eq:stepdowncyclic}
		\Psi_n\bigl(a(D)\,e_n\bigr)=a(D)\,e_{n-1},\qquad a\in\C[z].
	\end{equation}

The symbol of $e_{n-1}$ in degree $n$ is $z-\lambda_n$, which generates $\C[z]/(\omega_n)$. Multiplication by this symbol gives \eqref{eq:phi}. By \eqref{eq:stepdowncyclic}, changing the target to degree $n-1$ identifies $\Psi_n$ with the quotient map
\[
 \C[z]/(\omega_n)\longrightarrow\C[z]/(\omega_{n-1}).
\]
This is a surjective unital homomorphism with kernel spanned by $[\omega_{n-1}]$. The image of its kernel under $\Phi_{e_n}$ in the source space is the eigenline spanned by $\omega_{n-1}(D)e_n$, since $(z-\lambda_n)\omega_{n-1}=\omega_n$. Finally, surjectivity makes \eqref{eq:identt} a formula for the product on $\P_{n-1}$.
\end{proof}

Formulas \eqref{eq:phi} and \eqref{eq:identt} generalize the identities in \eqref{eq:mssadd} and \eqref{eq:mssmult}.

\begin{remark}[Normalization]\label{rem:normalization}
	Suppose that each $e_n$ is cyclic for $D|_{\P_n}$ and that $(D-\lambda_nI)\,e_n=c_n\,e_{n-1}$ with $c_n\neq0$, $n\ge1$. Then the statement and the proof of Theorem~\ref{thm:phi} remain valid for $\Psi_n:=c_n^{-1}(D-\lambda_nI)|_{\P_n}$, the symbol of $e_{n-1}$ being $(z-\lambda_n)/c_n$. For $D=\partial_x$, $e_n=x^n$ and for $D=x\partial_x$, $e_n=(x-1)^n$ we have $c_n=n$, and \eqref{eq:phi} and \eqref{eq:identt} are exactly \eqref{eq:mssadd} and \eqref{eq:mssmult}.
\end{remark}

By Definition~\ref{def:coherent}, a coherent sequence can exist only if every restriction $D|_{\P_n}$ is cyclic. We now show that this condition is also sufficient, and we describe all coherent sequences.

\begin{proposition}\label{thm:tower}
	Let $D$ preserve the polynomial flag, with $\lambda_n$ and $\omega_n$ as in \eqref{eq:nested}.
	\begin{enumerate}[label=\textup{(\roman*)},leftmargin=2.4em]
		\item \textup{(Lower units.)} Let $N\ge0$ and let $e_N$ be cyclic for $D|_{\P_N}$. For each $0\le j\le N$, the vector
\[
e_j:=\Big(\frac{\omega_N}{\omega_j}\Big)(D)\,e_N
\]
is cyclic for $D|_{\P_j}$; in particular, $D|_{\P_j}$ is cyclic for every $j\le N$. These vectors satisfy $(D-\lambda_jI)\,e_j=e_{j-1}$ for $0<j\le N$ and $(D-\lambda_0I)\,e_0=0$, and they are determined by $e_N$ through these relations.
		\item \textup{(Upper units.)} Let $n\ge1$, assume that $D|_{\P_n}$ is cyclic, and let $e_{n-1}$ be cyclic for $D|_{\P_{n-1}}$. The solutions $e\in\P_n$ of
		\begin{equation}\label{eq:lift}
			(D-\lambda_nI)\,e=e_{n-1}
		\end{equation}
		form a line $e^*+\C v$, where $e^*$ is any solution and $v$ is an eigenvector of $D|_{\P_n}$ for $\lambda_n$. A solution is cyclic for $D|_{\P_n}$ if and only if it does not lie in $\P_{n-1}$. If $\lambda_n\in\{\lambda_0,\dots,\lambda_{n-1}\}$, every solution is cyclic; otherwise, exactly one solution fails to be cyclic.
		\item Consequently, if every restriction $D|_{\P_n}$ is cyclic, any prescribed cyclic vector $e_N\in\P_N$ belongs to a coherent sequence. Its terms $e_j$, $j<N$, are determined by $e_N$, while each $e_n$, $n>N$, is determined by $e_{n-1}$ up to the addition of a multiple of an eigenvector of $D|_{\P_n}$ for $\lambda_n$.
	\end{enumerate}
\end{proposition}
\begin{proof}
	(i) Each factor $D-\lambda_iI$ maps $\P_i$ into $\P_{i-1}$, so $e_j\in\P_j$. Since $e_N$ is cyclic, for $a\in\C[z]$,
	\[
	a(D)\,e_j=0 \quad\Longleftrightarrow\quad \omega_N\Big| a\,\frac{\omega_N}{\omega_j} \quad\Longleftrightarrow\quad \omega_j\mid a.
	\]
	Thus the Krylov space of $e_j$ has dimension $j+1$ and equals $\P_j$. The recurrence follows from \eqref{eq:nested}; at $j=0$ the recurrence reads $\omega_N(D)\,e_N=0$.

	(ii) Put $A:=(D-\lambda_nI)|_{\P_n}$. Since $D|_{\P_n}$ is cyclic and $\lambda_n$ is one of its eigenvalues, $\dim\ker A=1$; by \eqref{eq:nested}, $A\P_n=\P_{n-1}$. Hence the solutions of \eqref{eq:lift} form a line $e^*+\ker A$. Let $e$ be a solution. Its Krylov space contains $e_{n-1}$, hence $\P_{n-1}$; so $e$ is cyclic if $e\notin\P_{n-1}$, and it is not cyclic if $e\in\P_{n-1}$, because $\P_{n-1}$ is $D$-invariant. It remains to count the solutions in $\P_{n-1}$. If $\lambda_n\notin\{\lambda_0,\dots,\lambda_{n-1}\}$, then $A|_{\P_{n-1}}$ is invertible, and there is exactly one. Otherwise, $A\P_{n-1}$ is a proper $D$-invariant subspace of $\P_{n-1}$ and cannot contain the cyclic vector $e_{n-1}$, so there is none.

	(iii) This follows from (i) and from successive applications of (ii).
\end{proof}

\begin{example}[Appell sequences]\label{ex:appell}
	For $D=\partial_x$ all $\lambda_n$ vanish, and a sequence $(e_n)$ is coherent if and only if $e_0$ is a nonzero constant and $e_n'=e_{n-1}$ for $n\ge1$. Recall that a sequence of polynomials $(A_n)_{n\ge0}$ with $\deg A_n=n$ is an \emph{Appell sequence} if $A_n'=nA_{n-1}$ for $n\ge1$; see, e.g., \cite[\S 2.5]{Roman1984}. Thus the coherent sequences for $\partial_x$ are exactly the sequences $e_n=A_n/n!$, with $(A_n)$ an Appell sequence; the freedom in Proposition~\ref{thm:tower}\textup{(ii)} is the constant of integration, and $e_n=x^n/n!$ corresponds to the choice $e_n(0)=0$ for $n\ge1$.
\end{example}

\begin{example}\label{ex:eulercoherent}
	For $D=x\partial_x$ we have $\lambda_n=n$, so every $\lambda_n$ is new. Comparing coefficients in $(x\partial_x-nI)\,e_n=e_{n-1}$ shows that the sequences satisfying this recurrence are
	\[
	e_n=\sum_{k=0}^{n}\frac{(-1)^{n-k}}{(n-k)!}\,t_k\,x^k,\qquad n\ge0,
	\]
	with arbitrary $t_0,t_1,\dots\in\C$. By Lemma~\ref{lem:coherentdegree}, such a sequence is coherent if and only if every $t_k$ is nonzero. The freedom in Proposition~\ref{thm:tower}\textup{(ii)} is the coefficient $t_n$ of the eigenvector $x^n$, and $t_n=0$ gives the unique solution of \eqref{eq:lift} that is not cyclic. The choice $t_k=1/k!$ gives $e_n=(x-1)^n/n!$.
\end{example}

\begin{corollary}\label{cor:lowerunits}
	Let $(e_n)_{n\ge0}$ be a coherent sequence for $D$, and let $n\ge0$.
	\begin{enumerate}[label=\textup{(\roman*)},leftmargin=2.4em]
		\item For $0\le j\le n$ and $p\in\P_n$,
		\begin{equation}\label{eq:lowerunit}
			e_j\conv_np=\prod_{i=j+1}^{n}(D-\lambda_iI)\,p .
		\end{equation}
		\item By linearity, if $q=\sum_{j=0}^{n}\beta_j\,e_j$, then
		\begin{equation}\label{eq:newtonconv}
			p\conv_nq=\sum_{j=0}^{n}\beta_j\prod_{i=j+1}^{n}(D-\lambda_iI)\,p, \qquad p\in\P_n .
		\end{equation}
		\item For $0\le j\le n$, $\P_j$ is the ideal of $(\P_n,\conv_n)$ generated by $e_j$, and we obtain a degree reduction formula:
		\begin{equation}\label{eq:absorption}
			p\conv_nr=(p\conv_n e_j)\conv_jr, \qquad p\in\P_n,\ r\in\P_j .
		\end{equation}
	\end{enumerate}
    In the normalization of Remark~\ref{rem:normalization}, each factor $D-\lambda_iI$ in \eqref{eq:lowerunit} and \eqref{eq:newtonconv} must be replaced by $\frac{1}{c_i}(D-\lambda_iI)$.
\end{corollary}
\begin{proof}
	Iterating the coherence relation of Definition~\ref{def:coherent} gives $e_j=(\frac{\omega_n}{\omega_j})(D)\,e_n$ (cf.\ Proposition~\ref{thm:tower}\textup{(i)}), so the symbol of $e_j$ with respect to $(D|_{\P_n},e_n)$ is $\omega_n/\omega_j$, and \eqref{eq:operator-product} gives \textup{(i)}. Since $\deg e_j=j$, the polynomials $e_0,\dots,e_n$ form a basis of $\P_n$, and \textup{(ii)} follows from \textup{(i)} by linearity. For \textup{(iii)}, write $r=\sum_{i\le j}\beta_ie_i$ and apply \textup{(ii)} in degrees $n$ and $j$, using $\omega_n/\omega_i=(\omega_j/\omega_i)(\omega_n/\omega_j)$. Finally, by \textup{(i)} and the cyclicity of $e_n$ and $e_j$,
	\[
	e_j\conv_n\P_n =\Bigl(\frac{\omega_n}{\omega_j}\Bigr)(D)\,\P_n =\{a(D)\,e_j:a\in\C[z]\} =\P_j,
	\]
	which proves the ideal assertion.
\end{proof}

For $\adds_n$, \eqref{eq:newtonconv} and \eqref{eq:absorption} yield $$p\adds_nq=\frac1{n!}\sum_{j=0}^{n}q^{(j)}(0)\,p^{(n-j)}, \qquad p\adds_nr=\frac{j!}{n!}\,p^{(n-j)}\adds_jr,$$ for $p,q\in\P_n$ and $r\in\P_j$. The former is the classical formula from \cite[eq.~(26)]{Ma21}, while the latter follows from iterating \cite[Lemma 1.16]{MSS}.

For $\muls_n$, with the units $(x-1)^j$ and $c_i=i$, the coordinates are $\beta_j=q^{(j)}(1)/j!$. Then the degree reduction \eqref{eq:absorption} is attained by repeatedly applying polar differentiation; see \cite[Lemma 4.1]{PZ}, which follows from iterating \cite[Lemma 4.9]{MSS}. In this case, since $\prod_{i=j+1}^{n}(x\partial_x-iI)=x^{n+1}\partial_x^{\,n-j}x^{-j-1}$ on $\P_n$, we get
\begin{align*}\label{eq:multtaylor}
	p\muls_nq&=\frac{1}{n!}\sum_{j=0}^{n}q^{(j)}(1)\; x^{n+1}\partial_x^{\,n-j}\bigl(x^{-j-1}p\bigr), \qquad p,q\in\P_n \\
	p\muls_nr&=\frac{j!}{n!}\Bigl(x^{n+1}\partial_x^{\,n-j}\bigl(x^{-j-1}p\bigr)\Bigr)\muls_jr \qquad p\in\P_n,  r\in\P_j.
\end{align*}

\section{Relating different convolutions}\label{sec:relating}

Fix the degree bound $n$. On $\P_n$ two cyclic pairs may give the same product even when their operators have different eigenvalues. Conversely, keeping $D$ and changing its cyclic vector may change the product. We shall compare the pairs themselves, their products, and the linear maps that carry one to the other. Table~\ref{tab:relationsummary} gives the criteria. We write $\Phi_{D,e}$ and $\conv_{D,e}$ when both entries of the pair matter.

Two variables should not be confused. The symbols $\hat p(z)$ and the nodal polynomial $\omega(z)$ live in the spectral variable $z$, and the nodes are the roots of $\omega$; the polynomials $p(x)$ and their zeros live in the variable $x$. Since $p=\hat p(D)e_n$, the same symbol is represented by different polynomials for different cyclic pairs, so a map between two pairs may preserve the symbols, and hence the nodes, and still move the zeros. For instance, the map $x^k\mapsto x(x-1)\cdots(x-k+1)$ of Section~\ref{sec:umbral} does so, and it replaces the $n$-fold zero of $x^n$ by the simple zeros $0,1,\dots,n-1$.

\begin{table}[htbp]
	\small
	\renewcommand{\arraystretch}{1.3}
	\begin{tabular}{@{}>{\raggedright\arraybackslash}p{3.0cm}>{\raggedright\arraybackslash}p{3.8cm}>{\raggedright\arraybackslash}p{3.2cm}>{\raggedright\arraybackslash}p{3.2cm}@{}}
		\toprule
		relation/operation & realized by & preserves & classified by\\
		\midrule
		linear conjugacy & $T\in\operatorname{GL}(\P_n)$ multiplicative & algebra structure & $\mathbf m$ up to order\\
		intertwining & $TD_1=D_2T$, $Te_1=e_2$ & nodes, symbols, product & $\omega$\\
		products that are twists of each other & $D_1D_2=D_2D_1$ & multiplication operators, $\mathbf m$ & the algebra $\C[D]\subseteq\End(\P_n)$\\
		\midrule
		change of generator & $(D,e_n)\mapsto(\hat h(D),e_n)$ & product, unit, $\mathbf m$ & generators $h$ of $(\P_n,\conv_n)$\\
		twist & $(D,e_n)\mapsto(D,u)$ & operator, nodes, $\omega$ & cyclic vectors $u$ of $D$\\
		\bottomrule
	\end{tabular}
	\medskip
	\caption{Relations between cyclic pairs on $\P_n$. The first three rows are equivalence relations (Corollaries~\ref{cor:intertwinerconj} and \ref{cor:invariant}, Theorem~\ref{prop:commtwist}); the last two are operations on a fixed pair (Corollary~\ref{cor:changegen}, Proposition~\ref{prop:twisting}). ``Nodes'' are the eigenvalues of $D$; the zeros of the polynomials in $\P_n$ are preserved by none of these relations in general.} \label{tab:relationsummary}
\end{table}

\subsection{Conjugating and intertwining maps}\label{sec:intertwining}

First consider a linear change of coordinates on $\P_n$.

\begin{definition}\label{def:conjugate}
	Two bilinear, commutative, associative, unital products $\star_1$ and $\star_2$ on $\P_n$ are \textbf{linearly conjugate} if there is $T\in\operatorname{GL}(\P_n)$, a \textbf{conjugating map}, with
	\[
	T(p\star_1q)=Tp\star_2Tq,\qquad p,q\in\P_n .
	\]
\end{definition}

A conjugating map is an algebra isomorphism $(\P_n,\star_1)\to(\P_n,\star_2)$. It sends $1_{\star_1}$ to $1_{\star_2}$, because $Tp=T(1_{\star_1}\star_1p)=T(1_{\star_1})\star_2Tp$ for all $p$ and $T$ is onto. For the convolutions of two cyclic pairs, a conjugating map need not relate the operators. We single out those that do.

\begin{definition}\label{def:intertwined}
	Two cyclic pairs $(D_1,e_1)$ and $(D_2,e_2)$ on $\P_n$ are \textbf{intertwined} by $T\in\operatorname{GL}(\P_n)$ if
	\[
	TD_1=D_2T\qquad\text{and}\qquad Te_1=e_2 .
	\]
	We then say that $T$ \textbf{transports} $(D_1,e_1)$ to $(D_2,e_2)$.
\end{definition}

\begin{proposition}[Intertwining maps]\label{prop:intertwiner}
	Let $(D_1,e_1)$ be a cyclic pair on $\P_n$, let $T\in\operatorname{GL}(\P_n)$, and put $(D_2,e_2):=(TD_1T^{-1},\,Te_1)$, so that $(D_1,e_1)$ and $(D_2,e_2)$ are intertwined by $T$. Then:
	\begin{enumerate}[label=\textup{(\roman*)},leftmargin=2.4em]
		\item $(D_2,e_2)$ is a cyclic pair with the same nodal polynomial as $(D_1,e_1)$;
		\item $T$ preserves symbols: $\Phi_{D_2,e_2}=T\circ\Phi_{D_1,e_1}$, that is, $p=\hat p(D_1)e_1$ implies $Tp=\hat p(D_2)e_2$;
		\item $T$ is a conjugating map,
		\begin{equation*}
			T\bigl(p\conv_{D_1,e_1}q\bigr)=Tp\conv_{D_2,e_2}Tq,\qquad p,q\in\P_n .
		\end{equation*}
	\end{enumerate}
	Conversely, let $(D_1,e_1)$ and $(D_2,e_2)$ be cyclic pairs and let $T$ be a conjugating map from $\conv_{D_1,e_1}$ to $\conv_{D_2,e_2}$. Then $Te_1=e_2$, and $T$ intertwines the two pairs if and only if $T(D_1e_1)=D_2e_2$.
\end{proposition}
\begin{proof}
The identity $T a(D_1)e_1=a(D_2)e_2$ carries the Krylov basis of the first pair to that of the second. The operators are similar, so their characteristic polynomials agree. The same identity with $a=\hat p$ shows that $p$ and $Tp$ have the same symbol. Applying it to $\hat p\hat q$ gives multiplicativity.

Conversely, an algebra isomorphism $T$ sends $e_1$ to $e_2$ and intertwines multiplication by $h$ with multiplication by $Th$. Taking $h=D_1e_1$ gives $TD_1=D_2T$ whenever $T(D_1e_1)=D_2e_2$ (Proposition~\ref{lem:generator}). The reverse implication follows by applying $TD_1=D_2T$ to $e_1$.
\end{proof}

In the language of Section~\ref{sec:markedgen}, the intertwining maps are the isomorphisms of marked algebras $(\conv_{D_1,e_1},g_1)\to(\conv_{D_2,e_2},g_2)$. They are classified by the nodal polynomial.

\begin{corollary}\label{cor:intertwinerconj}
	Two cyclic pairs on $\P_n$ are intertwined if and only if they have the same nodal polynomial. In that case the intertwining map is unique, namely
	\[
	T=\Phi_{D_2,e_2}\circ\Phi_{D_1,e_1}^{-1}, \qquad\text{i.e.}\qquad T\bigl(a(D_1)e_1\bigr)=a(D_2)e_2,\quad a\in\C[z] .
	\]
\end{corollary}
\begin{proof}
An intertwiner preserves the characteristic polynomial. Conversely, if the two nodal polynomials agree, both symbol maps have the same domain. Their composition in the stated order takes $D_1^je_1$ to $D_2^je_2$ and intertwines multiplication by $z$ in the common quotient. The Krylov basis leaves no other choice for $T$.
\end{proof}

\subsection{Two changes of data}\label{sec:changes}

We now change one entry of $(D,e_n)$ at a time. Fixing the product means choosing another generator. Fixing the operator means choosing another cyclic vector.

\subsubsection*{Changing the generator}

Recall that $D$ is $\conv_n$-multiplication by its distinguished generator $g=De_n$ (Proposition~\ref{lem:generator}), and that, for every $h\in\P_n$,
\begin{equation}\label{eq:Mhsymbol}
	M_h=\hat h(D),\qquad \spec(M_h)=\{\hat h(\alpha_0),\dots,\hat h(\alpha_r)\},
\end{equation}
by \eqref{eq:operator-product} and Lemma~\ref{lem:localcalc}. Any other generator of the algebra plays the role of $g$ for a different operator.

\begin{corollary}[Change of distinguished generator]\label{cor:changegen}
	Let $(D,e_n)$ be a cyclic pair.
	\begin{enumerate}[label=\textup{(\roman*)},leftmargin=2.4em]
		\item If $h$ generates $(\P_n,\conv_n)$ (see Proposition~\ref{prop:generators}), then $(\hat h(D),e_n)$ is a cyclic pair with distinguished generator $h$, and
		\[
		\conv_{\hat h(D),e_n}=\conv_n .
		\]
		The nodal polynomial of $\hat h(D)$ is
		\begin{equation}\label{eq:changednodes}
			\omega_h(z)=\prod_{k=0}^{r}\bigl(z-\hat h(\alpha_k)\bigr)^{m_k}:
		\end{equation}
		the nodes move to $\hat h(\alpha_0),\dots,\hat h(\alpha_r)$ and the multiplicities $m_0,\dots,m_r$ are unchanged.
		\item Conversely, if $(D',e')$ is a cyclic pair with $\conv_{D',e'}=\conv_n$, then $e'=e_n$ and $D'=\hat h(D)$, where $h:=D'e_n$ generates $(\P_n,\conv_n)$.
		\item \textup{(Affine changes.)} Let $n\ge1$, $a\in\C\setminus\{0\}$ and $b\in\C$. Then $h:=ag+be_n$ is a generator with $\hat h(z)=az+b$ and $M_h=aD+bI$, so that
		\begin{equation}\label{eq:affineinvariance}
			\conv_{aD+bI,\,e_n}=\conv_{D,\,e_n},
		\end{equation}
		with nodes $a\alpha_k+b$. For $n=0$, \eqref{eq:affineinvariance} holds trivially.
		\item \textup{(The nodes can be prescribed freely.)} For pairwise distinct $\beta_0,\dots,\beta_r\in\C$ there is a generator $h$ with $\hat h(\alpha_k)=\beta_k$, $0\le k\le r$. The pair $(\hat h(D),e_n)$ then has product $\conv_n$ and nodes $\beta_k$ with multiplicities $m_k$.
	\end{enumerate}
\end{corollary}
\begin{proof}
	(i) By Lemma~\ref{lem:regular}(iii), $h$ generates $(\P_n,\conv_n)$ if and only if $e_n$ is cyclic for $M_h=\hat h(D)$. The pair $(\hat h(D),e_n)$ has distinguished generator $\hat h(D)e_n=h$, and $\conv_n$ is a product with identity $e_n$ for which $\hat h(D)=M_h$ is multiplication by $h$; by Proposition~\ref{lem:generator}(ii), applied to this pair, its convolution is $\conv_n$. Formula \eqref{eq:changednodes} is \eqref{eq:charpolyaD}, and the values $\hat h(\alpha_k)$ are pairwise distinct by Proposition~\ref{prop:generators}(b).

	(ii) The identity of a product is unique, so $e'=e_n$. By Proposition~\ref{lem:generator}(i), applied to $(D',e_n)$, the element $h:=D'e_n$ generates $(\P_n,\conv_{D',e_n})=(\P_n,\conv_n)$ and $D'=M_h=\hat h(D)$ by \eqref{eq:Mhsymbol}.

	(iii) For $n\ge1$ the symbol of $g$ is $z$, so $\hat h(z)=az+b$. Its values $a\alpha_k+b$ are pairwise distinct and $\hat h'=a\neq0$, so $h$ is a generator by Proposition~\ref{prop:generators}, and (i) applies with $M_h=aD+bI$. For $n=0$, the space $\P_0$ carries only one product with identity $e_0$.

	(iv) By Lemma~\ref{lem:CRT}, there is $\hat h\in\C[z]$ of degree at most $n$ with $\hat h(\alpha_k)=\beta_k$ for every $k$ and $\hat h'(\alpha_k)=1$ whenever $m_k\ge2$. Then $h:=\hat h(D)e_n$ is a generator by Proposition~\ref{prop:generators}, and the rest is (i).
\end{proof}

Thus the nodes are an attribute of the marked algebra $(\conv_n,g)$, not of the product. The identity map of $\P_n$ conjugates $\conv_n$ to itself and relates $(D,e_n)$ to $(\hat h(D),e_n)$, but it intertwines these pairs only when $h=g$.

\subsubsection*{Changing the cyclic vector}

We first describe, at the level of products, the effect of changing the identity.

\begin{definition}[Twist]\label{def:twist}
	Let $\star$ be a bilinear, commutative, associative product on $\P_n$ with identity $1_\star$, and let $u\in\P_n$ be invertible in $(\P_n,\star)$, with inverse $u^{\star(-1)}$. The \textbf{twist} of $\star$ by $u$ is the product
	\begin{equation}\label{eq:twistdef}
		(p,q)\longmapsto p\star q\star u^{\star(-1)},\qquad p,q\in\P_n .
	\end{equation}
	A product on $\P_n$ is \textbf{a twist of} $\star$ if it is the twist of $\star$ by some invertible $u\in\P_n$.
\end{definition}

The twist of $\star$ by $u$ is again bilinear, commutative, and associative, and its identity is $u$; in particular, the twist by $1_\star$ is $\star$ itself.

We now keep $D$ fixed and change its cyclic vector. Every $u\in\P_n$ can be written as $u=a(D)e_n$ with $a\in\C[z]$, and then $\hat u=a\bmod\omega$ and $M_u=a(D)$ by \eqref{eq:Mhsymbol}.

\begin{proposition}[Changing the cyclic vector]\label{prop:twisting}
	Let $u=a(D)e_n\in\P_n$ with $a\in\C[z]$. The following are equivalent:
	\begin{enumerate}[label=\textup{(\alph*)},leftmargin=2.4em,topsep=2pt,itemsep=1pt]
		\item $u$ is a cyclic vector for $D$;
		\item $u$ is invertible in $(\P_n,\conv_n)$;
		\item $[a]$ is invertible in $\C[z]/(\omega)$;
		\item $a(\alpha_k)\neq0$ for $0\le k\le r$, i.e.\ $a$ and $\omega$ have no common root.
	\end{enumerate}
	In this case the pair $(D,u)$ has the same nodal polynomial $\omega$, it is intertwined with $(D,e_n)$ by the multiplication operator $M_u=a(D)$, so that $\Phi_{D,u}=M_u\circ\Phi_{e_n}=\Phi_{e_n}\circ M_{[a]}$, where $M_{[a]}$ is multiplication by $[a]$ in $\C[z]/(\omega)$, and $\conv_{D,u}$ is the twist of $\conv_n$ by $u$:
	\begin{equation}\label{eq:twisting}
		p\conv_{D,u}q = p\conv_n q\conv_n u^{\conv_n(-1)},\qquad p,q\in\P_n .
	\end{equation}
	Consequently, the twists of $\conv_n$ are exactly the convolutions $\conv_{D,u}$ with $u$ a cyclic vector for $D$.
\end{proposition}
\begin{proof}
In symbol coordinates replacing $e_n$ by $u=a(D)e_n$ replaces the map $[b]\mapsto b(D)e_n$ by $[b]\mapsto (ba)(D)e_n$. Its image is the whole space precisely when $[a]$ is a unit in $\C[z]/(\omega)$, equivalently when $a$ is nonzero at every node. This gives all four conditions and both identities for $\Phi_{D,u}$. The operator $M_u=a(D)$ commutes with $D$ and takes $e_n$ to $u$, hence intertwines the pairs. Finally the new symbols of $p$ and $q$ are $[\hat p]/[a]$ and $[\hat q]/[a]$. Their product, expressed back in the original coordinates, is $[\hat p\hat q]/[a]$, giving \eqref{eq:twisting}.
\end{proof}

Accordingly, we also call the change of cyclic vector $(D,e_n)\mapsto(D,u)$ a twist.

The simplest twist is by a nonzero constant multiple of the unit, $u=ce_n$ with $c\in\C\setminus\{0\}$, for which \eqref{eq:twisting} reads
\begin{equation}\label{eq:scale-unit}
	p\conv_{D,ce_n}q=\frac1c\,\bigl(p\conv_n q\bigr).
\end{equation}
Thus the convolutions of a fixed operator normalized by proportional units differ by a scalar factor; this is the source of the scalar normalizations that appear throughout the examples of Section~\ref{sec:examples1}.

\subsubsection*{Combining the two changes}

The two operations just described are complementary. A change of generator replaces $D$ by a polynomial in $D$ and keeps the product (Corollary~\ref{cor:changegen}); a twist keeps $D$ and changes the identity of the product (Proposition~\ref{prop:twisting}). Performing one after the other, we pass from a cyclic pair $(D_1,e_1)$ to the pairs $(\hat h(D_1),u)$, where $h$ is a generator of $(\P_n,\conv_1)$ and $u$ is invertible in it. The next result characterizes these pairs without reference to symbols: they are exactly the cyclic pairs whose operator commutes with $D_1$. Thus two cyclic operators commute if and only if their convolutions differ only by the choice of the identity, whatever the cyclic vectors; intrinsically, the two products have the same multiplication operators. This gives a practical test: a convolution $\conv_{D,u}$ is a twist of $\adds_n$, or of $\muls_n$, precisely when $D$ commutes with $\partial_x$, or with $x\partial_x$, on $\P_n$; see Corollaries~\ref{cor:discaddtwist} and~\ref{cor:qmulttwist}, and Remark~\ref{rem:notwist} for a case where the test fails.

\begin{theorem}[Twists and commuting operators]\label{prop:commtwist}
	Let $(D_1,e_1)$ and $(D_2,e_2)$ be cyclic pairs on $\P_n$, with convolutions $\conv_1$ and $\conv_2$, and let symbols be taken with respect to $(D_1,e_1)$. The following are equivalent:
	\begin{enumerate}[label=\textup{(\alph*)},leftmargin=2.4em,topsep=2pt,itemsep=1pt]
		\item $D_1D_2=D_2D_1$;
		\item $D_2=\hat h(D_1)$ for a generator $h$ of $(\P_n,\conv_1)$, namely $h=D_2e_1$;
		\item $\conv_2$ is the twist of $\conv_1$ by $e_2$;
		\item $\C[D_1]=\C[D_2]$ in $\End(\P_n)$, that is, $\conv_1$ and $\conv_2$ have the same multiplication operators.
	\end{enumerate}
\end{theorem}
The equivalence \textup{(a)}$\Leftrightarrow$\textup{(d)} is the classical description of the commutant of a cyclic operator; the new content is \textup{(c)}, which expresses commutativity as a relation between the two products.
\begin{proof}
	Let $\omega$ be the nodal polynomial of $D_1$, and let $M^{(i)}_h$ denote multiplication by $h$ in $(\P_n,\conv_i)$, $i=1,2$.

	(a)$\Rightarrow$(b). Write $D_2e_1=b(D_1)e_1$ with $b\in\C[z]$. For every $a\in\C[z]$, $D_2\,a(D_1)e_1=a(D_1)D_2e_1=b(D_1)\,a(D_1)e_1$, and the vectors $a(D_1)e_1$ exhaust $\P_n$; hence $D_2=b(D_1)=M^{(1)}_h$ with $h:=D_2e_1$ and $\hat h=b\bmod\omega$, by \eqref{eq:Mhsymbol}. Since $D_2$ is cyclic, the minimal polynomial of $M^{(1)}_h=D_2$, which is that of $h$ (Lemma~\ref{lem:regular}(ii)), has degree $n+1$ (Lemma~\ref{lem:cycliccriteria}). Hence the powers $h^{\conv_1 j}$, $0\le j\le n$, are linearly independent, and $h$ generates $(\P_n,\conv_1)$.

	(b)$\Rightarrow$(c). By Corollary~\ref{cor:changegen}(i), $(D_2,e_1)$ is a cyclic pair and $\conv_{D_2,e_1}=\conv_1$. Since $e_2$ is cyclic for $D_2$, Proposition~\ref{prop:twisting}, applied to the pair $(D_2,e_1)$ and $u=e_2$, shows that $e_2$ is invertible in $(\P_n,\conv_1)$ and that $\conv_2=\conv_{D_2,e_2}$ is the twist of $\conv_1$ by $e_2$.

	(c)$\Rightarrow$(a). By Definition~\ref{def:twist}, $e_2$ is invertible in $(\P_n,\conv_1)$. By Proposition~\ref{prop:twisting}, applied to the pair $(D_1,e_1)$ and $u=e_2$, the vector $e_2$ is cyclic for $D_1$ and the twist of $\conv_1$ by $e_2$ is $\conv_{D_1,e_2}$. Thus $\conv_{D_2,e_2}=\conv_{D_1,e_2}$, and Corollary~\ref{cor:changegen}(ii), applied to the pair $(D_1,e_2)$, shows that $D_2$ is a polynomial in $D_1$; in particular, $D_1D_2=D_2D_1$.

	(a)$\Leftrightarrow$(d). By \eqref{eq:Mhsymbol}, applied to $(D_i,e_i)$, $\{M^{(i)}_h:h\in\P_n\}=\{a(D_i):a\in\C[z]\}=\C[D_i]$, a space of dimension $\deg\mathfrak m_{D_i}=n+1$ (Lemma~\ref{lem:cycliccriteria}). If (a) holds, then $D_2\in\C[D_1]$ by the implication (a)$\Rightarrow$(b), so $\C[D_2]\subseteq\C[D_1]$, and the two coincide by dimension. Conversely, (d) gives $D_2\in\C[D_1]$, and every element of $\C[D_1]$ commutes with $D_1$.
\end{proof}

By \textup{(d)}, the relation between two cyclic pairs described in Theorem~\ref{prop:commtwist} is an equivalence relation, and its classes correspond to the algebras $\C[D]$ with $D$ cyclic. By \textup{(c)}, this relation holds precisely when $\conv_2$ is a twist of $\conv_1$ in the sense of Definition~\ref{def:twist}.

\subsection{Linear conjugacy and automorphisms}\label{sec:trivializations}

By Proposition~\ref{prop:intertwiner}, a conjugating map intertwines two cyclic pairs only if it matches their distinguished generators. In general it does so after a change of generator in the target. This describes all conjugating maps.

\begin{theorem}[Conjugating maps]\label{prop:conjugacy}
	Let $(D_1,e_1)$ and $(D_2,e_2)$ be cyclic pairs on $\P_n$ with nodal polynomials $\omega_1$, $\omega_2$ and convolutions $\conv_1$, $\conv_2$. Put $g_1:=D_1e_1$. For $p\in\P_n$, let $\hat p^{[i]}$ denote its symbol with respect to $(D_i,e_i)$; for $h\in\P_n$ we write $\hat h:=\hat h^{[2]}$, and $\omega_h$ for the polynomial \eqref{eq:changednodes} of the pair $(D_2,e_2)$. Then
\begin{enumerate}
    \item The assignment $T\mapsto Tg_1$ is a bijection from the conjugating maps from $\conv_1$ to $\conv_2$ onto the generators $h$ of $(\P_n,\conv_2)$ with $\omega_h=\omega_1$, that is, those for which $\hat h$ maps the nodes of $\omega_2$ bijectively onto the nodes of $\omega_1$ and preserves their multiplicities.
    \item The inverse of this bijection sends $h$ to the unique map $T_h$ intertwining $(D_1,e_1)$ with $(\hat h(D_2),e_2)$:
	\begin{equation}\label{eq:conjmap}
		T_h\bigl(a(D_1)\,e_1\bigr)=a\bigl(\hat h(D_2)\bigr)\,e_2, \quad a\in\C[z]; \qquad\text{i.e.}\qquad \widehat{T_hp}^{[2]}=\hat p^{[1]}\circ\hat h\bmod\omega_2 .
	\end{equation}
	\item In particular, for $(D_2,e_2)=(D_1,e_1)=(D,e_n)$, the automorphisms of $(\P_n,\conv_n)$ are the substitution maps
	\begin{equation}\label{eq:substitutionmap}
		S_h\colon\ \hat p(D)\,e_n\ \longmapsto\ \hat p\bigl(\hat h(D)\bigr)\,e_n , \qquad\text{i.e.}\qquad \widehat{S_hp}=\hat p\circ\hat h \bmod\omega ,
	\end{equation}
	where $h$ runs over the generators with $\omega_h=\omega$.
\end{enumerate}
\end{theorem}
\begin{proof}
	An algebra isomorphism $T$ is determined by $h=Tg_1$, since $g_1$ generates the source. Its image $h$ generates the target, has the same minimal polynomial $\omega_1$, and satisfies $TD_1=M_h^{(2)}T=\hat h(D_2)T$. Conversely, for any such $h$, Corollary~\ref{cor:changegen} gives the pair $(\hat h(D_2),e_2)$ with product $\conv_2$ and nodal polynomial $\omega_1$. The unique intertwiner of Corollary~\ref{cor:intertwinerconj} is therefore an algebra isomorphism, and it sends $g_1$ to $h$. Evaluating it on $a(D_1)e_1$, first for arbitrary $a$ and then for $a=\hat p^{[1]}$, gives \eqref{eq:conjmap} and the stated substitution of symbols. By Proposition~\ref{prop:generators}(b), the values of a generator $\hat h$ at the nodes of $\omega_2$ are pairwise distinct, so the reformulation of the condition $\omega_h=\omega_1$ follows by comparing \eqref{eq:changednodes} with $\omega_1$. The last assertion is the case $(D_2,e_2)=(D_1,e_1)$.
\end{proof}

By Corollary~\ref{cor:invariant}, a conjugating map from $\conv_1$ to $\conv_2$ exists if and only if the multiplicity partitions of the two pairs agree up to reordering; in that case any two of them differ by an automorphism of $(\P_n,\conv_1)$.

\begin{corollary}[The two extreme cases]\label{cor:twocasesconjugate}
	\leavevmode
	\begin{enumerate}[label=\textup{(\roman*)},leftmargin=2.4em]
		\item All convolutions of the Lagrange case on $\P_n$ are linearly conjugate to one another. Between two of them there are exactly $(n+1)!$ conjugating maps: if $E^{i}_0,\dots,E^{i}_n$ are the primitive idempotents of $\conv_i$, $i=1,2$, they are the maps
		\[
		T\colon E^{1}_k\longmapsto E^{2}_{\tau(k)},\qquad 0\le k\le n,
		\]
		with $\tau$ a permutation of $\{0,\dots,n\}$.
		\item All convolutions of the Taylor case on $\P_n$ are linearly conjugate to one another: if $\alpha_i$ is the node of $(D_i,e_i)$, $i=1,2$, the conjugating maps from $\conv_1$ to $\conv_2$ are the substitutions $\widehat{Tp}^{[2]}(\alpha_2+u)\equiv\hat p^{[1]}\bigl(\alpha_1+s(u)\bigr)\bmod u^{n+1}$, where $s(u)=c_1u+\dots+c_nu^n$ and $c_1\neq0$ if $n\ge1$.
		\item For $n\ge1$, no convolution of the Lagrange case is linearly conjugate to one of the Taylor case, by Corollary~\ref{cor:invariant}.
	\end{enumerate}
\end{corollary}
\begin{proof}
	An isomorphism of two simple-node algebras must permute their primitive idempotents, and every permutation gives an isomorphism by \eqref{eq:Ekrelations}. In the Taylor case, \eqref{eq:conjmap} gives the formula in (ii) with $s(u)=\hat h(\alpha_2+u)-\alpha_1$, and by Proposition~\ref{prop:generators} the only restriction on $s$ is $c_1\neq0$ when $n\ge1$.
\end{proof}

\begin{example}\label{ex:nodepreserving}
	\textup{(a)} For the pair $(x\partial_x,(x-1)^n)$ of Example~\ref{ex:euler}, with nodes $0,1,\dots,n$ and primitive idempotents $E_k=(-1)^{n-k}\binom nkx^k$, the symbol $\hat h(z)=n-z$ reverses the nodes. Hence $\conv_{nI-x\partial_x,\,(x-1)^n}=\conv_{x\partial_x,\,(x-1)^n}=\muls_n$ by \eqref{eq:affineinvariance}, and the automorphism $S_h$ exchanges $E_k$ and $E_{n-k}$; that is,
	\[
	S_hp(x)=(-1)^n\,x^n\,p(1/x),
	\]
	the reversal of $p$ with respect to degree $n$, up to sign.

	\textup{(b)} For the pair $(\partial_x,x^n)$ of Example~\ref{ex:differentiation} and $\hat h(z)=\sum_{j=1}^{n}z^j/j!\equiv \ee^{z}-1\bmod z^{n+1}$ we have $\hat h(\partial_x)=\Delta^+$ on $\P_n$, where $\Delta^+f(x):=f(x+1)-f(x)$, with the same node $0$. Hence $\conv_{\Delta^+,x^n}=\conv_{\partial_x,x^n}=\adds_n$ by Corollary~\ref{cor:changegen}(i), and $S_h\colon\hat p(\partial_x)x^n\mapsto\hat p(\Delta^+)x^n$ is an automorphism of this algebra.
\end{example}

Thus every additive example below has the same abstract algebra as $\adds_n$, and every simple-node example has the same abstract algebra as $\muls_n$. What distinguishes them is summarized in the following remark.

\begin{remark}[Three layers of data]\label{rem:threelayers}
	The classification answers three slightly different questions.
	\begin{enumerate}[label=\textup{(\roman*)},topsep=2pt,itemsep=1pt]
		\item Up to algebra isomorphism the invariant is the unordered partition $\mathbf m$ (Corollary~\ref{cor:invariant}).
		\item Specifying a generator $g$ recovers the operator as multiplication by $g$. Up to intertwining, the invariant of the resulting cyclic pair is its nodal polynomial (Corollary~\ref{cor:intertwinerconj}).
		\item Specifying the inverse jet map $\mathcal J^{-1}$ identifies each tuple of jets with a particular polynomial. Two such identifications give the same product precisely when they differ by an automorphism of the model algebra $\bigoplus_k\mathcal J_{m_k}$. By Theorem~\ref{prop:conjugacy} and Proposition~\ref{prop:generators}, these automorphisms permute the blocks of equal length and act on each block of length $m\ge2$ by a substitution $u\mapsto c_1u+\dots+c_{m-1}u^{m-1}$ with $c_1\neq0$; they form a finite group only in the Lagrange case (compare Corollary~\ref{cor:twocasesconjugate}).
	\end{enumerate}
	In particular, an intertwiner preserves the spectral nodes. To infer anything about zeros in $x$ one must know how it acts on polynomials.
\end{remark}

\subsection{An example: lowering operators and umbral transport}\label{sec:umbral}

Every operator that lowers degree by one has nodal polynomial $z^{n+1}$ on $\P_n$. Corollary~\ref{cor:intertwinerconj} therefore gives an intertwiner with differentiation once the two cyclic vectors have been chosen. The basic polynomial sequences of the finite operator calculus \cite{Rota} make this map explicit.

\subsubsection*{Lowering operators and basic sequences}

\begin{definition}\label{def:umbral}
	A linear operator $Q$ on $\C[x]$ \textbf{lowers degrees by one} if $Q$ annihilates the constants and $\deg Qf=\deg f-1$ for every nonconstant $f$. A \textbf{basic sequence} for $Q$ is a family $\{b_k\}_{k\ge0}$ of polynomials with
	\begin{equation}\label{eq:basicseq}
		b_0=1,\qquad \deg b_k=k,\qquad Qb_k=k\,b_{k-1}\quad(k\ge1);
	\end{equation}
	it is \emph{normalized} if $b_k(0)=0$ for $k\ge1$.
\end{definition}

If $Q$ lowers degrees by one, the iterates $Q^jp$ of a polynomial $p$ of degree $n$ have degrees $n,n-1,\ldots,0$; hence every such $p$ is a cyclic vector of $Q|_{\P_n}$. Solving $Qb_k=kb_{k-1}$ leaves one arbitrary constant at each degree, since $Q\colon\P_k\to\P_{k-1}$ is onto with kernel $\C$; equivalently, $(b_k/k!)$ is a coherent sequence for $Q$. In particular, the normalized basic sequence exists and is unique. Starting with any one basic sequence, all the others are given by
\begin{equation}\label{eq:basicseqall}
	b_k'=\sum_{j=0}^{k}\binom kj\,a_j\,b_{k-j},\qquad k\ge0,
\end{equation}
where $a_0=1$ and $a_1,a_2,\dots\in\C$ are arbitrary. In fact, \eqref{eq:basicseq} and the identity $(k-j)\binom kj=k\binom{k-1}j$ give $Qb_k'=k\,b_{k-1}'$, and $a_k$ is the free additive constant in $b_k'$. For instance, for $Q=\partial_x$ and $b_k=x^k$, the choice $a_j=c^j$ gives the basic sequences $b_k'(x)=(x+c)^k$. Conversely, every sequence with $b_0=1$ and $\deg b_k=k$ is a basic sequence for a unique lowering operator, defined by \eqref{eq:basicseq}.

\subsubsection*{Umbral maps}

\begin{definition}\label{def:umbralmap}
	The \textbf{umbral map} of a sequence of polynomials $\{b_k\}_{k\ge0}$ with $\deg b_k=k$ is the linear operator $U$ on $\C[x]$ given by $U(x^k)=b_k$, $k=0,1,\dots$
\end{definition}

In the monomial basis, umbral maps are exactly the triangular maps with nonzero diagonal; they preserve each $\P_k$, are invertible on it, and form a group. In the umbral-calculus normalization one also requires $b_0=1$. The umbral map of a basic sequence for $Q$ is the intertwiner with differentiation we are looking for (Lemma~\ref{lem:umbraltransport} below). If $U$ and $U'$ are the umbral maps of two basic sequences for $Q$ related by \eqref{eq:basicseqall}, then
\[
U'=U\,T,\qquad T:=\sum_{j\ge0}\frac{a_j}{j!}\,\partial_x^j ,
\]
with $T$ an arbitrary operator of this form with $a_0=1$. In terms of Section~\ref{sec:changes}, passing from $\{b_k\}$ to $\{b_k'\}$ is a twist. Indeed, on $\P_n$ we have $UTU^{-1}=a(Q)$ with $a(z):=\sum_{j=0}^{n}a_jz^j/j!$, so that $U'=a(Q)\,U$ and $b_n'=a(Q)b_n$; hence $a(Q)$ is multiplication by $b_n'$ in $(\P_n,\conv_{Q,b_n})$, and $\conv_{Q,b_n'}$ is the twist of $\conv_{Q,b_n}$ by $b_n'$ (Proposition~\ref{prop:twisting}).

\begin{lemma}[Umbral transport]\label{lem:umbraltransport}
	Let $Q$ lower degrees by one, with basic sequence $\{b_k\}$ and umbral map $U$, and fix $n\ge1$. Then:
	\begin{enumerate}[label=\textup{(\roman*)},topsep=2pt,itemsep=2pt]
		\item\label{it:intertwine} $QU=U\partial_x$ on $\C[x]$;
		\item\label{it:cyclic} $(Q,b_n)$ is a cyclic pair on $\P_n$, with $b_n=Ux^n$, and $Q|_{\P_n}$ has the single node $0$, of multiplicity $n+1$;
		\item\label{it:symbols} for $p\in\P_n$, the symbol of $Up$ with respect to $(Q,b_n)$ equals the symbol of $p$ with respect to $(\partial_x,x^n)$;
		\item\label{it:transport} $U$ conjugates the two convolutions:
		\begin{equation*}
			U\bigl(p\adds_nq\bigr)=(Up)\conv_{Q,\,b_n}(Uq), \qquad p,q\in\P_n .
		\end{equation*}
	\end{enumerate}
	In other words, $U|_{\P_n}$ is the intertwining map of Corollary~\ref{cor:intertwinerconj} from $(\partial_x,x^n)$ to $(Q,b_n)$.
\end{lemma}
\begin{proof}
	Both $QU$ and $U\partial_x$ send $x^k$ to $k\,b_{k-1}$, by \eqref{eq:basicseq}; this is \ref{it:intertwine}. Since $U$ preserves $\P_n$ and is invertible there, \ref{it:intertwine} gives $Q|_{\P_n}=U\partial_xU^{-1}$, and \ref{it:cyclic}--\ref{it:transport} are Proposition~\ref{prop:intertwiner} applied to $(\partial_x,x^n)$ and $T=U|_{\P_n}$; recall that $\adds_n=\conv_{\partial_x,x^n}$.
\end{proof}

\begin{remark}\label{rem:umbralnormalization}
	The convolutions of Section~\ref{sec:confluent cases} are normalized by their contour units, which are proportional to $b_n$; by \eqref{eq:scale-unit} they differ from $\conv_{Q,b_n}$ only by scalar factors. For instance, for $\psi_z=\ee^{xz}$ the unit is $e_n=x^n/n!$, so $\adds_n=\frac1{n!}\conv_{\partial_x,x^n/n!}$. The Jordan chain $Q^{\,n-\ell}(b_n/n!)$, $0\le\ell\le n$, of the cyclic vector $b_n/n!$ is $\{b_\ell/\ell!\}$, and $U$ coincides with the map $U_e$ of Corollary~\ref{cor:flagTaylor} for $e_n=b_n/n!$ (Remark~\ref{rem:Qtaylor}).
\end{remark}

Lemma~\ref{lem:umbraltransport} makes the point of Remark~\ref{rem:threelayers} concrete. For every operator $Q$ that lowers degrees by one, the convolution $\conv_{Q,b_n}$ is the additive convolution $\adds_n$ written in other coordinates: the umbral map $U$ carries one product to the other, and it preserves the node and the symbols. What $U$ need not preserve is the location of zeros. Since $\adds_n$ preserves real-rootedness, $\conv_{Q,b_n}$ preserves the class of the polynomials $Up$ with $p$ real-rooted of degree $n$; whether these are real-rooted themselves depends on $U$ alone, and this is the only source of the different behavior of these convolutions with respect to zeros. We return to this question in Section~\ref{sec:confluent cases}. When $U$ is diagonal in the monomial basis, it is itself a multiplicative convolution, $Up=p\muls_ng_n$ with $g_n:=U\bigl((x-1)^n\bigr)$ (Corollary~\ref{cor:diagtransport}). It maps real-rooted polynomials to real-rooted polynomials in the case of the rectangular convolution (Example~\ref{example:rect}), but not in the case of the $\mfq$-additive one (Remark~\ref{rem:qumbral}).

\subsection{Reading the operator off the convolution}\label{sec:readoff}

So far we have started from a cyclic pair $(D,e_n)$ and constructed its convolution. In the literature the situation is usually the opposite: a convolution $\star$ is given by a formula in terms of the coefficients of the polynomials, as in \cite{MSS}, and no operator is in sight. To apply the preceding results to such a product, we need to recover a cyclic pair from it, and to understand how much freedom there is in doing so. The unit of $\star$ fixes the cyclic vector. To recover an operator we must choose a generator $g$ and take $D=M_g^\star$ (Proposition~\ref{lem:generator}). Three choices occur in the examples.
\begin{enumerate}[label=\textup{(\roman*)},leftmargin=2.4em]
	\item \emph{Simple nodes (Lagrange case).} This is the case when $\star$ is a coordinatewise product in some basis: there are nonzero $E_0,\dots,E_n\in\P_n$ with $E_j\star E_k=\delta_{jk}E_k$, so that $p\star q=\sum_ka_kb_kE_k$ for $p=\sum_ka_kE_k$ and $q=\sum_kb_kE_k$ (see Proposition~\ref{prop:idempotents}(iv)). The $E_k$ are the primitive idempotents of $(\P_n,\star)$, and the product depends only on the \emph{unordered} set $\{E_k\}$. The generators are exactly the elements $g=\sum_k\beta_kE_k$ with pairwise distinct $\beta_k$, and $M^\star_g$ has eigenvectors $E_k$ and eigenvalues $\beta_k$. Hence \emph{every} set of $n+1$ distinct nodes is realized by some generator, and the nodes carry no information about the product (see Example~\ref{ex:readmult} for $\muls_n$).
		\item \emph{A single node (Taylor case).} This is the case when $(\P_n,\star)$ has a generator and is local: by Theorem~\ref{cor:structure} and \eqref{eq:jetlocal}, a direct sum of two or more blocks contains elements that are neither invertible nor nilpotent. Once a generator $g$ is known, with node $\alpha$, an element $h$ is a generator if and only if its symbol with respect to $(M^\star_g,1_\star)$ satisfies $\hat h'(\alpha)\neq0$ (Proposition~\ref{prop:generators}; for $n=0$ every element is a generator), and the node of $M^\star_h$ is $\hat h(\alpha)$. In particular, adding $c\,1_\star$ to a generator moves the node by $c$ (see Example~\ref{ex:readadd} for $\adds_n$).
	\item \emph{The previous unit.} In the nested situation of Section~\ref{sec:newnode}, $g=e_{n-1}$ is always a generator, and $M_{e_{n-1}}=D-\lambda_nI$ (Theorem~\ref{thm:phi}(i)): \emph{the degree-lowering map is convolution with the unit of the previous degree}, and by Theorem~\ref{thm:phi}(ii) the whole tower of products is determined by $\conv_n$ and its units. This is how differentiation and the polar derivative arise from $\adds_n$ and $\muls_n$ (Examples~\ref{ex:readadd}\textup{(a)} and~\ref{ex:readmult}\textup{(b)}).
\end{enumerate}

\begin{example}[Reading off $\adds_n$]\label{ex:readadd}
	Let $n\ge1$ and $\adds_n=\conv_{\partial_x,x^n}$ (Example~\ref{ex:differentiation}). Every $h\in\P_n$ is $h=\hat h(\partial_x)x^n$ with
	\[
	\hat h(z)=\sum_{j=0}^{n}\frac{(n-j)!}{n!}\,[x^{n-j}]h\;z^j ,
	\]
	and $p\adds_nh=\hat h(\partial_x)\,p$. Since $\partial_x$ has the single node $0$ on $\P_n$, choice (ii) gives: $h$ is a generator of $(\P_n,\adds_n)$ if and only if $[x^{n-1}]h\neq0$. In that case, $M_h=\hat h(\partial_x)$ has the single node $[x^n]h$, with multiplicity $n+1$. Three choices are worth recording.
	\begin{enumerate}[label=\textup{(\alph*)},leftmargin=2.4em]
		\item $h=x^{n-1}$: here $\hat h=z/n$, so $p\adds_nx^{n-1}=p'/n$. This is choice (iii).
		\item $h=(x+1)^n$: here $\hat h(z)=\sum_{j\le n}z^j/j!$, so $M_h=\ee^{\partial_x}$ is the translation $p\mapsto p(x+1)$, with node $1$.
		\item $h=(x+1)^n-x^n$: here $M_h=\ee^{\partial_x}-I=\Delta^+$, with node $0$. Hence $\adds_n=\conv_{\Delta^+,\,x^n}$, as in Example~\ref{ex:nodepreserving}\textup{(b)}; see also Corollary~\ref{cor:discaddtwist}.
	\end{enumerate}
\end{example}

\begin{example}[Reading off $\muls_n$]\label{ex:readmult}
	For $n\ge1$, by \eqref{eq:ssnorm}, $\muls_n$ has identity $(x-1)^n$ and is diagonal in the monomial basis, with primitive idempotents $E_k=(-1)^{n-k}\binom nkx^k$. By choice (i), the distinguished generators are the $h$ for which the numbers
	\[
	\beta_k(h):=(-1)^{n-k}\binom nk^{-1}[x^k]h,\qquad 0\le k\le n,
	\]
	are pairwise distinct, and then $M_hx^k=\beta_k(h)\,x^k$. In particular:
	\begin{enumerate}[label=\textup{(\alph*)},leftmargin=2.4em]
		\item $h=x(x-1)^{n-1}$: $\beta_k=k/n$, so $M_h=\frac1n\,x\partial_x$ (Mirabelli's description \cite{Mir}, see also \cite[\S2.2]{AGVP});
		\item $h=(x-1)^{n-1}$: $\beta_k=(k-n)/n$, so $p\muls_n(x-1)^{n-1}=\frac1n(xp'-np)$, which is $-\frac1n$ times the polar derivative $\mathcal D_0p$ (choice (iii), Remark~\ref{rem:normalization});
		\item $\beta_k=1-\mfq^k$: $M_h$ is the $\mfq$-difference operator $p(x)\mapsto p(x)-p(\mfq x)$ of Example~\ref{example:qmult};
		\item $\beta_k=-k(k+c)$ with $c>-1$: $M_h=-x\partial_x(x\partial_x+c)$, whose nodes are those of the Jacobi operator of Example~\ref{example:jacobi} with $\alpha+\beta+1=c$.
	\end{enumerate}
\end{example}

In the Lagrange case this separates the data completely. The idempotent lines $\C E_k$ fix the product up to a twist, the unit $e_n=\sum_kE_k$ fixes the twist, and the nodes are only a labeling, which a change of generator can alter arbitrarily. For instance, the products that are diagonal in the monomial basis are exactly the twists $\conv_{x\partial_x,u}$, $u=\sum_ku_kx^k$ with all $u_k\neq0$, of $\muls_n$. In terms of a kernel (Theorem~\ref{thm:hadamard}), the lines are spanned by the eigenfunctions $\psi_{\alpha_k}$, and the unit is determined by the weights $\omega'(\alpha_k)$.

\section{Analytic realizations}\label{sec:ana-properties}

In many examples $D$ acts on functions as well as on polynomials. Suppose we can solve $D\psi_z=z\psi_z$ near each spectral node, with $\psi_z$ holomorphic in $z$. Then the integral
\[
       \Iop(f)=\frac{1}{2\pi i}\oint_C  f(z)\frac{\psi_z}{\omega(z)}\,dz
\]
depends only on finitely many derivatives at those nodes. When the resulting jets form a basis of $\P_n$, taking $f=1$ gives the cyclic vector and taking $f=\hat p\hat q$ gives the convolution. The same residues also explain how the units change with $n$: they are successive divided differences. Table~\ref{tab:dictionary} records the formulas.

\begin{table}[htbp]
	\centering
	\renewcommand{\arraystretch}{1.25}
	\begin{tabular}{@{}p{0.35\textwidth}p{0.42\textwidth}p{0.17\textwidth}@{}}
		\toprule
		Algebraic object & Kernel realization & Reference\\
		\midrule
		cyclicity of $e_n$ & $\psi_{\alpha_k}\not\equiv0$ for every $k$ & Lemma~\ref{lem:kernel-cyclicity}\\
		$\Phi_{e_n}\colon[a]\mapsto a(D)e_n$ & $\bar\Iop$ & Theorem~\ref{lem:intertwine}\\
		unit $e_n$ & $\Iop(1)=\psi_\bullet[\alpha_0^{(m_0)},\dots,\alpha_r^{(m_r)}]$ & \eqref{def:pi}\\
		symbol of $\Iop(f)$ & Hermite interpolant $H_f$ & Proposition~\ref{prop:hermite-reduction}\\
		$p\conv_nq$ & $\Iop(\hat p\,\hat q)$ & \eqref{eq:conv}\\
		$p^{\conv_n(-1)}$ & $\Iop(1/\hat p)$ & \eqref{eq:inverse}\\
		primitive idempotent $E_k$ & the part of $\Iop(1)$ over $C_k$ & \eqref{eq:Ekcontour}\\
		Jordan chains of $D$ & spectral jets $\pi_{k,\ell}$ & \eqref{eq:jordan}\\
		step-down map $\Psi_n$ & $\Iop_n(f)\mapsto\Iop_{n-1}(f)$ & \eqref{eq:stepdowncontour}\\
		coherent units & $e_n=\psi_\bullet[\lambda_0,\dots,\lambda_n]$ & Corollary~\ref{cor:contourcoherent}\\
		twist of $\conv_n$ by $u$ & gauge $\psi_z\mapsto c(z)\psi_z$, $u=\Iop(c)$ & Corollary~\ref{cor:gauge}\\
	generator $ag+be_n$ & $\psi_z\mapsto\psi_{(z-b)/a}$ & Proposition~\ref{prop:affine}\\
		\bottomrule
	\end{tabular}
    \medskip
	\caption{Algebraic objects and their kernel realizations.} \label{tab:dictionary}
\end{table}

\subsection{Eigenfunction kernels and their jets}\label{sec:integraloperator}

Fix $n\ge0$ and an infinite set $\Lambda\subseteq\C$. We identify polynomials with their restrictions to $\Lambda$. Let $\mathcal F$ be a complex vector space of functions on $\Lambda$ containing $\P_n$, and let $D\colon\mathcal F\to\mathcal F$ be linear with $D\P_n\subseteq\P_n$. All spectral data in this subsection refer to $D|_{\P_n}$. Write
\begin{equation}\label{eq:omega}
\omega(z)=  \chi_{D|_{\P_n}}(z)=\prod_{k=0}^r(z-\alpha_k)^{m_k}, \qquad \sum_{k=0}^r m_k=n+1,
\end{equation}
with distinct $\alpha_k$ and positive $m_k$. At this stage $\omega$ is the characteristic polynomial; it is also the nodal polynomial once cyclicity has been established.

\begin{definition}[Analytic eigenfunction kernel]\label{def:kernel}
Let $W\subset\C$ be an open set containing $\alpha_0,\dots,\alpha_r$. A family $\psi_z\in\mathcal F$, $z\in W$, is an \textbf{analytic eigenfunction kernel} for $D$ (or simply, a kernel) if $z\mapsto\psi_z(x)$ is holomorphic for every $x\in\Lambda$, all $z$-derivatives of $\psi_z$ belong to $\mathcal F$, differentiation commutes with $D$ in the sense that $D\partial_z^\ell\psi_z=\partial_z^\ell(D\psi_z)$ for every $\ell\ge0$, and
\begin{equation}\label{eq:eigen}
    D\psi_z=z\,\psi_z,\qquad z\in W.
\end{equation}
\end{definition}

\begin{definition}[Divided differences operator] \label{def:divided}
Let $\mathcal H$ be the algebra of holomorphic germs at the nodes. For $f\in\mathcal H$, let $C=\bigsqcup_{k=0}^r C_k$, where $C_k$ is a small positively oriented circle around $\alpha_k$, enclosing no other node. Choose the circles so that their closed disks lie in $W$ and in the domain of a representative of $f$. For $x\in\Lambda$, we define the \textbf{divided differences operator}
\begin{equation}\label{eq:I}
    \Iop(f)(x):=\frac{1}{2\pi i}\oint_C f(z)\frac{\psi_z(x)}{\omega(z)}\,dz, \qquad f\in\mathcal H.
\end{equation}
\end{definition}

The name of the operator \eqref{eq:I} is justified by Hermite's contour formula, which gives
\[
    \Iop(f)(x)=\bigl(f\,\psi_\bullet(x)\bigr) \bigl[\alpha_0^{(m_0)},\dots,\alpha_r^{(m_r)}\bigr];
\]
the right-hand side is a divided difference of order $n$, with repeated nodes interpreted confluently.

Set
\begin{equation}\label{def:pi}
    e_n:=\Iop(1)=\psi_\bullet \bigl[\alpha_0^{(m_0)},\dots,\alpha_r^{(m_r)}\bigr].
\end{equation}
Observe that $e_n$ is a polynomial in $\P_n$ as soon as the jets \eqref{defVkl} below are (Lemma~\ref{lem:residue-map}), and that the definition \eqref{eq:I} fixes its normalization: $e_n$ is not necessarily monic.

For a single node at $0$, the divided difference in \eqref{def:pi} is the coefficient of $z^n$ in the Taylor expansion of $\psi_z$. For example:
	\begin{itemize}[leftmargin=2em,topsep=2pt,itemsep=2pt]
		\item $D=\partial_x$, $\psi_z=\ee^{xz}$, single node $0$: $e_n=x^n/n!$;
		\item $D=\Delta^+$, $\Delta^+f(x):=f(x+1)-f(x)$, $\psi_z=(1+z)^x$, single node $0$: $e_n=\binom xn$.
	\end{itemize}

For fixed $n$, the map \eqref{eq:I} depends on $\psi$ only through its normalized Taylor coefficients (its jets):
\begin{equation}\label{defVkl}
	\pi_{k,\ell}:=\left.\frac{1}{\ell!}\, \partial_z^\ell\psi_z\right|_{z=\alpha_k}, \qquad 0\le k\le r,\quad 0\le\ell<m_k.
\end{equation}

\begin{lemma}\label{lem:residue-map}
Suppose that all jets $\pi_{k,\ell}$ in \eqref{defVkl} belong to $\P_n$. Then $\Iop\colon\mathcal H\to\P_n$ is linear and satisfies, for every $f\in\mathcal H$,
\begin{equation}\label{eq:cyclic2}
    \Iop(zf)=D\,\Iop(f).
\end{equation}
Consequently,
\begin{equation}\label{eq:cyclic}
    \Iop(a) =\frac{1}{2\pi i}\oint_C a(z)\frac{\psi_z(x)}{\omega(z)}\,dz =a(D)e_n,\qquad a\in\C[z].
\end{equation}
Moreover, its restriction to $\C[z]$ induces the linear map
\[
    \bar\Iop\colon\C[z]/(\omega)\longrightarrow\P_n, \qquad [a]\longmapsto a(D)e_n.
\]
\end{lemma}
\begin{proof}
Expanding
\[
    \psi_z=\sum_{\ell=0}^{m_k-1}\pi_{k,\ell}(z-\alpha_k)^\ell +\mathcal O\bigl((z-\alpha_k)^{m_k}\bigr)
\]
near each node, the remainder contributes a holomorphic integrand. Hence
\begin{equation}\label{eq:residueexp}
    \Iop(f)=\sum_{k=0}^r\sum_{\ell=0}^{m_k-1} c_{k,\ell}(f)\,\pi_{k,\ell}, \qquad c_{k,\ell}(f):=\operatorname*{Res}_{z=\alpha_k} \frac{f(z)(z-\alpha_k)^\ell}{\omega(z)}.
\end{equation}
Thus $\Iop$ depends on $\psi$ only through the $\pi_{k,\ell}$, and its image lies in their span, hence in $\P_n$.

Writing $z=\alpha_k+(z-\alpha_k)$ gives
\[
    c_{k,\ell}(zf)=\alpha_kc_{k,\ell}(f)+c_{k,\ell+1}(f),
\]
where $c_{k,m_k}(f)=0$, since $f(z)(z-\alpha_k)^{m_k}/\omega(z)$ is holomorphic at $\alpha_k$.

Differentiating \eqref{eq:eigen} $\ell$ times at $z=\alpha_k$ and using the commutation of $D$ with $\partial_z$ gives the \emph{chain relations}
\begin{equation}\label{eq:jordan}
	(D-\alpha_kI)\,\pi_{k,\ell}=\pi_{k,\ell-1} \quad(1\le\ell<m_k), \qquad (D-\alpha_kI)\,\pi_{k,0}=0.
\end{equation}
Together with $\pi_{k,-1}=0$, these relations yield
\[
    D\Iop(f) =\sum_{k,\ell} \bigl(\alpha_kc_{k,\ell}(f)+c_{k,\ell+1}(f)\bigr)\pi_{k,\ell} =\Iop(zf).
\]
Iteration gives $\Iop(z^j)=D^je_n$, and \eqref{eq:cyclic} follows by linearity. If $f=\omega h$ with $h\in\mathcal H$, then every $c_{k,\ell}(f)$ vanishes, so $\Iop(f)=0$. This also shows that $\bar\Iop$ is well defined.
\end{proof}

The assumptions on $D$ and $\psi_z$ in Definition~\ref{def:kernel} do not guarantee automatically that $(D,e_n)$, with $e_n$ from \eqref{def:pi}, is cyclic. To obtain an isomorphism, we impose the following additional condition:
\begin{definition}[Spanning hypothesis]\label{def:spanninghyp}
The kernel satisfies the \textbf{spanning hypothesis} if all its jets belong to $\P_n$ and
\begin{equation}\label{eq:H}
    \{\pi_{k,\ell}:0\le k\le r,\ 0\le\ell<m_k\} \text{ is a basis of }\P_n.
\end{equation}
\end{definition}

\begin{lemma}\label{lem:kernel-cyclicity}
Suppose that all jets $\pi_{k,\ell}$ in \eqref{defVkl} belong to $\P_n$. The following conditions are equivalent:
\begin{enumerate}[label=\textup{(\alph*)},topsep=2pt,itemsep=2pt]
    \item the spanning hypothesis \eqref{eq:H} holds;
    \item $\pi_{k,0}=\psi_{\alpha_k}\not\equiv0$ for every $0\le k\le r$;
    \item $e_n$ given by \eqref{def:pi} is cyclic for $D|_{\P_n}$.
\end{enumerate}
\end{lemma}
\begin{proof}
By \eqref{eq:jordan} the jets at $\alpha_k$ form a chain in $V_k$. If $\psi_{\alpha_k}\ne0$, the chain is linearly independent: applying $(D-\alpha_k I)^L$ to a relation whose highest nonzero coefficient is $a_L$ gives $a_L\psi_{\alpha_k}=0$. Its $m_k$ members thus form a basis of $V_k$. Taking the direct sum over $k$ gives (a). Conversely, a basis cannot contain a zero vector. This proves the equivalence of (a) and (b).

To prove (a)$\Leftrightarrow$(c), consider the polynomials
\begin{equation}\label{eq:dualbasis}
    \hat p_{k,j}(z):=\frac{\omega(z)}{(z-\alpha_k)^{j+1}} \in\C[z]_{\le n}, \qquad 0\le k\le r,\quad 0\le j<m_k.
\end{equation}
They form a basis of $\C[z]_{\le n}$ by uniqueness of partial fraction decompositions. Moreover,
\[
    c_{k,\ell}(\hat p_{k',j})=\delta_{kk'}\delta_{\ell j},
\]
so \eqref{eq:residueexp} gives $\Iop(\hat p_{k,j})=\pi_{k,j}$. Together with \eqref{eq:cyclic}, this gives
\[
    \Span\{\pi_{k,\ell}\} =\Iop(\C[z]_{\le n}) =\Span\{e_n,De_n,\ldots,D^ne_n\}.
\]
This proves (a)$\Leftrightarrow$(c).
\end{proof}

Note that the cyclicity of $D|_{\P_n}$ is not assumed in this subsection: when the jets belong to $\P_n$ and no $\psi_{\alpha_k}$ vanishes identically, it follows from \textup{(c)}. The proof also shows that the jets of a kernel are determined by $D$ and its unit: if all $\pi_{k,\ell}$ belong to $\P_n$, then $\Iop(\hat p_{k,j})=\pi_{k,j}$ and \eqref{eq:cyclic} give
\begin{equation}\label{eq:jetsfromunit}
	\pi_{k,j}=\left(\frac{\omega}{(\cdot-\alpha_k)^{j+1}}\right)(D)\,e_n, \qquad 0\le k\le r,\quad 0\le j<m_k .
\end{equation}

We can now identify the construction of Lemma~\ref{lem:residue-map} with the cyclic-pair construction of Section~\ref{sec:cyclicconv}.

\begin{theorem}[Kernel realization]\label{lem:intertwine}
Assume the spanning hypothesis \eqref{eq:H}. Then $(D|_{\P_n},e_n)$ is a cyclic pair with nodal polynomial $\omega$, and
\[
    \bar\Iop=\Phi_{e_n}\colon\C[z]/(\omega)\longrightarrow\P_n
\]
is a linear isomorphism. For every $p\in\P_n$, its symbol is the unique $\hat p\in\C[z]_{\le n}$ satisfying $\Iop(\hat p)=p$.
\end{theorem}
\begin{proof}
Lemma~\ref{lem:kernel-cyclicity} makes $e_n$ cyclic for $D|_{\P_n}$, so $\omega=\chi_{D|_{\P_n}}$ is its nodal polynomial. Lemma~\ref{lem:residue-map} identifies $\bar\Iop$ with $\Phi_{e_n}$, which is an isomorphism by Proposition~\ref{prop:Phi}. The unique representative of degree at most $n$ in each residue class gives the symbol.
\end{proof}

By \eqref{eq:residueexp}, $\Iop(f)$ depends on $f$ only through its Taylor coefficients of order less than $m_k$ at each node $\alpha_k$, that is, through its Hermite interpolant. This identifies the symbol of $\Iop(f)$:
\begin{proposition}[Hermite interpolation]\label{prop:hermite-reduction}
	For $f\in\mathcal H$, let $H_f\in\C[z]_{\le n}$ be the unique Hermite interpolant satisfying
	\[
	H_f(z)=f(z)+O\bigl((z-\alpha_k)^{m_k}\bigr) \qquad\text{as }z\to\alpha_k,\quad 0\le k\le r.
	\]
	\begin{enumerate}[label=\textup{(\roman*)},leftmargin=2.4em]
		\item $\Iop(f)=\Iop(H_f)$.
		\item If all jets $\pi_{k,\ell}$ in \eqref{defVkl} belong to $\P_n$, then
		\begin{equation}\label{hermiteint}
			\Iop(f)=H_f(D)e_n .
		\end{equation}
		\item Under the spanning hypothesis \eqref{eq:H}, $H_f$ is the symbol of $\Iop(f)$: $\widehat{\Iop(f)}=H_f$.
	\end{enumerate}
\end{proposition}
\begin{proof}
	(i) Since $f-H_f\in\omega\mathcal H$, the function $(f-H_f)\psi_\bullet(x)/\omega$ is holomorphic inside each $C_k$, so the equality follows from Cauchy's theorem.

	(ii) By (i) and \eqref{eq:cyclic}, $\Iop(f)=\Iop(H_f)=H_f(D)e_n$.

	(iii) By Theorem~\ref{lem:intertwine}, $(D|_{\P_n},e_n)$ is a cyclic pair with nodal polynomial $\omega$. Since $\deg H_f\le n$, the identity \eqref{hermiteint} exhibits $H_f$ as the symbol of $\Iop(f)$ (Definition~\ref{def:symbol}).
\end{proof}

\begin{proposition}[Holomorphic functional calculus]\label{prop:Ihom}
	Assume the spanning hypothesis \eqref{eq:H}. Then $\Iop\colon\mathcal H\to(\P_n,\conv_n)$ is a surjective algebra homomorphism with kernel $\omega\mathcal H$:
	\begin{equation}\label{eq:Ihom}
		\Iop(fg)=\Iop(f)\conv_n\Iop(g),\qquad \Iop(1)=e_n, \qquad f,g\in\mathcal H .
	\end{equation}
\end{proposition}
\begin{proof}
	The polynomials $H_fH_g$ and $H_{fg}$ agree with $fg$ to order $m_k$ at each $\alpha_k$, so $H_fH_g\equiv H_{fg}\bmod\omega$. By \eqref{hermiteint} and the last assertion of Theorem~\ref{thm:cyclic},
	\[
	\Iop(f)\conv_n\Iop(g)=(H_fH_g)(D)\,e_n=H_{fg}(D)\,e_n=\Iop(fg).
	\]
	Surjectivity follows from Theorem~\ref{lem:intertwine}. Finally, $\Iop(f)=0$ if and only if its symbol $H_f$ vanishes, that is, if and only if $f\in\omega\mathcal H$.
\end{proof}

The contour formulas for the product, for the inverse and for the primitive idempotents are three instances of \eqref{eq:Ihom}.

\begin{proposition}[Contour integral representation of the convolution] \label{prop:contour-convolution}
Assume the spanning hypothesis \eqref{eq:H}, and let $\conv_n=\conv_{D,e_n}$ be the convolution induced by the cyclic pair $(D|_{\P_n},e_n)$. Then, for every $p,q\in\P_n$,
\begin{equation}\label{eq:conv}
    p\conv_n q =\hat p(D)\hat q(D)e_n =\Iop(\hat p\hat q) =\frac{1}{2\pi i}\oint_C \hat p(z)\hat q(z)\frac{\psi_z(x)}{\omega(z)}\,dz.
\end{equation}
In particular, the contour integral automatically performs the reduction of $\hat p\hat q$ modulo $\omega$.
\end{proposition}
\begin{proof}
By Theorem~\ref{lem:intertwine}, $p=\Iop(\hat p)$ and $q=\Iop(\hat q)$, so \eqref{eq:Ihom} with $f=\hat p$, $g=\hat q$ gives $p\conv_nq=\Iop(\hat p\hat q)$. The first equality in \eqref{eq:conv} is \eqref{eq:operator-product}, and the last is \eqref{eq:I}. Since the kernel of $\Iop$ is $\omega\mathcal H$, the integral depends only on the class of $\hat p\hat q$ modulo $\omega$.
\end{proof}

The invertibility criterion in Proposition~\ref{prop:invertible} leads to the following contour formula.

\begin{corollary}\label{cor:inverse}
Assume the spanning hypothesis \eqref{eq:H}, and let $p\in\P_n$ satisfy $\hat p(\alpha_k)\neq0$ for every $0\le k\le r$. Then $p$ is $\conv_n$-invertible, with
\begin{equation}\label{eq:inverse}
    p^{\conv_n(-1)}=\Iop\!\left(\frac{1}{\hat p}\right) =\sum_{k=0}^{r}\frac{1}{2\pi i}\oint_{C_k} \frac{1}{\hat p(z)}\,\frac{\psi_z(x)}{\omega(z)}\,dz,
\end{equation}
where each $C_k$ encloses $\alpha_k$ but no zero of $\hat p$.
\end{corollary}
\begin{proof}
Since $\hat p$ does not vanish at the nodes, $1/\hat p\in\mathcal H$, and \eqref{eq:Ihom} with $f=\hat p$, $g=1/\hat p$ gives $p\conv_n\Iop(1/\hat p)=\Iop(1)=e_n$. The contour formula is \eqref{eq:I}.
\end{proof}

The decomposition $C=\bigsqcup_kC_k$ of the contour is the decomposition of the unit into primitive idempotents.

\begin{corollary}\label{cor:kernel-idempotents}
	Assume the spanning hypothesis \eqref{eq:H}, and let $E_0,\dots,E_r$ be the primitive idempotents \eqref{eq:Ek} of $(\P_n,\conv_n)$. Then, for $0\le k\le r$ and $p\in\P_n$,
	\begin{equation}\label{eq:Ekcontour}
		E_k=\frac{1}{2\pi i}\oint_{C_k}\frac{\psi_z(x)}{\omega(z)}\,dz =\sum_{\ell=0}^{m_k-1}c_{k,\ell}(1)\,\pi_{k,\ell}, \qquad E_k\conv_np=\frac{1}{2\pi i}\oint_{C_k} \hat p(z)\,\frac{\psi_z(x)}{\omega(z)}\,dz ,
	\end{equation}
	with $c_{k,\ell}$ as in \eqref{eq:residueexp}; explicitly, with $\varrho_k$ from \eqref{primitiveidemp1}, $c_{k,\ell}(1)=\frac{1}{(m_k-1-\ell)!} \bigl(1/\varrho_k\bigr)^{(m_k-1-\ell)}(\alpha_k)$.
\end{corollary}
\begin{proof}
	Let $\chi_k\in\mathcal H$ be the germ equal to $1$ near $\alpha_k$ and to $0$ near the other nodes. By \eqref{eq:I}, for every $f\in\mathcal H$,
	\[
	\Iop(\chi_kf) =\frac{1}{2\pi i}\oint_{C_k}f(z)\,\frac{\psi_z(x)}{\omega(z)}\,dz .
	\]
	By \eqref{eq:epsiloncongruence}, the Hermite interpolant of $\chi_k$ is $\varepsilon_k$, so $\Iop(\chi_k)=\varepsilon_k(D)\,e_n=E_k$ by \eqref{hermiteint} and \eqref{eq:Ek}; this is the case $f=1$. By \eqref{eq:Ihom}, $E_k\conv_np=\Iop(\chi_k)\conv_n\Iop(\hat p)=\Iop(\chi_k\hat p)$, which is the case $f=\hat p$. The expansion in the jets is the $k$-th term of \eqref{eq:residueexp}.
\end{proof}

So far the kernel was given, and it produced the unit $e_n=\Iop(1)$ and the contour formulas. Conversely, every pair $(D,e)$ comes with a kernel of its own, with no analysis involved: a family $\psi^e_z$, polynomial in both $x$ and $z$, which has unit $e$ and for which all the contour formulas hold. The price to pay is that $\psi^e_z$ is an eigenfunction of $D$ only up to a multiple of $\omega(z)$, see \eqref{eq:residual} below. This is harmless: the contour integrals depend on the kernel only through its Taylor coefficients of order less than $m_k$ at each node $\alpha_k$, and a multiple of $\omega(z)$ does not contribute to them. For instance, for $D=\partial_x$ and $e=x^n/n!$ we get $\psi^e_z=\sum_{k=0}^n(xz)^k/k!$, the Taylor polynomial of $\ee^{xz}$ of degree $n$ in $z$.
\begin{proposition}[Canonical polynomial kernel]\label{prop:kernelvector}
	Let $D\in\End(\P_n)$, let $\omega=\chi_D$ be as in \eqref{eq:omega}, and let $e\in\P_n$. Put
	\begin{equation}\label{eq:canonicalkernel}
		\psi_z^e:=\Omega(z,D)\,e, \qquad \Omega(z,s):=\frac{\omega(z)-\omega(s)}{z-s}\in\C[z,s].
	\end{equation}
	Then $\psi^e_z$ is a polynomial in $z$ of degree at most $n$ with coefficients in $\P_n$, it satisfies
	\begin{equation}\label{eq:residual}
	(D-zI)\,\psi^e_z=-\omega(z)\,e,
	\end{equation}
	and, for every $f\in\mathcal H$,
	\begin{equation}\label{eq:canonicalI}
		\frac{1}{2\pi i}\oint_C f(z)\,\frac{\psi^e_z}{\omega(z)}\,dz=H_f(D)\,e ,
	\end{equation}
	where $H_f$ is the Hermite interpolant of $f$ modulo $\omega$. In particular, the left-hand side equals $e$ for $f\equiv1$, and if $e$ is cyclic for $D$, then
	\[
	p\conv_{D,e}q=\frac{1}{2\pi i}\oint_C \hat p(z)\hat q(z)\,\frac{\psi^e_z}{\omega(z)}\,dz, \qquad p,q\in\P_n .
	\]
\end{proposition}
\begin{proof}
Substitute $s=D$ in $(z-s)\Omega(z,s)=\omega(z)-\omega(s)$ and use $\omega(D)=0$. This gives \eqref{eq:residual} and, off the nodes,
\[
                 \frac{\psi_z^e}{\omega(z)}=(zI-D)^{-1}e .
\]
On $V_k$ the resolvent is the finite sum $\sum_{j=0}^{m_k-1}N_k^j/(z-\alpha_k)^{j+1}$. Cauchy's formula therefore evaluates its integral against $f$ as $\sum_{j<m_k}f^{(j)}(\alpha_k)N_k^j/j!$. Since $H_f$ has exactly these Taylor coefficients, this is $H_f(D)|_{V_k}$ by \eqref{eq:localtaylor}. Applying the result on all blocks to $e$ proves \eqref{eq:canonicalI}. The degree bound follows from \eqref{eq:canonicalkernel}, and the last two assertions follow by taking $f=1$ and $f=\hat p\hat q$.
\end{proof}

\begin{remark}[Kernels modulo $\omega$]\label{rem:kernelmodomega}
	The family $\psi^e_z$ is not a kernel in the sense of Definition~\ref{def:kernel}: by \eqref{eq:residual}, it satisfies \eqref{eq:eigen} only modulo $\omega$. Differentiating \eqref{eq:residual} $\ell<m_k$ times at $z=\alpha_k$ shows that its jets still satisfy the chain relations \eqref{eq:jordan}. The proofs of Lemmas~\ref{lem:residue-map} and~\ref{lem:kernel-cyclicity}, of Theorem~\ref{lem:intertwine}, of Propositions~\ref{prop:hermite-reduction}, \ref{prop:Ihom} and~\ref{prop:contour-convolution}, and of Corollaries~\ref{cor:inverse} and~\ref{cor:kernel-idempotents} use \eqref{eq:eigen} only through \eqref{eq:jordan} and the holomorphy in $z$. Hence these results, and \eqref{eq:jetsfromunit}, remain valid for $\psi^e_z$.

	In particular, let $\psi$ be an analytic eigenfunction kernel with jets in $\P_n$ and unit $e_n=\Iop(1)$. By \eqref{eq:canonicalI} with $f\equiv1$, the family $\psi^{e_n}_z$ also has unit $e_n$, hence the same jets \eqref{eq:jetsfromunit}; being a polynomial in $z$ of degree at most $n$, it is the Hermite interpolant of $z\mapsto\psi_z$ modulo $\omega$. Thus $e\mapsto\psi^e$ and $\psi\mapsto\Iop(1)$ are mutually inverse bijections between the cyclic vectors of $D$ and the kernels modulo $\omega$ that satisfy the spanning hypothesis, two kernels being identified when they have the same jets \eqref{defVkl}.
\end{remark}

\subsection{Kernels along the flag: Newton series}\label{sec:newtonseries}
We return to the setting of Section~\ref{sec:newnode}. Let $\mathcal F$ be a space of functions on $\Lambda$ containing $\C[x]$, and let $D\colon\mathcal F\to\mathcal F$ be linear with $D\P_n\subseteq\P_n$ for every $n\ge0$. Let $\psi$ be an analytic eigenfunction kernel for $D$ on an open set $W$ containing every $\lambda_j$, $j\ge0$. We write $\Iop_n$ for the operator \eqref{eq:I} with $\omega=\omega_n$, and $\Iop_{-1}:=0$.

\begin{corollary}\label{cor:contourcoherent}
	Assume that $\psi$ satisfies the spanning hypothesis \eqref{eq:H} in every degree $n\ge0$. Then, for every $n\ge0$ and every $f$ holomorphic near $\lambda_0,\dots,\lambda_n$,
	\begin{equation}\label{eq:stepdowncontour}
		(D-\lambda_nI)\,\Iop_n(f)=\Iop_{n-1}(f).
	\end{equation}
	In particular, the units $e_n:=\Iop_n(1)=\psi_\bullet[\lambda_0,\dots,\lambda_n]$ form a coherent sequence, and Theorem~\ref{thm:phi} and Corollary~\ref{cor:lowerunits} apply to the contour convolutions $\conv_n$.
\end{corollary}
\begin{proof}
	By \eqref{eq:cyclic2} with $\omega=\omega_n$, and by \eqref{eq:nested},
	\[
	(D-\lambda_nI)\,\Iop_n(f)=\Iop_n\bigl((z-\lambda_n)f\bigr) =\frac{1}{2\pi i}\oint_C f(z)\,\frac{\psi_z}{\omega_{n-1}(z)}\,dz .
	\]
	If $\lambda_n$ is a node of $\omega_{n-1}$, the contour $C$ is admissible for $\Iop_{n-1}$. Otherwise the integrand is holomorphic inside the circle around $\lambda_n$, which may be removed. For $n=0$ the integrand is holomorphic, and the integral vanishes. Each $e_n$ is cyclic for $D|_{\P_n}$ by Lemma~\ref{lem:kernel-cyclicity}, and \eqref{eq:stepdowncontour} with $f\equiv1$ is the coherence relation.
\end{proof}

Thus the step-down map $\Psi_n$ cancels one factor of $\omega_n$ in the contour integral. The polynomial kernels of Proposition~\ref{prop:kernelvector} behave in the same way; here no analytic kernel is needed.

\begin{proposition}[Newton series]\label{prop:newtonkernel}
	Let $(e_n)_{n\ge0}$ be a coherent sequence for $D$.
	\begin{enumerate}[label=\textup{(\roman*)},leftmargin=2.4em]
		\item For every $n\ge0$, the polynomial kernel \eqref{eq:canonicalkernel} of $(D|_{\P_n},e_n)$ is
		\begin{equation}\label{eq:newtonkernel}
			\psi_z^{e_n}=\sum_{j=0}^{n}e_j\,\omega_{j-1}(z) .
		\end{equation}
		Thus the polynomial kernels of the successive degrees are the partial sums of the Newton series $\sum_{j\ge0}e_j\,\omega_{j-1}(z)$.
		\item In the situation of Corollary~\ref{cor:contourcoherent}, let $e_n=\Iop_n(1)$, and suppose that there are polynomials $b_m$ with
		\[
		\psi_z(x)=\sum_{m\ge0}\omega_{m-1}(z)\,b_m(x)
		\]
		for $x$ in an infinite set, the series converging uniformly for $z$ on the contours of \eqref{eq:I}. Then $e_j=b_j$ for every $j\ge0$.
	\end{enumerate}
\end{proposition}
\begin{proof}
	(i) For $0\le j\le n$,
	\[
	\omega_j(z)\,\frac{\omega_n}{\omega_j}(s) -\omega_{j-1}(z)\,\frac{\omega_n}{\omega_{j-1}}(s) =(z-s)\,\omega_{j-1}(z)\,\frac{\omega_n}{\omega_j}(s),
	\]
	and summation over $j$ gives $\Omega(z,s)=\sum_{j=0}^{n}\omega_{j-1}(z)\,\frac{\omega_n}{\omega_j}(s)$ for $\omega=\omega_n$ in \eqref{eq:canonicalkernel}. Now apply this operator identity to $e_n$ and use \eqref{eq:lowerunit} with $p=e_n$.

	(ii) Integrate the series term by term in $e_j=\Iop_j(1)$. For $m>j$ the factor $\omega_j$ divides $\omega_{m-1}$, so the integrand is holomorphic inside $C$. For $m\le j$ the term contributes $\omega_{m-1}[\lambda_0,\dots,\lambda_j]\,b_m=\delta_{mj}\,b_m$, since $\omega_{m-1}$ is monic of degree $m$. Hence the polynomials $e_j$ and $b_j$ agree on an infinite set.
\end{proof}

In the situation of Corollary~\ref{cor:contourcoherent}, \eqref{eq:newtonkernel} is the Newton form of the Hermite interpolant of $z\mapsto\psi_z$ modulo $\omega_n$ (Remark~\ref{rem:kernelmodomega}), and \textup{(ii)} identifies the units with the Newton coefficients of the kernel itself. For instance, for $D=x\partial_x$ and $\psi_z=x^z$, the binomial series $x^z=\sum_m\binom zm(x-1)^m$, $|x-1|<1$, with $\binom zm=\omega_{m-1}(z)/m!$, gives $e_j=(x-1)^j/j!$.

\subsection{Changing the kernel: gauge transformations and affine rescaling}\label{sec:gauge}

For a kernel satisfying \eqref{eq:H} write $e_n=\Iop(1)$. Multiplying the kernel by a scalar function of $z$ leaves the eigenfunction equation intact, but changes the residues defining $e_n$. This is the kernel counterpart of the twist, and every cyclic vector can be reached in this way.

\begin{corollary}[Gauge transformations]\label{cor:gauge}
	Let $c\in\mathcal H$. Then $c(z)\psi_z$ is again a kernel for $D$, with jets in $\P_n$, divided differences operator $f\mapsto\Iop(cf)$, and unit
	\[
	e_n^{c}=\Iop(c)=H_c(D)\,e_n ,
	\]
	where $H_c$ is the Hermite interpolant of $c$ modulo $\omega$ (Proposition~\ref{prop:hermite-reduction}). It satisfies the spanning hypothesis \eqref{eq:H} if and only if $c(\alpha_k)\neq0$ for $0\le k\le r$, and in that case its convolution $\conv_{D,e_n^c}$ is the twist of $\conv_n$ by $e^c_n$. Conversely, every cyclic vector of $D$ is the unit of such a gauge transformation.
\end{corollary}
\begin{proof}
On a sufficiently small neighborhood of each node, $c\psi_z$ satisfies the same eigenfunction equation as $\psi_z$. Its jets are linear combinations of the original polynomial jets by the Leibniz rule. The zeroth one is $c(\alpha_k)\psi_{\alpha_k}$, so Lemma~\ref{lem:kernel-cyclicity} gives the asserted criterion. The contour operator for the new family sends $f$ to $\Iop(cf)$. In particular its unit is $\Iop(c)=H_c(D)e_n$ by \eqref{hermiteint}. When $c$ is nonzero at every node, Proposition~\ref{prop:twisting} gives the new product. Conversely, for any cyclic vector $u$ take $c=\hat u$. Then $\Iop(c)=u$ and $c$ is nonzero at the nodes.
\end{proof}

An affine change of the spectral parameter combines a change of generator with a gauge transformation by a constant.

\begin{proposition}[Affine rescaling]\label{prop:affine}
	Let $a\neq0$ and $b\in\C$, and set $\widetilde D:=aD+bI$ and $\widetilde\psi_z:=\psi_{(z-b)/a}$. Then $\widetilde\psi$ is a kernel for $\widetilde D$ satisfying the spanning hypothesis \eqref{eq:H}, with nodes $\widetilde\alpha_k=a\alpha_k+b$ of the same multiplicities $m_k$, and
	\[
	\widetilde e_n=a^{-n}e_n,\qquad \conv_{\widetilde D,\widetilde e_n}=a^{n}\conv_n .
	\]
	In particular, a pure shift of the spectral parameter ($a=1$) changes neither the unit nor the product.
\end{proposition}
\begin{proof}
	$\widetilde D\widetilde\psi_z=\bigl(a\tfrac{z-b}a+b\bigr)\widetilde\psi_z=z\,\widetilde\psi_z$, and the chain rule gives $\widetilde\pi_{k,\ell}=a^{-\ell}\pi_{k,\ell}$, so \eqref{eq:H} holds for $\widetilde\psi$. The nodes and multiplicities are those of \eqref{eq:charpolyaD} with $a(z)=az+b$. Since $\widetilde\omega(z)=a^{n+1}\omega\bigl(\tfrac{z-b}{a}\bigr)$, the substitution $z=au+b$ in \eqref{def:pi} gives $\widetilde e_n=a^{-n}e_n$. Finally, by \eqref{eq:scale-unit} and \eqref{eq:affineinvariance}, $\conv_{aD+bI,\,a^{-n}e_n}=a^n\conv_{aD+bI,\,e_n}=a^n\conv_{D,e_n}$.
\end{proof}

The factor $a^{-n}$ comes from the contour normalization \eqref{def:pi} of the unit.
It disappears if the original and rescaled units are assigned the same normalization,
for instance, if both are normalized to be monic.

Finally, we consider a nonlinear reparametrization of the spectral variable. It arises in Section~\ref{sec:examples1} for operators that are functions of $\partial_x$, and in the Jacobi example.

\begin{remark}[Reparametrizing the spectral variable]\label{rem:reparam}
		Let $\omega$, $\alpha_k$ and $m_k$ be as in \eqref{eq:omega}. Suppose that $\psi_z\in\mathcal F$ is defined for $z$ in an open set $W'\subseteq\C$, that $z\mapsto\psi_z(x)$ is holomorphic for every $x\in\Lambda$, that all $z$-derivatives of $\psi_z$ belong to $\mathcal F$ and commute with $D$ as in Definition~\ref{def:kernel}, and that $D\psi_z=\lambda(z)\psi_z$ with $\lambda$ holomorphic on $W'$. Assume that there are distinct points $\tau_k\in W'$ with $\lambda(\tau_k)=\alpha_k$, $0\le k\le r$. Put $\Omega_\lambda(z):=\prod_k(z-\tau_k)^{m_k}$ and define $\Iop_\lambda$ by \eqref{eq:I} with $\Omega_\lambda$ in place of $\omega$ and contours around the $\tau_k$. Assume that the jets of $\psi$ at the $\tau_k$ belong to $\P_n$ and form a basis. The residue-dual polynomials $\Omega_\lambda(z)/(z-\tau_k)^{j+1}$ are mapped to these jets, so $\bar\Iop_\lambda\colon\C[z]/(\Omega_\lambda)\to\P_n$ is a linear isomorphism. Transporting the product of $\C[z]/(\Omega_\lambda)$ gives a convolution with unit $e:=\Iop_\lambda(1)$ and operator
	\[
	D':=\bar\Iop_\lambda\,M_{[z]}\,\bar\Iop_\lambda^{-1},
	\]
	a cyclic operator with nodes $\tau_k$ of multiplicities $m_k$, so that this convolution is $\conv_{D',e}$. Since $D\,\Iop_\lambda(f)=\Iop_\lambda(\lambda f)$ and $D'\,\Iop_\lambda(f)=\Iop_\lambda(zf)$, we have $D=H_\lambda(D')$, with $H_\lambda$ the Hermite interpolant of $\lambda$ modulo $\Omega_\lambda$; that is, $D=M_h$ for $h:=H_\lambda(D')e$. By Proposition~\ref{prop:generators}, $h$ generates $(\P_n,\conv_{D',e})$ if and only if
	\begin{equation}\label{eq:reparamcriterion}
		\lambda(\tau_j)\neq\lambda(\tau_k)\quad(j\neq k),\qquad \lambda'(\tau_k)\neq0\quad\text{if }m_k\ge2 .
	\end{equation}
	The first condition holds by the choice of the $\tau_k$. When the second holds as well, Corollary~\ref{cor:changegen} shows that $D$ is cyclic with nodal polynomial $\omega$ and that $\conv_{D',e}=\conv_{D,e}$: the reparametrization changes the distinguished generator and keeps the unit and the product. By Proposition~\ref{prop:twisting}, $\conv_{D,e}$ is then a twist of the convolution of any other cyclic pair with operator $D$. If the second condition in \eqref{eq:reparamcriterion} fails, then $D=H_\lambda(D')$ is not cyclic on $\P_n$, although $D'$ is (Proposition~\ref{prop:generators}). Proposition~\ref{prop:affine} is the case of an affine $\lambda$, for which the criterion holds automatically.
\end{remark}

\section{The Lagrange and Taylor cases}\label{sec:particularcases}

In Sections~\ref{sec:background}--\ref{sec:ana-properties} the convolution was computed through the symbols: to find $p\conv_nq$ one first has to solve $p=\hat p(D)e_n$ and $q=\hat q(D)e_n$, and then either reduce $\hat p\hat q$ modulo $\omega$ or evaluate a contour integral. In the two extreme cases of Definition~\ref{def:twocases} this detour is not necessary. The kernel provides a distinguished basis of $\P_n$, and in terms of the coefficients of $p$ and $q$ in this basis the convolution, the unit, the symbols and the inverse are all explicit. For simple nodes the basis consists of eigenfunctions of $D$, and the convolution is a weighted coordinatewise product; at a single node the successive derivatives of the kernel give a Jordan chain, and the convolution is a truncated Cauchy product. These are the formulas used in the examples of Section~\ref{sec:examples1}; for $\muls_n$ and $\adds_n$ they are, up to normalization, the classical coefficient formulas (Examples~\ref{example:mult} and~\ref{example:additive}).

Assume throughout that $D$ acts on $\mathcal F\supseteq\P_n$, that its analytic kernel satisfies \eqref{eq:H}, and that $e_n=\Iop(1)$. By \eqref{eq:jetsfromunit}, both bases can also be obtained directly from $D$ and $e_n$:
\[
\psi_{\alpha_k}=\frac{\omega}{z-\alpha_k}(D)\,e_n=\omega'(\alpha_k)\,E_k \quad\text{(Lagrange case)}, \qquad \pi_\ell=(D-\alpha I)^{n-\ell}e_n \quad\text{(Taylor case)},
\]
where $E_k$ are the primitive idempotents \eqref{eq:Ek}. Thus the formulas below are those of Proposition~\ref{prop:idempotents} in the Lagrange case, and those of the Jordan chain generated by $e_n$ in the Taylor case, written in the coordinates supplied by the kernel.

\begin{theorem}[Lagrange case]\label{thm:hadamard}
	Assume the spanning hypothesis \eqref{eq:H} and that all nodes are simple, so $r=n$. Then the eigenfunctions $\psi_{\alpha_0},\dots,\psi_{\alpha_n}$ form a basis of $\P_n$, and for $p=\sum_{k=0}^n a_k\psi_{\alpha_k}$ and $q=\sum_{k=0}^n b_k\psi_{\alpha_k}$,
	\begin{equation}\label{eq:hadamard}
		p\conv_nq=\sum_{k=0}^{n}\omega'(\alpha_k)\,a_kb_k\,\psi_{\alpha_k}.
	\end{equation}
	The symbol of $p$ is
	\begin{equation}\label{eq:phat1}
		\hat p(z)=\omega(z)\sum_{k=0}^n\frac{a_k}{z-\alpha_k}, \qquad\text{so that}\qquad \hat p(\alpha_k)=\omega'(\alpha_k)\,a_k,\quad 0\le k\le n.
	\end{equation}
	The unit is
	\begin{equation}\label{eq:lagrange-unit}
		e_n=\sum_{k=0}^n E_k,\qquad E_k:=\frac{\psi_{\alpha_k}}{\omega'(\alpha_k)},
	\end{equation}
	and the normalized eigenfunctions $E_0,\dots,E_n$ are the primitive idempotents of $(\P_n,\conv_n)$.
\end{theorem}
\begin{proof}
	By \eqref{eq:H}, the $n+1$ eigenfunctions $\psi_{\alpha_k}$ span $\P_n$, so they form a basis. Since the nodes are simple, the residue formula \eqref{eq:I} gives
	\[
	\Iop(f)=\sum_{k=0}^n \frac{f(\alpha_k)}{\omega'(\alpha_k)}\,\psi_{\alpha_k}, \qquad f\in\mathcal H.
	\]
	Comparing $p=\Iop(\hat p)$ with its expansion in this basis yields $\hat p(\alpha_k)=\omega'(\alpha_k)a_k$, and Lagrange interpolation then gives \eqref{eq:phat1}. Applying the residue formula to $p\conv_nq=\Iop(\hat p\hat q)$ proves \eqref{eq:hadamard}, and setting $f=1$ gives \eqref{eq:lagrange-unit}. Finally, the $k$-th term of this sum is the residue of $\psi_z/\omega(z)$ at $z=\alpha_k$, which is the primitive idempotent $E_k$ by \eqref{eq:Ekcontour}.
\end{proof}

\begin{corollary}\label{cor:lagrange-inverse}
Under the hypotheses of Theorem~\ref{thm:hadamard}, $p=\sum_{k=0}^n a_k\psi_{\alpha_k}$ is $\conv_n$-invertible if and only if every $a_k$ is nonzero. In that case,
\begin{equation}\label{inverse1}
    p^{\conv_n(-1)}=\sum_{k=0}^{n}\frac{\psi_{\alpha_k}}{\hat p(\alpha_k)\,\omega'(\alpha_k)} =\sum_{k=0}^{n}\frac{\psi_{\alpha_k}}{\omega'(\alpha_k)^{2}\,a_k}.
\end{equation}
\end{corollary}
\begin{proof}
In \eqref{eq:hadamard} the $k$-th coefficient of $p\conv_nq$ is $\omega'(\alpha_k)a_kb_k$, whereas that of $e_n$ is $1/\omega'(\alpha_k)$. Equating them gives \eqref{inverse1}, since $\hat p(\alpha_k)=\omega'(\alpha_k)a_k$.
\end{proof}

In the Taylor case, there is a single node $\alpha$ of multiplicity $n+1$. The spectral jets replace the eigenfunction basis. We suppress the node index in \eqref{defVkl} and write $\pi_\ell$ for $\pi_{0,\ell}$. In reversed jet coordinates, the convolution becomes a truncated Cauchy product.

\begin{theorem}[Taylor case]\label{thm:confhadamard}
Assume the spanning hypothesis \eqref{eq:H} and that $\omega(z)=(z-\alpha)^{n+1}$. The spectral jets
\[
\pi_\ell=\frac1{\ell!}\left.\partial_z^\ell\psi_z\right|_{z=\alpha}, \qquad 0\le\ell\le n,
\]
form a basis of $\P_n$. For $p,q\in\P_n$, write $p=\sum_{\ell=0}^n a_\ell\pi_\ell$ and $q=\sum_{\ell=0}^n b_\ell\pi_\ell$. Then
\begin{equation}\label{eq:cauchy}
    p\conv_n q=\sum_{\ell=0}^{n} \Bigl(\sum_{\substack{i+j=n+\ell\\0\le i,j\le n}}a_i b_j\Bigr)\,\pi_\ell.
\end{equation}
The symbol of $p$ and the unit are
\begin{equation}\label{hatpconfluent}
	\hat p(z)=\sum_{\ell=0}^n a_\ell(z-\alpha)^{n-\ell}, \qquad e_n=\pi_n .
\end{equation}
\end{theorem}
\begin{proof}
By \eqref{eq:dualbasis}, $\Iop\bigl((z-\alpha)^{n-\ell}\bigr)=\pi_\ell$ for $0\le\ell\le n$. This gives the symbol formula in \eqref{hatpconfluent} and, since $e_n=\Iop(1)$, the unit. In
\[
\hat p(z)\hat q(z)=\sum_{i,j=0}^n a_i b_j(z-\alpha)^{2n-i-j},
\]
a term survives modulo $(z-\alpha)^{n+1}$ precisely when $i+j=n+\ell$ for some $0\le\ell\le n$; its exponent is then $n-\ell$. Applying $\Iop$ gives \eqref{eq:cauchy}.
\end{proof}

\begin{corollary}\label{cor:taylor-inverse}
Under the hypotheses of Theorem~\ref{thm:confhadamard}, $p=\sum_{\ell=0}^n a_\ell\pi_\ell$ is $\conv_n$-invertible if and only if $a_n\neq0$. In that case,
\begin{equation}\label{eq:explicitinverse2}
    p^{\conv_n(-1)}(x)=\frac{1}{n!}\,\frac{\partial^{n}}{\partial z^{n}} \left[\frac{\psi_z(x)}{\hat p(z)}\right]_{z=\alpha}.
\end{equation}
\end{corollary}
\begin{proof}
By \eqref{hatpconfluent}, $\hat p(\alpha)=a_n$, so the criterion follows from Proposition~\ref{prop:invertible}. When $a_n\neq0$, the function $1/\hat p$ is holomorphic near $\alpha$. Formula~\eqref{eq:inverse} then reduces to the residue at $\alpha$, which is \eqref{eq:explicitinverse2} by Cauchy's differentiation formula.
\end{proof}

Theorem~\ref{cor:structure} unifies \eqref{eq:hadamard} and \eqref{eq:cauchy}: the general convolution algebra is isomorphic to a direct sum of truncated polynomial algebras, one for each node.

\begin{remark}\label{rem:twocasesrelation}
The two models are connected by coalescence of nodes. Let $\alpha_0(\varepsilon),\dots,\alpha_n(\varepsilon)$ be distinct for $\varepsilon\ne0$, with $\alpha_k(\varepsilon)\to\alpha$ for $0\le k\le n$. For a fixed polynomial symbol, its divided differences at these nodes converge to the corresponding Taylor coefficients at $\alpha$. This is the passage from Lagrange interpolation to Taylor interpolation through the confluent Hermite formulation.

On the polynomial side, a change of variables may be needed to obtain a limit. For example, with $\alpha_k(\varepsilon)=k\varepsilon$, $D_\varepsilon=\varepsilon x\partial_x$ and $\psi_z=x^{z/\varepsilon}$, Proposition~\ref{prop:affine} gives $e_{n,\varepsilon}=(x-1)^n/(\varepsilon^nn!)$. With $S_\varepsilon p(y):=p(1+\varepsilon y)$, we get $S_\varepsilon D_\varepsilon S_\varepsilon^{-1}=(1+\varepsilon y)\partial_y$ and $S_\varepsilon e_{n,\varepsilon}=y^n/n!$. By Proposition~\ref{prop:intertwiner}, $S_\varepsilon$ carries $\conv_{D_\varepsilon,e_{n,\varepsilon}}$ to the convolution of the pair $\bigl((1+\varepsilon y)\partial_y,\,y^n/n!\bigr)$. These pairs converge to the cyclic pair $(\partial_y,y^n/n!)$. The inverses of their Krylov matrices therefore converge, and the product formula in Theorem~\ref{thm:cyclic} shows that the transported products converge to the contour-normalized additive product.
\end{remark}

\section{Finite free transforms}\label{sec:transforms}

In free probability, the $R$-transform converts additive free convolution into addition, and the $S$-transform converts multiplicative free convolution into multiplication. Theorem~\ref{cor:structure} suggests where their finite analogs for $\conv_n$ should come from: convolution multiplies the Taylor jets of the symbols at each node, and the two extreme cases of Definition~\ref{def:twocases} suggest two ways to use this fact.

In the Lagrange case all the nodes are simple, so the jet of a symbol at a node $\alpha_k$ reduces to its value $\hat p(\alpha_k)$, and the convolution simply multiplies these $n+1$ values: $\widehat{p\conv_nq}(\alpha_k)=\hat p(\alpha_k)\,\hat q(\alpha_k)$. For an invertible $p$, that is, when all these values are nonzero, the ratios of the values at consecutive nodes, with the nodes ordered by the polynomial flag, are multiplicative as well; they give the $S$-transform. In the Taylor case there is a single node $\alpha$, and the jet is the whole symbol, $\hat p(\alpha+u)$ modulo $u^{n+1}$. Dividing by its constant term gives a truncated series with constant term $1$, whose finite logarithm is additive under convolution. Its negative derivative gives the $R$-transform, with the degree rescaling in \eqref{eq:dilatedR}. For arbitrary multiplicities we keep both the value and the normalized logarithmic jet at each node (Section~\ref{sec:hybrid-SR}).

\subsection{The finite \texorpdfstring{$S$}{S}-transform in the Lagrange case} \label{sec:Stransf}

Throughout this subsection, $D$ preserves the flag $\P_0\subset\P_1\subset\cdots\subset\P_n$. In the notation of \eqref{eq:triangularD}, we write $\alpha_k:=\lambda_k$ and, for $0\le k\le n$,
\begin{equation}\label{eq:triangular}
	Dx^k=\alpha_k\,x^k+\eta_k\,x^{k-1}+\text{lower order terms}, \qquad \eta_k:=[x^{k-1}](Dx^k),
\end{equation}
with $\eta_0:=0$. We assume that
\begin{equation*}\label{assumptionStransf}
	\alpha_j\neq\alpha_k,\qquad 0\le j\neq k\le n .
\end{equation*}
By item (a) after \eqref{eq:triangularD}, $D|_{\P_j}$ is then cyclic for every $j\le n$, all its nodes are simple, and $\omega_j(z)=\prod_{k=0}^{j}(z-\alpha_k)$. Besides simple nodes, the flag provides the one ingredient that the $S$-transform needs: an order of the nodes, by the degree of the corresponding eigenpolynomials. Recall also that a cyclic vector of $D|_{\P_j}$ has degree $j$, because it cannot lie in the invariant subspace $\P_{j-1}$.

We fix a cyclic vector $e_n$ of $D|_{\P_n}$, with convolution $\conv_n$, and write $\hat p_n$ for the symbol of $p\in\P_n$ with respect to $(D|_{\P_n},e_n)$. No kernel is needed in this subsection.

\subsubsection*{Definition and basic properties}
By Theorem~\ref{cor:structure}, convolution multiplies the nodal values of the symbols, $\widehat{(p\conv_nq)}_n(\alpha_k)=\hat p_n(\alpha_k)\,\hat q_n(\alpha_k)$, and by Proposition~\ref{prop:invertible}, $p$ is $\conv_n$-invertible if and only if all its nodal values are nonzero.

\begin{definition}\label{def:finiteS}
	Let $p\in\P_n$ be $\conv_n$-invertible. Its \textbf{finite $S$-transform} is
	\begin{equation}\label{eq:Sdef}
		S_p^{(n)}(j):=\frac{\hat p_n(\alpha_{j-1})}{\hat p_n(\alpha_j)},\qquad 1\le j\le n .
	\end{equation}
\end{definition}

\begin{theorem}\label{thm:finiteS}
	Let $p,q\in\P_n$ be $\conv_n$-invertible. Then:
	\begin{enumerate}[label=\textup{(\roman*)},topsep=2pt,itemsep=2pt]
		\item \textup{(Multiplicativity)}
		\begin{equation*}
			S_{p\conv_nq}^{(n)}(j)=S_p^{(n)}(j)\,S_q^{(n)}(j),\qquad 1\le j\le n .
		\end{equation*}
		\item \textup{(Completeness)} For $0\le j\le n$,
		\[
		\hat p_n(\alpha_j)=\hat p_n(\alpha_n)\prod_{i=j+1}^{n}S_p^{(n)}(i), \qquad \hat p_n(\alpha_n)=\frac{[x^n]\,p}{[x^n]\,e_n}.
		\]
		Hence $S_p^{(n)}(1),\dots,S_p^{(n)}(n)$, together with the leading coefficient of $p$, determine $p$.
	\end{enumerate}
\end{theorem}
\begin{proof}
	Nodal values multiply under convolution, which proves (i). Multiplying successive ratios makes all intermediate values cancel, which is the first identity in (ii). For the second one, notice that by \eqref{eq:triangular},
	\begin{equation}\label{eq:leadaction}
		a(D)\,x^j=a(\alpha_j)\,x^j+\text{lower order terms},\qquad a\in\C[z],\quad 0\le j\le n .
	\end{equation}
	Since $\deg e_n=n$, comparing the coefficients of $x^n$ in $p=\hat p_n(D)\,e_n$ gives $[x^n]p=\hat p_n(\alpha_n)\,[x^n]e_n$. Finally, $\hat p_n$ has degree at most $n$, so it is determined by its values at the $n+1$ nodes, and so is $p$.
\end{proof}

If the pair $(D|_{\P_n},e_n)$ comes from a kernel $\psi$ as in Theorem~\ref{thm:hadamard}, and $p=\sum_{k=0}^{n}a_k(p)\,\psi_{\alpha_k}$, then $\hat p_n(\alpha_k)=\omega_n'(\alpha_k)\,a_k(p)$ by \eqref{eq:phat1}. Hence $S_p^{(n)}(j)$ is the ratio of two consecutive eigen-coordinates, normalized so that $S_{e_n}^{(n)}\equiv1$:
\begin{equation*}
	S_p^{(n)}(j) =\frac{a_{j-1}(p)}{a_j(p)}\cdot\frac{\omega_n'(\alpha_{j-1})}{\omega_n'(\alpha_j)}, \qquad \frac{\omega_n'(\alpha_{j-1})}{\omega_n'(\alpha_j)} =-\prod_{\substack{0\le i\le n\\ i\neq j-1,\,j}}\frac{\alpha_{j-1}-\alpha_i}{\alpha_j-\alpha_i}.
\end{equation*}

\subsubsection*{Zeros along the Newton flow}
The $S$-transform was defined through the symbol of $p$. It can also be read off the zeros of polynomials: not those of $p$ itself, but those of the polynomials of lower degrees obtained from $p$ by the step-down maps of Section~\ref{sec:newnode}. For this we need the units of lower degrees and the eigenpolynomials of $D$.

By Proposition~\ref{thm:tower}\textup{(i)}, the polynomials
\[
e_j:=\Big(\frac{\omega_n}{\omega_j}\Big)(D)\,e_n,\qquad 0\le j\le n,
\]
are cyclic vectors of $D|_{\P_j}$, so that $\deg e_j=j$, and $(D-\alpha_jI)\,e_j=e_{j-1}$. We write $\conv_j$ and $\hat p_j$ for the convolution and the symbols of the pair $(D|_{\P_j},e_j)$. The step-down map $\Psi_j=(D-\alpha_jI)|_{\P_j}$ of Theorem~\ref{thm:phi} satisfies $\Psi_je_j=e_{j-1}$. For $0\le j\le n$ we set
\begin{equation*}
	\Psi_{n\to j}:=\Psi_{j+1}\circ\cdots\circ\Psi_n=\prod_{i=j+1}^{n}(D-\alpha_iI) =\Big(\frac{\omega_n}{\omega_j}\Big)(D), \qquad \Psi_{n\to n}:=I .
\end{equation*}
Then $\Psi_{n\to j}e_n=e_j$, and, by \eqref{eq:identt},
\begin{equation*}
	\Psi_{n\to j}(p\conv_nq)=(\Psi_{n\to j}p)\conv_j(\Psi_{n\to j}q),\qquad p,q\in\P_n .
\end{equation*}
We call the sequence $\Psi_{n\to j}\,p$, $j=n,n-1,\dots,0$, the \emph{Newton flow} of $p$. Finally, the eigenspace of $D|_{\P_n}$ for $\alpha_k$ is spanned by a unique monic eigenpolynomial $y_k$ of exact degree $k$: solving $(D-\alpha_kI)y_k=0$ is a triangular system whose pivots are $\alpha_i-\alpha_k\neq0$, $i<k$.

The Newton flow keeps the nodal values of the symbol and drops the nodes one at a time:

\begin{lemma}\label{lem:levelj}
	Let $p\in\P_n$ and $0\le j\le n$. Then
	\begin{equation}\label{eq:levelj}
		\Psi_{n\to j}\,p=\hat p_n(D)\,e_j , \qquad\text{that is,}\qquad \widehat{(\Psi_{n\to j}p)}_j(\alpha_k)=\hat p_n(\alpha_k),\quad 0\le k\le j .
	\end{equation}
	Moreover,
	\begin{equation}\label{eq:leadcoef}
		[x^j]\,\Psi_{n\to j}\,p=\hat p_n(\alpha_j)\,[x^j]\,e_j ,
	\end{equation}
	so that $\deg\Psi_{n\to j}p=j$ if and only if $\hat p_n(\alpha_j)\neq0$.
\end{lemma}
\begin{proof}
	Since $\Psi_{n\to j}$ is a polynomial in $D$, $\Psi_{n\to j}\,p=\hat p_n(D)\,\Psi_{n\to j}\,e_n=\hat p_n(D)\,e_j$. Thus the symbol of $\Psi_{n\to j}p$ with respect to $(D|_{\P_j},e_j)$ is $\hat p_n\bmod\omega_j$, which takes the same values as $\hat p_n$ at $\alpha_0,\dots,\alpha_j$. Since $\deg e_j=j$, comparing the coefficients of $x^j$ in $\Psi_{n\to j}\,p=\hat p_n(D)\,e_j$ gives \eqref{eq:leadcoef}, by \eqref{eq:leadaction}.
\end{proof}

For a polynomial $r$ of exact degree $j\ge1$, let $\Sigma(r)$ be the sum of its zeros, counted with multiplicity, i.e.\ $\Sigma(r)=-[x^{j-1}]r\,/\,[x^j]r$.

\begin{theorem}[Zeros along the Newton flow]\label{thm:finiteS-zeros}
	Let $p\in\P_n$ be $\conv_n$-invertible. For $1\le j\le n$, the polynomial $\Psi_{n\to j}p$ has exact degree $j$, and
	\begin{equation}\label{eq:Szeros}
		S_p^{(n)}(j)=\frac{\Sigma(\Psi_{n\to j}p)-\Sigma(y_j)}{\Sigma(e_j)-\Sigma(y_j)} ,
	\end{equation}
	where the denominator does not vanish.
\end{theorem}
\begin{proof}
	Put $r=\Psi_{n\to j}p$. It has degree $j$ by Lemma~\ref{lem:levelj}. Subtract $[x^j]r\,y_j$ before applying $D-\alpha_j I$. The difference has degree at most $j-1$ and leading coefficient in degree $j-1$ equal to $[x^j]r\,(\Sigma(y_j)-\Sigma(r))$. Triangularity now gives
	\[
	[x^{j-1}](D-\alpha_j I)r =(\alpha_j-\alpha_{j-1})[x^j]r\,(\Sigma(r)-\Sigma(y_j)).
	\]
	Apply this identity to $r$ and to $e_j$. In the latter case the left-hand side is $[x^{j-1}]e_{j-1}\ne0$, so division is legitimate. By \eqref{eq:leadcoef} the ratios of leading coefficients in degrees $j-1$ and $j$ are $\hat p_n(\alpha_{j-1})$ and $\hat p_n(\alpha_j)$, respectively. This gives \eqref{eq:Szeros}.
\end{proof}

\begin{remark}\label{rem:Smean}\
	\begin{enumerate}[label=\textup{(\roman*)},topsep=2pt,itemsep=2pt]
		\item By \eqref{eq:triangular}, $\Sigma(y_j)=-\eta_j/(\alpha_j-\alpha_{j-1})$. In particular, $\Sigma(y_j)=0$ whenever $\eta_j=0$. If, in addition, $e_j\propto(x-c)^j$ with $c\neq0$, then
		\begin{equation*}
			S_p^{(n)}(j)=\frac{1}{c}\cdot\frac{\Sigma(\Psi_{n\to j}p)}{j},
		\end{equation*}
		the normalized mean of the zeros of $\Psi_{n\to j}p$. This covers $D=x\partial_x$ with $e_j=(x-1)^j/j!$ ($y_j=x^j$, $c=1$; see Example~\ref{ex:eulercoherent}).

		\item An analog of the $S$-transform in finite free probability was introduced in \cite{AFPU}. The two transforms differ by a reciprocal and by the reflection $k=n+1-j$ of the index. The reflection comes from indexing: in \cite{AFPU}, $k$ is the order of the elementary symmetric function, i.e.\ the codegree, while here $j$ labels the node $\alpha_j=j$, i.e.\ the degree of the eigenpolynomial $x^j$. The reciprocal comes from dividing the lower nodal value by the upper one in \eqref{eq:Sdef}, whereas \cite{AFPU} divides the lower-order symmetric function by the higher-order one. More precisely, following \cite{AFPU}, write
		\begin{equation}\label{eq:AFPUcoef}
			p(x)=\sum_{k=0}^{n}(-1)^k\binom nk\,\widetilde{\mathrm e}_k(p)\,x^{n-k}, \qquad S_p^{\mathrm{AFPU}}(k):=\frac{\widetilde{\mathrm e}_{k-1}(p)}{\widetilde{\mathrm e}_k(p)},\quad 1\le k\le n .
		\end{equation}
		For $D=x\partial_x$ and $\psi_z(x)=x^z$, one has $\alpha_k=k$, $\eta_k=0$, $y_k=x^k$, $\omega_n'(k)=(-1)^{n-k}k!\,(n-k)!$ and $e_n=(x-1)^n/n!$. By \eqref{eq:AFPUcoef}, the eigen-coordinates of $p$ are its coefficients, $a_m(p)=[x^m]p=(-1)^{n-m}\binom nm\,\widetilde{\mathrm e}_{n-m}(p)$, so by \eqref{eq:phat1}
		\begin{equation*}
			\hat p_n(m)=\omega_n'(m)\,a_m(p)=n!\;\widetilde{\mathrm e}_{n-m}(p),\qquad 0\le m\le n .
		\end{equation*}
		Then \eqref{eq:Sdef} gives
		\begin{equation*}
			S_p^{(n)}(j)=\frac{\widetilde{\mathrm e}_{n-j+1}(p)}{\widetilde{\mathrm e}_{n-j}(p)} =\frac{1}{S_p^{\mathrm{AFPU}}(n+1-j)},\qquad 1\le j\le n .
		\end{equation*}
	\end{enumerate}
\end{remark}

\subsection{The finite \texorpdfstring{$R$}{R}-transform in the Taylor case} \label{sec:finiteR}

Suppose now that there is just one node. Its Taylor jet contains all the information about the symbol. To obtain additive coordinates, divide by its value at the node and take the finite logarithm.

Throughout, $(D,e_n)$ is a cyclic pair with nodal polynomial $\omega(z)=(z-\alpha)^{n+1}$; no kernel is needed. We put
\[
\Psi:=D-\alpha I,\qquad e_j:=\Psi^{\,n-j}e_n\quad(0\le j\le n),
\]
so that $\Psi e_j=e_{j-1}$ and $\Psi e_0=0$. The vectors $e_0,\dots,e_n$ form the Jordan chain generated by the cyclic vector, and they are a basis of $\P_n$. When $D$ preserves the flag, $\Psi$ is the step-down map $\Psi_n=D-\lambda_nI$ and the $e_j$ are the lower units of Proposition~\ref{thm:tower}(i). It matters that the chain is generated by the \emph{unit} $e_n$: a chain topped by another cyclic vector gives the symbols of a twisted product (Proposition~\ref{prop:twisting}).

Every $p\in\P_n$ can be written uniquely as $p=\sum_{\ell=0}^na_\ell e_\ell$, that is, $p=\bigl(\sum_\ell a_\ell\Psi^{n-\ell}\bigr)e_n$. Hence the symbol of $p$ (Definition~\ref{def:symbol} and \eqref{hatpconfluent}) is
\begin{equation}\label{eq:jordan-local-symbol}
	\hat p(\alpha+u)=a_n+a_{n-1}u+\cdots+a_0u^n,\qquad u=z-\alpha .
\end{equation}
By Proposition~\ref{prop:invertible}, $p$ is $\conv_n$-invertible if and only if $\hat p(\alpha)=a_n\neq0$. For such $p$ we define the \textbf{normalized symbol}
\begin{equation*}\label{eq:normalized-confluent-symbol}
	F_p(u):=\frac{\hat p(\alpha+u)}{\hat p(\alpha)}=1+f_1u+\cdots+f_nu^n, \qquad f_j=f_j(p):=\frac{a_{n-j}}{a_n}.
\end{equation*}
The coefficients of $F_p$ are the Jordan coordinates of $p$, normalized by $a_n$ and read in reverse order. Since $F_p-1\in u\,\C[u]$, we have $(F_p-1)^{n+1}\equiv0\bmod u^{n+1}$, and
\begin{equation}\label{eq:finite-cumulant-series}
	\mathcal C_p(u):=\log F_p(u):=\sum_{s=1}^{n}\frac{(-1)^{s+1}}{s}\bigl(F_p(u)-1\bigr)^s \bmod u^{n+1} =\sum_{m=1}^{n}c_m(p)\,u^m
\end{equation}
is a polynomial. No branch of the logarithm is involved. We call $c_1(p),\dots,c_n(p)$ the \textbf{logarithmic cumulant coordinates} of $p$. Expanding \eqref{eq:finite-cumulant-series},
\begin{equation*}\label{eq:general-logarithmic-cumulant}
	c_m(p)=\sum_{s=1}^{m}\frac{(-1)^{s+1}}{s}\sum_{\substack{j_1+\cdots+j_s=m\\ j_\nu\ge1}} f_{j_1}\cdots f_{j_s},\qquad 1\le m\le n ,
\end{equation*}
so that $c_m$ is a universal polynomial in $f_1,\dots,f_m$ with leading term $f_m$. The first few are
\begin{align}
	c_1&=f_1, \label{eq:c1}\\
	c_2&=f_2-\tfrac12f_1^2, \label{eq:c2}\\
	c_3&=f_3-f_1f_2+\tfrac13f_1^3. \label{eq:c3}
\end{align}

These expressions of $c_m$ in terms of $f_1,\dots,f_m$ are universal: they are the same for every cyclic pair of the Taylor case. What depends on the pair is their input, since the coordinates $f_j(p)$ of a given $p$ change with the operator $D$, even when the product does not (Remark~\ref{rem:generator-dependence}).

\begin{theorem}[Finite cumulant and $R$-transforms in the Taylor case] \label{thm:finiteR-confluent}
	Let $p,q\in\P_n$ be $\conv_n$-invertible. Then
	\begin{align}
		F_{p\conv_nq}&=F_pF_q\bmod u^{n+1}, \label{eq:F-multiplicative}\\
		\mathcal C_{p\conv_nq}&=\mathcal C_p+\mathcal C_q, \label{eq:C-additive}
	\end{align}
	and the \textbf{raw $R$-transform}
	\begin{equation}\label{eq:finiteR-general}
		\mathcal R_p(u):=-\mathcal C_p'(u)=-\frac{F_p'(u)}{F_p(u)}\bmod u^n
	\end{equation}
	satisfies
	\begin{equation}\label{eq:R-additive}
		\mathcal R_{p\conv_nq}=\mathcal R_p+\mathcal R_q .
	\end{equation}
	Moreover, $\mathcal R_{e_n}=0$ and $\mathcal R_{cp}=\mathcal R_p$ for $c\neq0$, and the pair
	\begin{equation}\label{eq:R-complete-pair}
		\bigl(\hat p(\alpha),\mathcal R_p\bigr)
	\end{equation}
	determines $p$. Finally, if $u_n$ is another cyclic vector of $D$, and $\mathcal R^{D,u_n}$ denotes the raw $R$-transform built from the pair $(D,u_n)$, then
	\begin{equation}\label{eq:twistR}
		\mathcal R^{D,u_n}_p=\mathcal R_p-\mathcal R_{u_n},\qquad c^{D,u_n}_m(p)=c_m(p)-c_m(u_n).
	\end{equation}
\end{theorem}
\begin{proof}
	By \eqref{eq:symbolproduct}, $\widehat{p\conv_nq}(\alpha+u)\equiv\hat p(\alpha+u)\,\hat q(\alpha+u)\bmod u^{n+1}$. Evaluating at $u=0$ and dividing gives \eqref{eq:F-multiplicative}. Let $\mathfrak a:=u\,\C[u]/(u^{n+1})$. In characteristic $0$, the truncated series $\exp$ and $\log$ are mutually inverse bijections between $\mathfrak a$ and $1+\mathfrak a$, and $\exp(a+b)=\exp a\,\exp b$ holds in the commutative algebra $\C[u]/(u^{n+1})$; so $\log\colon(1+\mathfrak a,\cdot)\to(\mathfrak a,+)$ is a group isomorphism. This gives \eqref{eq:C-additive}, and differentiating gives \eqref{eq:R-additive}; note that $\mathcal C_p'\bmod u^n$ depends only on $\mathcal C_p\bmod u^{n+1}$. Since $\hat e_n\equiv1$, $\mathcal R_{e_n}=0$, and $F_{cp}=F_p$.

	Conversely, $\mathcal C_p(u)=-\int_0^u\mathcal R_p(v)\,dv$, the integral being understood coefficientwise, and hence $F_p=\exp\mathcal C_p\bmod u^{n+1}$ and $\hat p(\alpha+u)=\hat p(\alpha)F_p(u)$. Thus \eqref{eq:R-complete-pair} reconstructs the symbol $\hat p$ modulo $(z-\alpha)^{n+1}$, and therefore $p$.

	For \eqref{eq:twistR}, by Proposition~\ref{prop:twisting} the symbol of $p$ with respect to $(D,u_n)$ is $\hat p/\hat u_n\bmod\omega$, so $F^{D,u_n}_p=F_p/F_{u_n}$.
\end{proof}

\begin{remark}[Moment and cumulant coordinates]\label{rem:cumulant-coordinates}
	The normalized Jordan coordinates are not, in general, additive:
	\[
	f_1(p\conv_nq)=f_1(p)+f_1(q),\qquad f_2(p\conv_nq)=f_2(p)+f_2(q)+f_1(p)f_1(q),
	\]
	whereas, by \eqref{eq:C-additive},
	\begin{equation}\label{eq:cm-additivity}
		c_m(p\conv_nq)=c_m(p)+c_m(q),\qquad 1\le m\le n .
	\end{equation}
Already in degree two, the term $-f_1^2/2$ in $c_2=f_2-f_1^2/2$ cancels the cross term in the product. More generally, $F_p=\exp \mathcal C_p$ gives an invertible triangular change of coordinates. For example, $f_2=c_2+c_1^2/2$ and $f_3=c_3+c_1c_2+c_1^3/6$ whenever these coefficients occur.
\end{remark}

\begin{remark}[Dependence on the generator]\label{rem:generator-dependence}
	The cumulant coordinates $c_m(p)$ depend on the operator $D$, and not only on the product $\conv_n$. What depends on the product alone is the polynomial
	\[
	\mathscr L_p:=\sum_{m=1}^nc_m(p)\,e_{n-m},
	\]
	whose symbol is $\mathcal C_p$. Indeed, since $\hat e_{n-m}=(z-\alpha)^m$, we have $e_{n-m}=e_{n-1}^{\conv_nm}$, so that $\mathscr L_p$ is the logarithm of $p/\hat p(\alpha)$ computed with $\conv_n$-powers. The $c_m(p)$ are its coordinates in the Jordan chain $e_{n-1},\dots,e_0$, and this chain changes with $D$. More precisely, let $D'=\hat h(D)$ be another operator inducing the same product with the cyclic vector $e_n$, so that $\hat h'(\alpha)\neq 1$ (Corollary~\ref{cor:changegen}), with node $\alpha'=\hat h(\alpha)$. Since $p=\hat p^{D'}(D')e_n=\hat p^{D'}(\hat h(D))e_n$, we have $\hat p^{D}=\hat p^{D'}\circ\hat h\bmod(z-\alpha)^{n+1}$, hence
	\[
	\mathcal C^{D}_p(u)=\mathcal C^{D'}_p\bigl(\hat h(\alpha+u)-\hat h(\alpha)\bigr)\bmod u^{n+1},
	\]
	and $c^{D}_m=\hat h'(\alpha)^m\,c^{D'}_m+(\text{polynomial in }c^{D'}_1,\dots,c^{D'}_{m-1})$. For example, on $\P_n$ we have $\Delta^+=\hat h(\partial_x)$ with $\hat h(z)=\sum_{k=1}^{n}z^k/k!$, the Hermite interpolant of $\ee^z-1$ at $0$, and $\hat h'(0)=1$. By Corollary~\ref{cor:changegen}, $\conv_{\Delta^+,x^n}=\conv_{\partial_x,x^n}=\adds_n$, and $\mathcal C^{\partial_x}_p(z)=\mathcal C^{\Delta^+}_p(\ee^z-1)\bmod z^{n+1}$; in particular, $c^{\partial_x}_1=c^{\Delta^+}_1$ and $c^{\partial_x}_2=c^{\Delta^+}_2+\frac12c^{\Delta^+}_1$.
\end{remark}

\medskip

The preceding construction used only the cyclic pair. To interpret its Jordan coordinates in terms of the ordinary degrees and zeros of the polynomials, we now impose a condition on $D$.

We now assume, in addition, that $D$ preserves the flag $\P_0\subset\cdots\subset\P_n$, so that, in the notation of \eqref{eq:triangular},
\[
Dx^k=\alpha\,x^k+\eta_k\,x^{k-1}+(\text{terms of degree}\le k-2),
\]
that is,
\[
\Psi x^k=\left(D-\alpha I\right)x^k=\eta_k\,x^{k-1}+(\text{terms of degree}\le k-2).
\]
\begin{lemma}\label{lem:confcyclic}
	Let $D$ preserve the flag and have the single eigenvalue $\alpha$ on $\P_n$, and let $\Psi=D-\alpha I$, as above. The following are equivalent:
	\begin{enumerate}[label=\textup{(\alph*)},topsep=2pt,itemsep=1pt]
		\item $D|_{\P_n}$ is cyclic;
		\item $\eta_k\neq0$ for $1\le k\le n$;
		\item $\Psi$ lowers degrees by exactly one on $\P_n$.
	\end{enumerate}
	In that case, for every cyclic vector $e_n$ the polynomials $e_j=\Psi^{\,n-j}e_n$ of its Jordan chain satisfy $\deg e_j=j$, and, for $n\ge1$, $[x^{n-1}]e_{n-1}=\eta_n[x^n]e_n$. Moreover, $\Psi$ then has basic sequences $b_0,\dots,b_n$ in the sense of Definition~\ref{def:umbral}, with all indices restricted to $0\le k\le n$, and any two of them are related by \eqref{eq:basicseqall}. Exactly one is \emph{normalized} by $b_k(0)=0$ for $1\le k\le n$. For every basic sequence, the umbral map $U\colon x^k\mapsto b_k$ satisfies $\Psi U=U\partial_x$ on $\P_n$, and it is the intertwining map from $(\partial_x,x^n)$ to $(\Psi,b_n)$.
\end{lemma}
\begin{proof}
The operator $\Psi$ lowers degree by at least one and $\Psi^n x^n=\eta_n\cdots\eta_1$. Thus it has nilpotency index $n+1$ exactly when all $\eta_k$ are nonzero, which is also exactly when it lowers every positive degree by one. This proves the equivalences by Lemma~\ref{lem:cycliccriteria}. A cyclic vector must have degree $n$, since $\P_{n-1}$ is invariant (the case $n=0$ is immediate). Successive applications of $\Psi$ give $\deg e_j=j$ and the stated leading coefficient.

Finally $\Psi:\P_k\to\P_{k-1}$ is onto, with constants as kernel. Thus each equation $\Psi b_k=k b_{k-1}$ determines $b_k$ up to an additive constant, fixed by $b_k(0)=0$ in the normalized case. The description \eqref{eq:basicseqall} and the identity $\Psi U=U\partial_x$ follow as in Lemma~\ref{lem:umbraltransport}, using only indices up to $n$. Since $Ux^n=b_n$, this map also intertwines the indicated pairs.
\end{proof}

In other words, $D=U(\alpha I+\partial_x)U^{-1}$ on $\P_n$: every cyclic operator with a single node that preserves the flag is conjugate to $\alpha I+\partial_x$ by the umbral map $U$ of any of its basic sequences. Consequently, for every cyclic vector $e_n$ of $D$, the map $U$ intertwines the pairs $(\partial_x,U^{-1}e_n)$ and $(\Psi,e_n)$, and by Proposition~\ref{prop:intertwiner} and \eqref{eq:affineinvariance} it carries $\conv_{\partial_x,U^{-1}e_n}$, which is a twist of $\adds_n$ (Proposition~\ref{prop:twisting}), to $\conv_{D,e_n}$. The twist disappears if we adapt the map to the cyclic vector, replacing the basic sequence by the Jordan chain of $e_n$.

\begin{corollary}\label{cor:flagTaylor}
	Under the hypotheses of Lemma~\ref{lem:confcyclic}, let $e_n$ be cyclic for $D|_{\P_n}$ and let $U_e\in\operatorname{GL}(\P_n)$ be defined by
		\begin{equation*}\label{eq:adapted-intertwiner}
			U_e\!\left(\frac{x^j}{j!}\right)=e_j=\Psi^{n-j}e_n,\qquad 0\le j\le n.
		\end{equation*}
		Then $\Psi U_e=U_e\partial_x$, and
		\[
		U_e\bigl(p\conv_{\partial_x,x^n/n!}q\bigr)=U_ep\conv_{D,e_n}U_eq,\qquad p,q\in\P_n,
		\]
		with $\widehat{U_ep}=\hat p(z-\alpha)$. Thus every flag-preserving convolution of the Taylor case is the transport of the contour-normalized additive convolution by an intertwining map.
\end{corollary}
\begin{proof}
	Since $\Psi e_j=e_{j-1}$ and $\partial_x(x^j/j!)=x^{j-1}/(j-1)!$, we get $\Psi U_e=U_e\partial_x$, and $U_e(x^n/n!)=e_n$. By Proposition~\ref{prop:intertwiner}, $U_e$ conjugates $\conv_{\partial_x,x^n/n!}$ to $\conv_{\Psi,e_n}$ and preserves symbols; and $\conv_{\Psi,e_n}=\conv_{D,e_n}$ by \eqref{eq:affineinvariance}, the symbols being related by $z\mapsto z-\alpha$.
\end{proof}

In the language of Section~\ref{sec:umbral}, $U_e$ is an umbral map. Indeed, $e_0$ is a nonzero constant, the polynomials $b_j:=j!\,e_j/e_0$, $0\le j\le n$, form a basic sequence for $\Psi$, and $U_e=e_0\,U$, where $U\colon x^j\mapsto b_j$ is its umbral map. Conversely, the umbral map of a basic sequence $(b_k)$ is $U_e$ for $e_n=b_n/n!$ (Remark~\ref{rem:umbralnormalization}). Thus Corollary~\ref{cor:flagTaylor} is Lemma~\ref{lem:umbraltransport} for $Q=\Psi$, with the unit $x^n/n!$ in place of $x^n$ and the node $\alpha$ in place of $0$.

\begin{remark}[Taylor coordinates]\label{rem:Qtaylor}
	The Jordan chain $e_\ell$ is the jet basis $\pi_\ell$ of Theorem~\ref{thm:confhadamard} (see \eqref{eq:jetsfromunit}), and \eqref{eq:jordan-local-symbol} is \eqref{hatpconfluent}. The flag adds an explicit formula for the coordinates. Let $(b_k)$ be the normalized basic sequence of $\Psi$ (Lemma~\ref{lem:confcyclic}), and take the cyclic vector $b_n/n!$. Its chain is $b_\ell/\ell!$, because $\Psi(b_\ell/\ell!)=b_{\ell-1}/(\ell-1)!$, and $b_m(0)=\delta_{m0}$. Applying $\Psi^\ell$ to $p=\sum_ka_kb_k/k!$ and evaluating at $0$ gives the finite Taylor formula
	\begin{equation}\label{eq:Qtaylor}
		p=\sum_{\ell=0}^{n}(\Psi^\ell p)(0)\,\frac{b_\ell}{\ell!}, \qquad\text{hence}\qquad \hat p(\alpha+u)=\sum_{\ell=0}^{n}(\Psi^\ell p)(0)\,u^{n-\ell},
	\end{equation}
	where the symbol is taken with respect to $(D,b_n/n!)$, and \eqref{eq:cauchy} becomes $\bigl(\Psi^\ell(p\conv_nq)\bigr)(0)=\sum_{i+j=n+\ell}(\Psi^ip)(0)(\Psi^jq)(0)$. For $\Psi=\partial_x$, $\Delta^+$, the $\mfq$-derivative $\mathfrak d_\mfq$ of Example~\ref{example:qadd} and the rectangular derivative $L_\beta$ of Example~\ref{example:rectangular}, the numbers $(\Psi^\ell p)(0)$ are $\ell!\,[x^\ell]p$, the forward differences $(\Delta^+)^\ell p(0)$, $\qraising{\mfq}{\mfq}{\ell}\,[x^\ell]p$ and $\ell!\,(\beta+1)_\ell\,[x^\ell]p$, respectively.

	This is the single-node counterpart of \eqref{eq:leadcoef}. In both cases a coordinate of $p$ is read off the Newton flow by one fixed linear functional. In the Lagrange case it is the \emph{leading} coefficient: $[x^j]\Psi_{n\to j}p=\hat p(\alpha_j)\,[x^j]e_j$. In the Taylor case it is the \emph{constant} term, $(\Psi^\ell p)(0)=a_\ell$; the leading coefficient of $\Psi^{n-j}p$ only sees $a_n$.
\end{remark}

For $n\ge 1$, the first coordinate is read off the zeros. For $p$ of degree $n$, write $\Sigma(p)$ for the sum of its zeros. By Lemma~\ref{lem:confcyclic}, $p=a_ne_n+a_{n-1}e_{n-1}+(\text{degree}\le n-2)$ with $\deg e_{n-1}=n-1$. Comparing the coefficients of $x^n$ and $x^{n-1}$ and using $[x^{n-1}]e_{n-1}=\eta_n[x^n]e_n$ gives $f_1(p)=a_{n-1}/a_n=\bigl(\Sigma(e_n)-\Sigma(p)\bigr)/\eta_n$, that is,
\begin{equation}\label{eq:firstR-zero-sum-boxed}
	\mathcal R_p(0)=-c_1(p)=\frac{\Sigma(p)-\Sigma(e_n)}{\eta_n}.
\end{equation}
The first coefficient of the $R$-transform thus measures how far the zeros of $p$ are displaced, in total, from those of the unit. This is the single-node counterpart of \eqref{eq:Szeros}. Note also that, in the flag-preserving case, $p$ is invertible if and only if $\deg p=n$, since $a_n=[x^n]p/[x^n]e_n$.

\medskip
For $n\ge1$, define the degree-dilated coordinates by
\begin{equation}\label{eq:dilatedR}
	R^{D,e_n}_p(u):=-\frac1n\frac{d}{du}\,\mathcal C_p(nu)=\mathcal R_p(nu)\bmod u^n =\sum_{m=1}^n\kappa^{D,e_n}_m(p)\,u^{m-1},
\end{equation}
so that
\begin{equation}\label{eq:dilated-cumulants}
	\kappa^{D,e_n}_m(p)=-m\,n^{m-1}c_m(p).
\end{equation}
The logarithm itself is intrinsic to the convolution, and writing it in the local variable $u$ introduces the dependence on the generator (Remark~\ref{rem:generator-dependence}). The factor $n^{m-1}$ enters only in the subsequent dilation. The next theorem gives its effect under passage to a lower degree. For the pair $(\partial_x,x^n/n!)$ we abbreviate the dilated coordinates to $R_p^{(n)}$ and $\kappa_m^{(n)}(p)$.

\begin{theorem}\label{thm:finiteR-flag}
	Let $D$ preserve the flag, with the single node $\alpha$, and assume that $D|_{\P_n}$ is cyclic. Let $e_n$ be a cyclic vector, with Jordan chain $e_j=\Psi^{n-j}e_n$, and let $p\in\P_n$ have degree $n$.
	\begin{enumerate}[label=\textup{(\roman*)},leftmargin=2.4em]
		\item \textup{(The Newton flow preserves the raw coordinates.)} For $1\le j\le n$, the polynomial $e_j$ is a cyclic vector of $D|_{\P_j}$, the polynomial $\Psi^{n-j}p$ has degree $j$, and
		\begin{equation}\label{eq:levelinvariance}
			c^{D,e_j}_m\bigl(\Psi^{n-j}p\bigr)=c^{D,e_n}_m(p),\qquad 1\le m\le j.
		\end{equation}
		Consequently,
		\begin{equation}\label{eq:Rcompress}
			\kappa^{D,e_j}_m\bigl(\Psi^{n-j}p\bigr)=\Bigl(\frac jn\Bigr)^{m-1}\kappa^{D,e_n}_m(p), \qquad 1\le m\le j,
		\end{equation}
		where the left-hand side is computed in $\P_j$, with dilation $j$.

		\item \textup{(Transport to the additive model.)} With $U_e$ as in Corollary~\ref{cor:flagTaylor},
		\begin{equation}\label{eq:Rtransport-adapted}
			R^{D,e_n}_p=R^{(n)}_{U_e^{-1}p},\qquad \kappa^{D,e_n}_m(p)=\kappa^{(n)}_m\bigl(U_e^{-1}p\bigr).
		\end{equation}
		More generally, if $U$ is any invertible linear map of $\P_n$ with $\Psi U=U\partial_x$, then
		\begin{equation}\label{eq:Rtransport-general}
			R^{D,e_n}_p=R^{(n)}_{U^{-1}p}-R^{(n)}_{U^{-1}e_n}, \qquad \kappa^{D,e_n}_m(p)=\kappa^{(n)}_m\bigl(U^{-1}p\bigr)-\kappa^{(n)}_m\bigl(U^{-1}e_n\bigr).
		\end{equation}
	\end{enumerate}
\end{theorem}
\begin{proof}
	(i) By Proposition~\ref{thm:tower}(i), $e_j$ is cyclic for $D|_{\P_j}$, and since $\Psi^{n-j}p=\hat p(D)\,\Psi^{n-j}e_n=\hat p(D)e_j$, the symbol of $\Psi^{n-j}p$ with respect to $(D|_{\P_j},e_j)$ is $\hat p\bmod(z-\alpha)^{j+1}$. So $F$ and $\mathcal C$ at level $j$ are the truncations of those at level $n$, which is \eqref{eq:levelinvariance}; then \eqref{eq:Rcompress} follows from \eqref{eq:dilated-cumulants}. The degree statement is Lemma~\ref{lem:confcyclic}.

	(ii) By Corollary~\ref{cor:flagTaylor}, the normalized symbols of $p$ with respect to $(D,e_n)$ and of $U_e^{-1}p$ with respect to $(\partial_x,x^n/n!)$ coincide, which is \eqref{eq:Rtransport-adapted}. For general $U$, the map $U^{-1}U_e$ commutes with $\partial_x$, so $U^{-1}=c(\partial_x)U_e^{-1}$ for a polynomial $c$ with $c(0)\neq0$. Hence the additive symbols of $U^{-1}p$ and $U^{-1}e_n$ are $c\,\hat p(z+\alpha)$ and $c$, and \eqref{eq:F-multiplicative}--\eqref{eq:C-additive} give $\mathcal C^{D,e_n}_p=\mathcal C^{(n)}_{U^{-1}p}-\mathcal C^{(n)}_{U^{-1}e_n}$. Differentiating and dilating gives \eqref{eq:Rtransport-general}.
\end{proof}

\begin{remark}[Relation with the finite free $R$-transform]\label{rem:marcus}
	For the additive pair $(\partial_x,x^n/n!)$ we have $e_j=x^j/j!$, $\eta_n=n$ and $\Sigma(e_n)=0$, so \eqref{eq:firstR-zero-sum-boxed} gives $\mathcal R_p(0)=\frac1n\Sigma(p)$, the mean of the zeros. For monic $p(x)=\sum_{k=0}^n(-1)^k\binom nk\widetilde{\mathrm e}_k(p)\,x^{n-k}$, comparing coefficients in $p=\hat p(\partial_x)\frac{x^n}{n!}$ gives
	\[
	\hat p(z)=n!\sum_{k=0}^n(-1)^k\widetilde{\mathrm e}_k(p)\frac{z^k}{k!}, \qquad F_p(z)=\sum_{k=0}^n(-1)^k\widetilde{\mathrm e}_k(p)\frac{z^k}{k!}.
	\]
Formula~\eqref{eq:dilated-cumulants} fixes our sign and degree normalization for comparison with the transforms in \cite{Ma21,AF} and the cumulants in \cite{AP}.

For any large-degree sequence for which $\kappa_m^{(n)}(p_n)$ stays bounded, \eqref{eq:dilated-cumulants} gives $c_m(p_n)=\mathcal O(n^{1-m})$ for each fixed $m\ge2$. A convergence theorem for the finite free cumulants requires separate hypotheses.
\end{remark}

Corollary~\ref{cor:flagTaylor} identifies each flag-preserving Taylor convolution with the additive model. For the unit $b_n/n!$ associated with the normalized basic sequence, the identifying map is $Ux^k=b_k$. It is a coefficient multiplier precisely when $\Psi x^k=\eta_kx^{k-1}$, in which case $Ux^k=k!x^k/(\eta_1\cdots\eta_k)$. Differentiation, its $\mfq$-analog, and the rectangular derivative have this form. The forward difference takes monomials to a different basic sequence, the falling factorials. Section~\ref{sec:confluent cases} examines how this change affects zeros.

\subsection{A hybrid finite \texorpdfstring{$S/R$}{S/R}-transform} \label{sec:hybrid-SR}

The Lagrange and Taylor constructions admit a common description, which also covers the case when simple and multiple nodes occur in the same symbol. Let
\[
\omega(z)=\prod_{k=0}^{r}(z-\alpha_k)^{m_k},\qquad \sum_{k=0}^{r}m_k=n+1,
\]
with distinct nodes $\alpha_0,\dots,\alpha_r$. By Theorem~\ref{cor:structure}, the jet map identifies $(\P_n,\conv_n)$ with $\bigoplus_{k}\mathcal J_{m_k}$, where $\mathcal J_{m_k}\cong\C[u]/(u^{m_k})$ and $u=z-\alpha_k$ on the $k$-th summand.

Let $p$ be $\conv_n$-invertible, so that $\hat p(\alpha_k)\neq0$ for every $k$. At each node we consider the local jet, its scalar part, and its normalized logarithm:
\begin{equation*}\label{eq:local-log-jet-SR}
	\hat p_{[k]}(u):=\hat p(\alpha_k+u)\bmod u^{m_k},\qquad \hat p(\alpha_k)=\hat p_{[k]}(0),\qquad \mathcal C_{p,k}(u):=\log\frac{\hat p_{[k]}(u)}{\hat p(\alpha_k)}\bmod u^{m_k}.
\end{equation*}
Here the logarithm is the finite sum $\log(1+N)=\sum_{s=1}^{m_k-1}(-1)^{s+1}N^s/s$, where $N:=\hat p_{[k]}(u)/\hat p(\alpha_k)-1$ is a multiple of $u$, so that $N^{m_k}=0$ modulo $u^{m_k}$. Two extreme situations are worth singling out. If $\alpha_k$ is a \emph{simple} node, that is, $m_k=1$, the jet reduces to the value $\hat p(\alpha_k)$ and $\mathcal C_{p,k}=0$: such a node contributes only its nodal value. If $\alpha_0$ is the \emph{only} node, that is, $r=0$ and $m_0=n+1$, then $\mathcal C_{p,0}$ is exactly the series $\mathcal C_p$ of Section~\ref{sec:finiteR}.

\begin{theorem}[Hybrid multiplicative/additive data]\label{thm:hybrid-SR}
	For $\conv_n$-invertible $p,q\in\P_n$ and every $0\le k\le r$,
	\begin{align}
		\widehat{p\conv_nq}(\alpha_k)&=\hat p(\alpha_k)\,\hat q(\alpha_k), \label{eq:hybrid-scalars}\\
		\mathcal C_{p\conv_nq,k}&=\mathcal C_{p,k}+\mathcal C_{q,k}\bmod u^{m_k}. \label{eq:hybrid-logs}
	\end{align}
	Moreover, the data
	\begin{equation}\label{eq:hybrid-complete-data}
		\bigl\{\hat p(\alpha_k),\ \mathcal C_{p,k}:\ 0\le k\le r\bigr\}
	\end{equation}
	determine the symbol $\hat p$, and hence $p$.
\end{theorem}
\begin{proof}
At $\alpha_k$ write the invertible jet as $\hat p(\alpha_k)\exp(\mathcal C_{p,k})$. Multiplying two such factorizations proves \eqref{eq:hybrid-scalars} and \eqref{eq:hybrid-logs}. Conversely, the same factorization recovers the full Taylor jet at every node. Lemma~\ref{lem:CRT} recovers the unique representative $\hat p$ of degree at most $n$ from those jets.
\end{proof}

The theorem reflects the splitting of the unit group of each local factor. Writing $A^\times$ for the group of invertible elements of an algebra $A$, we can express the splitting at the node $\alpha_k$ as
\begin{equation*}\label{eq:unit-group-splitting}
	\bigl(\C[u]/(u^{m_k})\bigr)^\times\simeq\C^\times\times\bigl(1+u\C[u]/(u^{m_k})\bigr),
\end{equation*}
into a multiplicative scalar part and a unipotent part, which the finite logarithm identifies with the additive group $u\C[u]/(u^{m_k})$. The nodal values $\hat p(\alpha_k)$ are the multiplicative, or semisimple, data; the normalized jets $\mathcal C_{p,k}$ are the additive, or nilpotent, data. The two extreme cases are:
\begin{itemize}[leftmargin=2em,topsep=2pt,itemsep=2pt]
	\item the Lagrange case: only nodal values. The finite $S$-transform of Theorem~\ref{thm:finiteS} normalizes these values by ratios of consecutive nodes, which removes the overall scalar and makes $S_{e_n}\equiv1$;
	\item the Taylor case: a single normalized jet. The finite $R$-transform is its logarithmic derivative, with the degree dilation \eqref{eq:dilatedR}.
\end{itemize}
For mixed multiplicities one obtains a hybrid finite $S/R$-transform: nodal values at every node, and a normalized logarithmic jet of length $m_k-1$ at every node of multiplicity $m_k\ge2$. In both extreme cases the normalization removes the scalar part, by a ratio of consecutive nodal values in the first and by division by $\hat p(\alpha)$ in the second; in both, one scalar must be added to the normalized transform to reconstruct the element (Theorems~\ref{thm:finiteS}(ii) and~\ref{thm:finiteR-confluent}).

\begin{remark}[Number of logarithmic invariants]\label{rem:count}
	At the node $\alpha_k$, the normalized logarithmic jet $\mathcal C_{p,k}$ has $m_k-1$ coefficients. Hence the additive part of the hybrid data consists of
	\[
	\sum_{k=0}^{r}(m_k-1)=(n+1)-(r+1)=n-r=\dim\Nil(\P_n,\conv_n)
	\]
	numbers (Remark~\ref{rem:local}). In the Taylor case these are the $n$ cumulant coordinates of Section~\ref{sec:finiteR}; in the Lagrange case the additive part disappears, and only the multiplicative nodal data remain.
\end{remark}

The Newton flow acts on the hybrid data by truncation. Suppose that $D$ preserves the flag, that $D|_{\P_j}$ is cyclic for every $j\le n$, and let $\lambda_0,\lambda_1,\dots$ be the eigenvalue list of \eqref{eq:nested}, so that $\omega_j(z)=\prod_{i\le j}(z-\lambda_i)$. For a node $\alpha_k$ of $\omega_n$, let $m_k^{(j)}$ be the number of indices $i\le j$ with $\lambda_i=\alpha_k$.

\begin{proposition}[The Newton flow on hybrid data]\label{prop:hybridflow}
	Under these assumptions, let $e_j:=\frac{\omega_n}{\omega_j}(D)\,e_n$ and $\Psi_{n\to j}:=\frac{\omega_n}{\omega_j}(D)$, as in Proposition~\ref{thm:tower}\textup{(i)}. If $p$ is $\conv_n$-invertible, then $\Psi_{n\to j}p$ is invertible for the pair $(D|_{\P_j},e_j)$, and its hybrid data are
	\begin{equation*}\label{eq:hybridflow}
		\hat p(\alpha_k)\quad\text{and}\quad \mathcal C_{p,k}\bmod u^{m^{(j)}_k}, \qquad\text{for the nodes with }m^{(j)}_k\ge1 .
	\end{equation*}
	The nodes with $m^{(j)}_k=0$ are simply dropped.
\end{proposition}
\begin{proof}
	$\Psi_{n\to j}p=\hat p(D)\,\frac{\omega_n}{\omega_j}(D)e_n=\hat p(D)e_j$, so the symbol of $\Psi_{n\to j}p$ with respect to $(D|_{\P_j},e_j)$ is $\hat p\bmod\omega_j$. Its local jets are the truncations of those of $\hat p$ to the multiplicities of $\omega_j$.
\end{proof}

Proposition~\ref{prop:hybridflow} contains both extreme cases: in the Lagrange case it is \eqref{eq:levelj} (nodal values survive, nodes are dropped one at a time), and in the Taylor case it is \eqref{eq:levelinvariance} (the raw coordinates survive, the jet is truncated).

\begin{example}[A double node and a simple node]\label{ex:mixednodes}
	On $\P_2$, take $D=x^2\partial_x^2+\partial_x$ and $e_2=x^2$. In the monomial basis $D$ is triangular, with diagonal entries $\lambda_0=\lambda_1=0$ and $\lambda_2=2$, and
	\[
	e_1:=(D-2I)\,e_2=2x,\qquad e_0:=De_1=2 .
	\]
	These polynomials have degrees $2,1,0$, so $e_2$ is cyclic, $\omega(z)=z^2(z-2)$, and $e_1$, $e_0$ are the lower units of Proposition~\ref{thm:tower}\textup{(i)}. For $p=ax^2+bx+c$ one finds $\hat p(z)=(a-b)+\tfrac12(b-2c)\,z+\tfrac12c\,z^2$. Hence $p$ is invertible if and only if $a\neq0$ and $a\neq b$, and its data \eqref{eq:hybrid-complete-data} are
	\[
	\hat p(2)=a,\qquad \hat p(0)=a-b,\qquad \mathcal C_{p,0}(u)=\frac{\hat p'(0)}{\hat p(0)}\,u=\frac{b-2c}{2(a-b)}\,u ,
	\]
	where $\mathcal C_{p,0}$ is the logarithmic jet at the double node $0$. The first two quantities multiply under convolution, and the third adds. The passage from degree two to degree one gives $(D-2I)\,p=2(a-b)x+(b-2c)$. By Proposition~\ref{prop:hybridflow}, it discards $\hat p(2)$ and retains both data at the double node; in fact, the coefficient of $\mathcal C_{p,0}$ is minus the zero of $(D-2I)\,p$, in agreement with \eqref{eq:firstR-zero-sum-boxed}. The same operator has a mixed partition in every degree $n\ge2$: its diagonal entries are $\lambda_k=k(k-1)$, so that $0$ is a double node and $2,6,\dots,n(n-1)$ are simple, and $D|_{\P_n}$ is cyclic because the kernel of $D$ consists of the constants.
\end{example}

\begin{remark}[Semisimple and nilpotent parts]\label{rem:SR-conceptual}
	From the algebraic point of view, the two finite transforms are two forms of the same local decomposition, and the Lagrange, Taylor and mixed cases are not separate constructions. They differ in the asymptotic normalization. Nodal values are compared along the Newton order of the nodes, through the ratios of Theorem~\ref{thm:finiteS}, taken at $j=\lfloor\tau n\rfloor$. Normalized jets are rescaled by the degree dilation \eqref{eq:dilated-cumulants}. For mixed multiplicities, the relevant large-degree regime depends on how the multiplicities $m_k$ grow with $n$.
\end{remark}

Like the $c_m(p)$ in the Taylor case, the normalized jets $\mathcal C_{p,k}$ are coordinates with respect to the generator, that is, to the operator $D$ (Remark~\ref{rem:generator-dependence}).

\section{Zero geometry and the unit test}\label{sec:unittest}

One of the most attractive features of the finite free convolutions $\adds_n$ and $\muls_n$, mentioned already in the Introduction, is that they preserve real-rootedness. To state this precisely, for $K\subseteq\C$ let
\[
\P_n^{*}(K):=\{p\in\P_n(K):\ \deg p=n\},
\]
and define the \textbf{Szeg\H o classes}
\begin{equation*}\label{szegoclass}
	\mathcal S_n^+:=\P_n^{*}\bigl([0,\infty)\bigr), \qquad \mathcal S_n^-:=\P_n^{*}\bigl((-\infty,0]\bigr), \qquad \mathcal S_n:=\mathcal S_n^+\cup\mathcal S_n^-.
\end{equation*}
Then the two model preservation theorems read
\begin{equation}\label{eq:modelpreservation}
	\P_n^{*}(\R)\adds_n\P_n^{*}(\R)\subseteq\P_n^{*}(\R), \qquad \P_n^{*}(\R)\muls_n\mathcal S_n\subseteq\P_n^{*}(\R),
\end{equation}
by \cite{MSS, Walsh1922} and by the Malo--Schur--Szeg\H o theorem \cite[\S5.5]{RS}, respectively.

These operations also control the separation of the zeros. For a real-rooted polynomial $p$ with zeros $\lambda_1\le\cdots\le\lambda_d$ we put
\[
\mesh(p):=\min_{1\le j<d}(\lambda_{j+1}-\lambda_j),
\]
and, when its zeros are nonzero and of a common sign, with absolute values $0<\rho_1\le\cdots\le\rho_d$,
\[
\lmesh(p):=\min_{1\le j<d}\rho_{j+1}/\rho_j ;
\]
we take an empty minimum to be $+\infty$. Neither operation decreases the corresponding mesh: $\mesh(p\adds_nq)\ge\mesh(p)$ for $p,q\in\P_n^{*}(\R)$, and $\lmesh(p\muls_nq)\ge\lmesh(p)$ for $p,q\in\P_n^{*}(\R_{>0})$; see \cite[Propositions~2.14 and~2.17]{MFMPhyper} and \cite{KSV}.

In this section we address these questions in the general context of Section~\ref{sec:background}: given a cyclic pair $(D,e_n)$, which classes of polynomials, defined in terms of their zeros, are preserved by the convolution $\conv_{D,e_n}$? As we saw in Section~\ref{sec:relating}, the answer cannot depend on the convolution algebra alone, but on the polynomials that represent it, and the first of them to look at is the unit. The two model cases point in the same direction: in the space of polynomials of degree $n\ge2$, the unit $x^n$ of $\adds_n$ ($\mesh=0$) lies on the boundary of $\P_n^{*}(\R)$, and the unit $(x-1)^n$ of $\muls_n$ ($\lmesh=1$) lies on the boundary of $\mathcal S_n^+$. We show that the unit gives a necessary condition for a class to be preserved (Proposition~\ref{prop:unittest}), we describe the polynomials whose convolution preserves a given class (Proposition~\ref{prop:stabiliser}), and we find how the preserved classes change under conjugations and twists (Lemma~\ref{lem:transporttwist}). The examples of Section~\ref{sec:examples1} will be compared in these terms.

Throughout the section, we fix a cyclic pair $(D,e_n)$ and write $\conv_n=\conv_{D,e_n}$. A class defined by its zeros is invariant under multiplication by nonzero complex scalars. When discussing the boundary of a real-rooted class we use real coefficient space after monic normalization (equivalently, the real projective coefficient space in its degree-$n$ chart). For a transported class we transport its ambient space as well.

\begin{proposition}[The unit test]\label{prop:unittest}
	Let $\mathcal K\subseteq\P_n$ satisfy:
	\begin{enumerate}[label=\textup{(\roman*)},topsep=2pt,itemsep=2pt]
		\item\label{it:closed} $\mathcal K$ is closed under $\conv_n$;
		\item\label{it:witness} $\mathcal K$ contains some $\conv_n$-invertible element together with its $\conv_n$-inverse.
	\end{enumerate}
	Then $e_n\in\mathcal K$. Consequently, if $e_n$ is not real-rooted, no class of real-rooted polynomials satisfies \ref{it:closed} and \ref{it:witness}.
\end{proposition}
\begin{proof}
	If $p\in\mathcal K$ is invertible with $p^{\conv_n(-1)}\in\mathcal K$, then $e_n=p\conv_np^{\conv_n(-1)}\in\mathcal K$ by \ref{it:closed}.
\end{proof}

Preservation theorems usually read $\mathcal A\conv_n\mathcal B\subseteq\mathcal A$, with an \textbf{acting} class $\mathcal B$, as in \eqref{eq:modelpreservation}. For $\mathcal A\subseteq\P_n$ and $g\in\P_n$ write $\mathcal A\conv_ng:=\{f\conv_ng:\ f\in\mathcal A\}$. The largest acting class of $\mathcal A$ is its \textbf{stabilizer}
\[
\operatorname{St}(\mathcal A):=\bigl\{g\in\P_n:\ \mathcal A\conv_ng\subseteq\mathcal A\bigr\} ;
\]
by definition, $\mathcal A\conv_n\mathcal B\subseteq\mathcal A$ if and only if $\mathcal B\subseteq\operatorname{St}(\mathcal A)$. We write $\operatorname{St}_\star$ when the product $\star$ has to be displayed. For a scale-invariant class $\mathcal A$, the products $\star$ and $c\,\star$, $c\neq0$, have the same stabilizer, so the scalar normalizations of \eqref{eq:scale-unit} play no role below.

\begin{proposition}[Acting classes]\label{prop:stabiliser}
	Let $\mathcal A\subseteq\P_n$.
	\begin{enumerate}[label=\textup{(\roman*)},topsep=2pt,itemsep=2pt]
		\item $\operatorname{St}(\mathcal A)$ contains $e_n$ and is closed under $\conv_n$.
		\item If $e_n\notin\P_n(\R)$, then every $\mathcal B\subseteq\P_n(\R)$ with $\mathcal A\conv_n\mathcal B\subseteq\mathcal A$ is a proper subset of $\operatorname{St}(\mathcal A)$.
		\item If $e_n\in\mathcal A$, then $\operatorname{St}(\mathcal A)\subseteq\mathcal A$.
	\end{enumerate}
\end{proposition}
\begin{proof}
	(i) $\mathcal A\conv_ne_n=\mathcal A$, and for $g,h\in\operatorname{St}(\mathcal A)$, $\mathcal A\conv_n(g\conv_nh)=(\mathcal A\conv_ng)\conv_nh\subseteq\mathcal A\conv_nh \subseteq\mathcal A$. (ii) $\mathcal B\subseteq\operatorname{St}(\mathcal A)$, and $e_n\in\operatorname{St}(\mathcal A)\setminus\mathcal B$ by (i). (iii) If $g\in\operatorname{St}(\mathcal A)$, then $g=e_n\conv_ng\in\mathcal A$.
\end{proof}

We now compare the preserved classes of two related products. If the products are conjugate by a map $T$, everything is transported by $T$: the image $T\mathcal A$ of a preserved class is preserved, and its stabilizer is the image of the stabilizer of $\mathcal A$. For a twist, which changes the product without any change of coordinates, the natural question is a different one: for the \emph{same} class $\mathcal A$, which polynomials act on it under the new product? The next lemma answers both.

\begin{lemma}[Transport and twist of preserved classes]\label{lem:transporttwist}
	Let $\mathcal A,\mathcal B\subseteq\P_n$.
	\begin{enumerate}[label=\textup{(\roman*)},topsep=2pt,itemsep=2pt]
		\item \textup{(Conjugation)} Let $T\in\operatorname{GL}(\P_n)$ be a conjugating map from $\conv_n$ to a product $\star$. Then $\mathcal A\conv_n\mathcal B\subseteq\mathcal A$ implies $T\mathcal A\star T\mathcal B\subseteq T\mathcal A$; more precisely, $\operatorname{St}_\star(T\mathcal A)=T\operatorname{St}(\mathcal A)$.
		\item \textup{(Twist)} Let $u\in\P_n$ be $\conv_n$-invertible. If $\mathcal A$ contains $e_n$ and is closed under $\conv_n$, then $\mathcal A$ is closed under the twist $\conv_{D,u}$ if and only if $u^{\conv_n(-1)}\in\mathcal A$. More generally, for every $\mathcal A$, $\operatorname{St}_{\conv_{D,u}}(\mathcal A)=u\conv_n\operatorname{St}(\mathcal A)$.
	\end{enumerate}
\end{lemma}
\begin{proof}
	(i) For $g\in\P_n$ we have $T(\mathcal A\conv_ng)=T\mathcal A\star Tg$, so $\mathcal A\conv_ng\subseteq\mathcal A$ if and only if $T\mathcal A\star Tg\subseteq T\mathcal A$.

	(ii) By \eqref{eq:twisting}, $\mathcal A\conv_{D,u}g=\mathcal A\conv_n\bigl(g\conv_nu^{\conv_n(-1)}\bigr)$. Hence $g$ stabilizes $\mathcal A$ for $\conv_{D,u}$ if and only if $g\conv_nu^{\conv_n(-1)}\in\operatorname{St}(\mathcal A)$. For the last assertion, $u^{\conv_n(-1)}\in\mathcal A$, then $p\conv_{D,u}q=p\conv_nq\conv_nu^{\conv_n(-1)} \in\mathcal A$ for $p,q\in\mathcal A$. Conversely, $e_n\conv_{D,u}e_n=u^{\conv_n(-1)}$.
\end{proof}

\begin{corollary}[Twists of $\adds_n$]\label{cor:addtwistreal}
	Let $u\in\P_n$ have degree $n$, so that $(\partial_x,u)$ is a cyclic pair. Then
	\[
	\operatorname{St}_{\conv_{\partial_x,u}}\bigl(\P_n^{*}(\R)\bigr)=u\adds_n\P_n^{*}(\R),
	\]
	and $\P_n^{*}(\R)$ is closed under $\conv_{\partial_x,u}$ if and only if $u^{\adds_n(-1)}$ is real-rooted.
\end{corollary}
\begin{proof}
	By \eqref{eq:modelpreservation}, $\P_n^{*}(\R)\subseteq\operatorname{St}_{\adds_n}\bigl(\P_n^{*}(\R)\bigr)$, and the opposite inclusion is Proposition~\ref{prop:stabiliser}(iii), because $x^n\in\P_n^{*}(\R)$. Now apply Lemma~\ref{lem:transporttwist}(ii) with $\mathcal A=\P_n^{*}(\R)$; the inverse of an element of degree $n$ has degree $n$.
\end{proof}

\begin{remark}[Scope of the unit test]\label{rem:unitlimits}
	\leavevmode
	\begin{enumerate}[label=\textup{(\alph*)},topsep=2pt,itemsep=2pt]
		\item The unit test needs both of its hypotheses: closure under $\conv_n$ alone does not force $e_n\in\mathcal K$. In particular, a real-rooted unit is neither necessary nor sufficient for $\P_n^{*}(\R)$ to be closed under a convolution. For the Gaussian twist of Example~\ref{example:heattwist} with $\tau<0$ and $n\ge2$, the unit has nonreal zeros and yet $\P_n^{*}(\R)$ is closed; what fails is hypothesis~\ref{it:witness}, since no real-rooted polynomial of degree $n$ has a real-rooted inverse for this product. For the finite difference convolution of Example~\ref{example:discreteadd}, the unit is real-rooted and $\P_n^{*}(\R)$ is not closed. Corollary~\ref{cor:addtwistreal} explains both facts: for a twist of $\adds_n$, the polynomial that decides is the $\adds_n$-inverse of the unit, not the unit itself.
		\item The unit lies on the boundary of what it preserves. More precisely, suppose that $e_n\in\mathcal A$ lies on the boundary of $\mathcal A$ in the chosen coefficient space. By Proposition~\ref{prop:stabiliser}, $e_n\in\operatorname{St}(\mathcal A)\subseteq\mathcal A$, so that $e_n$ lies on the boundary of the stabilizer as well. This is the case of $x^n$ for $\adds_n$ and of $(x-1)^n$ for $\muls_n$ when $n\ge2$. The property is inherited by conjugate products and by twists: by Lemma~\ref{lem:transporttwist}, the new stabilizer is the image of the old one under the linear isomorphism $T$ or $M_u$, respectively, and the same map sends $e_n$ to the new unit, $Te_n$ or $u$.
	\end{enumerate}
\end{remark}

These observations suggest a rule of thumb, which we call the \textbf{boundary heuristic}: in an unfamiliar example, look for the classes of polynomials that have the unit $e_n$ on their boundary, and test them first. For $\adds_n$ and $\muls_n$ these are the classes appearing in \eqref{eq:modelpreservation}. For the products obtained from them by a conjugation or a twist, Remark~\ref{rem:unitlimits}\textup{(b)} shows that this is not a coincidence: the new unit lies on the boundary of the transported stabilizer. However, the class suggested by the zeros of the unit is in general not the transported one, and its closure under the convolution requires a separate argument. We will apply the heuristic in Section~\ref{sec:examples1} to the rectangular and the finite difference convolutions.

\section{A periodic table of convolutions}\label{sec:examples1}

We now compute the products for concrete operators. In each example we specify $D$ and $\psi_z$, find the nodes from the diagonal of $D$, and obtain the unit by taking a divided difference. The required jets are polynomials of degree at most $n$, and $\psi_{\alpha_k}$ is nonzero at every node, so Lemma~\ref{lem:kernel-cyclicity} gives cyclicity. The Taylor and Lagrange formulas then give the coefficient form of the convolution. We use the contour normalization $e_n=\Iop(1)$ unless a different unit is displayed explicitly. A nonzero scalar change of unit rescales the product according to \eqref{eq:scale-unit} and leaves its zeros unchanged.

Four tables serve as a map of the section. Tables~\ref{tab:examples-taylor} and~\ref{tab:examples-lagrange} list the input data $(D,\psi_z,\alpha_k)$ of the examples and the resulting units, in the contour normalization, for the Taylor and the Lagrange case, respectively. Tables~\ref{tab:relations-taylor} and~\ref{tab:relations-lagrange} record how each of them is related to its model, $\adds_n$ or $\muls_n$, and where the zeros of its unit lie. The relation is of one of two kinds. Either the two products are convolutions of the same operator, or of commuting operators, with different cyclic vectors, so that one is a twist of the other; or there is an explicit conjugating map between them. For zeros the difference is essential: a conjugating map transports the preserved classes, while for a twist it is the inverse of the new unit in the model algebra that decides whether the model class is still preserved (Lemma~\ref{lem:transporttwist}). The zeros of the unit alone do not decide this. For finite differences the unit has real zeros one unit apart, although $x^n$ convolved with itself is not real-rooted (Corollary~\ref{cor:realtwists}); for the Gaussian twist with $\tau<0$ and $n\ge2$ the unit has nonreal zeros, although the convolution preserves $\P_n^{*}(\R)$ (Proposition~\ref{prop:heattwistzeros}).

\subsection{The Taylor case: additive convolutions} \label{sec:confluent cases}

All the operators below have a single node $\alpha$: it is $0$ in every example except Example~\ref{example:heatdelta}, where $\alpha=1$. The unit is the highest jet $\pi_n$, and in the basis $\pi_\ell=\partial_z^\ell\psi_z|_{z=\alpha}/\ell!$ the convolution is the truncated Cauchy product \eqref{eq:cauchy}. We reserve $\adds_n$ for differentiation with unit $x^n$, as in \cite{MSS}. We first list the convolutions of this kind, with their operators, kernels and units. Then we describe how they are related to each other: all of them are conjugate to $\adds_n$, and some of them are twists of it. Finally, we discuss their behavior with respect to zeros, where this distinction matters: for a twist, the $\adds_n$-inverse of the new unit decides whether real-rootedness is preserved.

\begin{table}[tp]
	\scriptsize
	\setlength{\tabcolsep}{2.5pt}
	\renewcommand{\arraystretch}{1.5}
	\begin{tabular}{@{}>{\raggedright\arraybackslash}p{5.3cm}>{\raggedright\arraybackslash}p{0.7cm}>{\raggedright\arraybackslash}p{2.7cm}>{\raggedright\arraybackslash}p{2.7cm}>{\raggedright\arraybackslash}p{0.8cm}>{\raggedright\arraybackslash}p{3.0cm}@{}}
		\toprule
		\emph{Taylor case} & Ex. & $D$ & $\psi_z$ & node & unit $e_n$\\
		\midrule
		diagonal, \eqref{eq:diagD} & & $x^k\mapsto\frac{c_k}{c_{k-1}}x^{k-1}$ & $\sum_k(xz)^k/c_k$ & $0$ & $\dfrac{x^n}{c_n}$\\[5pt]
		\quad additive ($c_k=k!$) & \ref{example:additive} & $\partial$ & $\ee^{xz}$ & $0$ & $\dfrac{x^n}{n!}$\\[5pt]
		\quad rectangular, $\beta>-1$ ($c_k=k!\,(\beta+1)_k$) & \ref{example:rectangular} & $L_\beta=x\partial^2+(1{+}\beta)\partial$ & $\pFq{0}{1}{-}{\beta+1}{xz}$ & $0$ & $\dfrac{x^n}{n!\,(\beta+1)_n}$\\[5pt]
		\quad $\mfq$-additive ($c_k=(\mfq;\mfq)_k$) & \ref{example:qadd} & $\mathfrak d_\mfq$ & $\exp_\mfq(xz)$ & $0$ & $\dfrac{x^n}{(\mfq;\mfq)_n}$\\[5pt]
		discrete additive & \ref{example:discreteadd} & $\Delta^{+}$ & $(1+z)^x$ & $0$ & $\dbinom{x}{n}$\\[5pt]
		Gaussian twist & \ref{example:heattwist} & $\partial$ & $\ee^{xz-\tau z^2/2}$ & $0$ & $\dfrac{H^{[\tau]}_n}{n!}$\\[5pt]
		Gaussian differences, $s\neq0$ & \ref{example:heatdelta} & $D_{\tau,s}=\mathcal G_\tau\,\ee^{s\partial}$ & $\ee^{x\theta(z)}$ & $1$ & $\dfrac{b_n}{n!}$\\
		\bottomrule
	\end{tabular}
	\medskip
	\caption{Input data of the examples in the Taylor case, with $\partial=\partial_x$; the second column gives the example number. In every row the node has multiplicity $n+1$. For the three subcases of the diagonal case, the sequence $c_k$ is given in parentheses. Here $\Delta^{+}$ is the forward difference, and $\mathfrak d_\mfq$ is normalized by $\mathfrak d_\mfq x^k=(1-\mfq^k)x^{k-1}$, i.e.\ $\mathfrak d_\mfq=(1-\mfq)\mathcal D_\mfq$ with $\mathcal D_\mfq$ the Jackson derivative. The hypergeometric convolutions of Example~\ref{example:hypergeometric} are further instances of the first row. For the Gaussian rows, $\mathcal G_\tau=\exp\bigl(-\frac\tau2\partial^2\bigr)$, $H^{[\tau]}_n=\mathcal G_\tau x^n$, and $\theta$ and $b_n$ are as in Example~\ref{example:heatdelta}.}\label{tab:examples-taylor}
\end{table}

\subsubsection{The convolutions}

\begin{example}[Finite free additive convolution $\adds_n$]\label{example:additive}
	Take $D=\partial_x$ and $\psi_z(x)=\ee^{xz}$. The jets at the node $0$ and the unit are $\pi_\ell=x^\ell/\ell!$ and $e_n=x^n/n!$. For $p(x)=\sum_ip_ix^i=\sum_ii!\,p_i\,\pi_i$ and $q(x)=\sum_jq_jx^j=\sum_jj!\,q_j\,\pi_j$ in $\P_n$, formula \eqref{eq:cauchy} gives $n!$ times the finite free additive convolution of \cite{MSS}:
	\[
	p\adds_nq=\frac{1}{n!}\sum_{\ell=0}^{n}\frac{x^\ell}{\ell!} \sum_{i+j=n+\ell}i!\,j!\,p_i\,q_j , \qquad \adds_n=\conv_{\partial_x,x^n}=\tfrac{1}{n!}\,\conv_n ,
	\]
	in agreement with Example~\ref{ex:differentiation}.
\end{example}

\emph{Diagonal lowering operators.} Let $c_0=1,c_1,c_2,\dots$ be nonzero complex numbers, and let $D$ be the linear operator on $\C[x]$ and $\psi$ the family given by
\begin{equation}\label{eq:diagD}
	D1=0,\qquad Dx^k=\frac{c_k}{c_{k-1}}\,x^{k-1}\quad(k\ge1), \qquad \psi_z(x):=\sum_{k=0}^{\infty}\frac{(xz)^k}{c_k}.
\end{equation}
The operator $D$ lowers degrees by exactly one, and $D\psi_z=z\,\psi_z$ term by term. If the series $\sum_kw^k/c_k$ has radius of convergence $\varrho>0$, fix $\rho>0$, let $\Lambda=\{|x|<\rho\}$, and let the spectral variable range over $W=\{|z|<\varrho/\rho\}$, so that the series for $\psi_z$ in \eqref{eq:diagD} and for all its $z$-derivatives converge on $\Lambda$. Let $\mathcal F$ be the linear span of $\C[x]$ and the functions $\partial_z^\ell\psi_z$, with $z\in W$ and $\ell\ge0$. Its elements are power series convergent on $\Lambda$, and $D$ acts on them term by term: a termwise computation gives
\[
D\,\partial_z^\ell\psi_z=z\,\partial_z^\ell\psi_z+\ell\,\partial_z^{\ell-1}\psi_z, \qquad \ell\ge0,
\]
where the last term is omitted for $\ell=0$. Hence $D\mathcal F\subseteq\mathcal F$, and $\psi$ is a kernel in the sense of Definition~\ref{def:kernel}, with jets and unit
\begin{equation*}\label{eq:diagunit}
	\pi_\ell(x)=\frac{x^\ell}{c_\ell}\quad(0\le\ell\le n), \qquad e_n(x)=\frac{1}{2\pi i}\oint_C\frac{\psi_z(x)}{z^{n+1}}\,dz=\frac{x^n}{c_n}.
\end{equation*}
If $\varrho=0$, the same jets and unit are obtained from the polynomial kernel $\psi^{e_n}_z=\sum_{k=0}^{n}(xz)^k/c_k$ of Proposition~\ref{prop:kernelvector} (Remark~\ref{rem:kernelmodomega}). For $p(x)=\sum_ip_ix^i$ and $q(x)=\sum_jq_jx^j$ in $\P_n$, formulas \eqref{eq:cauchy} and \eqref{hatpconfluent} give
\begin{equation}\label{eq:diagconv}
	p\conv_nq=\sum_{\ell=0}^{n}\frac{x^\ell}{c_\ell} \sum_{\substack{0\le i,j\le n\\ i+j=n+\ell}}c_i\,c_j\,p_i\,q_j , \qquad \hat p(z)=\sum_{j=0}^{n}c_{n-j}\,p_{n-j}\,z^j ,
\end{equation}
and $\conv_{D,x^n}=c_n^{-1}\,\conv_n$ by \eqref{eq:scale-unit}. The basic sequence of $D$ normalized by $b_k(0)=0$, $k\ge1$ (Definition~\ref{def:umbral}), is $b_k=k!\,x^k/c_k$. The case $c_k=k!$ is Example~\ref{example:additive}; three further instances are given below.

\begin{example}[Rectangular, or Bessel, convolution $\adds_n^\beta$]\label{example:rectangular}
	Fix $\beta>-1$ and let $c_k=k!\,(\beta+1)_k$, where $(\beta+1)_k:=(\beta+1)(\beta+2)\cdots(\beta+k)$. Then $D$ is the \textbf{rectangular derivative}, and $\psi$ is a Bessel-type kernel:
	\begin{gather*}
		D=L_\beta:=x\partial_x^2+(\beta+1)\partial_x, \qquad L_\beta x^k=k(k+\beta)\,x^{k-1}, \\
		\psi_z(x)=\pFq{0}{1}{-}{\beta+1}{xz}, \qquad e_n=\frac{x^n}{n!\,(\beta+1)_n}.
	\end{gather*}
	With the monic unit $x^n$ this is the rectangular convolution $\adds_n^\beta=\conv_{L_\beta,x^n}$ of \cite{Gri, gribinski2022rectangular}. Its operator description appears in \cite[Eq.~(1.7)]{campbell2024free}. Since $\eta_n=n(n+\beta)$ and $\Sigma(e_n)=0$, the first transform coefficient is $\mathcal R_p(0)=\Sigma(p)/(n(n+\beta))$ for $\deg p=n$, $n\ge1$. Using Theorem~\ref{thm:phi} in the case $\lambda_n=0$, we get the degree lowering formula:
    \[
		p\adds_n^\beta x^{n-1}=\frac{1}{n(n+\beta)}\,L_\beta p.
	\]
\end{example}

\begin{example}[Finite free $\mfq$-additive convolution $\boxplus_{n,\mfq}$]\label{example:qadd}
	Fix $0<\mfq<1$. The $\mfq$-Pochhammer symbol is $\qraising{a}{\mfq}{0}:=1$, $\qraising{a}{\mfq}{k}:=\prod_{j=0}^{k-1}(1-a\mfq^{j})$, and the $\mfq$-derivative is
	\[
	\mathfrak d_\mfq f(x):=\frac{f(x)-f(\mfq x)}{x}\quad(x\neq0), \qquad \mathfrak d_\mfq f(0):=(1-\mfq)f'(0), \qquad\text{so that}\qquad \mathfrak d_\mfq x^k=(1-\mfq^k)\,x^{k-1}.
	\]
	For $c_k=\qraising{\mfq}{\mfq}{k}$ we get $D=\mathfrak d_\mfq$, the $\mfq$-exponential kernel
	\[
	\psi_z(x)=\exp_\mfq(xz):=\sum_{k=0}^\infty\frac{(xz)^k}{\qraising{\mfq}{\mfq}{k}} \qquad(|xz|<1), \qquad e_n=\frac{x^n}{\qraising{\mfq}{\mfq}{n}},
	\]
	and, with $\boxplus_{n,\mfq}:=\conv_{\mathfrak d_\mfq,x^n}=\qraising{\mfq}{\mfq}{n}^{-1}\conv_n$,
	\begin{equation*}\label{eq:qadd}
		p\boxplus_{n,\mfq}q =\sum_{\ell=0}^n\frac{x^\ell}{\qraising{\mfq}{\mfq}{n}\,\qraising{\mfq}{\mfq}{\ell}} \sum_{i+j=n+\ell}\qraising{\mfq}{\mfq}{i}\,\qraising{\mfq}{\mfq}{j}\;p_i\,q_j ,
	\end{equation*}
	which is the formula of Example~\ref{example:additive} with $k!$ replaced by $\qraising{\mfq}{\mfq}{k}$. This is, up to normalization, the $\mfq$-analog of $\adds_n$ studied in \cite{MFMPq}.
\end{example}

\begin{example}[Hypergeometric convolutions]\label{example:hypergeometric}
	Fix integers $r,s\ge0$ and complex parameters $a_1,\dots,a_r$ and $b_1,\dots,b_s$, none of them in $\{0,-1,-2,\dots\}$ (in this example only, $r$ and $s$ count the hypergeometric parameters and not the nodes), and let
	\[
	c_k:=\frac{k!\,\prod_{j=1}^s(b_j)_k}{\prod_{i=1}^r(a_i)_k}, \qquad \psi_z(x)=\pFq{r}{s}{a_1,\dots,a_r}{b_1,\dots,b_s}{xz}, \qquad e_n=\frac{x^n}{c_n}.
	\]
	Here
	\[
	D=\Bigl(\prod_{i=1}^r(x\partial_x+a_i)\Bigr)^{-1} \Bigl(\prod_{j=1}^s(x\partial_x+b_j)\Bigr)\partial_x ,
	\]
	where the inverse factors act diagonally in the monomial basis, $(x\partial_x+a_i)^{-1}x^k=(k+a_i)^{-1}x^k$. The radius of convergence in \eqref{eq:diagD} is $\varrho=\infty$ for $r\le s$, $\varrho=1$ for $r=s+1$, and $\varrho=0$ for $r>s+1$. The case $r=s=0$ is Example~\ref{example:additive}, and $r=0$, $s=1$, $b_1=\beta+1$ is Example~\ref{example:rectangular}.
\end{example}

\begin{example}[Finite difference additive convolution]\label{example:discreteadd}
	Take the forward difference $D=\Delta^+$, $\Delta^+f(x):=f(x+1)-f(x)$, and $\psi_z(x)=(1+z)^{x}$, $|z|<1$. The jets and the unit are
	\[
	\pi_\ell(x)=\binom x\ell, \qquad e_n(x)=\frac{1}{2\pi i}\oint_C\frac{(1+z)^{x}}{z^{n+1}}\,dz=\binom xn=\frac{\ffrac xn}{n!},
	\]
	and for $p=\sum_ia_i\binom xi$, $q=\sum_jb_j\binom xj$, Theorem~\ref{thm:confhadamard} and \eqref{eq:Qtaylor} give
	\[
	p\conv_nq=\sum_{\ell=0}^n\binom x\ell\sum_{i+j=n+\ell}a_i\,b_j , \qquad a_\ell=(\Delta^+)^\ell p\,(0), \qquad \hat p(z)=\sum_{\ell=0}^n(\Delta^+)^\ell p\,(0)\,z^{n-\ell}.
	\]
	The normalized basic sequence of $\Delta^+$ consists of the falling factorials $b_k=\ffrac xk$. For a step $h\neq0$, the operator $Q_hf(x):=\bigl(f(x+h)-f(x)\bigr)/h$ with the kernel $(1+hz)^{x/h}$ gives in the same way the unit $\frac1{n!}\prod_{j=0}^{n-1}(x-jh)$.

    Using Theorem~\ref{thm:phi} in the case $\lambda_n=0$, we get the degree lowering formula:
    \[
		p\conv_{\Delta^+,\ffrac xn}\ffrac x{n-1}=\frac1n\,\Delta^+p .
	\]

	The finite cumulants of $\conv_n$ are computed from \eqref{eq:Rtransport-adapted}, with $U_e(x^j)=\ffrac xj$. For instance, since $\eta_n=n$ and $\Sigma(e_n)=\binom n2$, \eqref{eq:firstR-zero-sum-boxed} gives, for $\deg p=n$,
	\[
	\kappa_1^{\Delta^+,e_n}(p)=\frac{\Sigma(p)}{n}-\frac{n-1}{2}.
	\]

The resulting convolution is, up to the normalization by $n!$, the finite difference convolution introduced by Br\"and\'en, Krasikov, and Shapiro \cite{BKS}. Indeed, if
\[
	(p\bullet q)(x) :=\sum_{j=0}^{n} \bigl((\Delta^+)^jp\bigr)(0)\, (\Delta^+)^{n-j}q(x),
\]
then
\[
	p\conv_{\Delta^+,u}q =\frac1{n!}\,(q\bullet p), \qquad u=\ffrac{x}{n}.
\]
Br\"and\'en, Krasikov, and Shapiro conjectured that this convolution preserves the class of real-rooted polynomials of mesh at least $1$, and Leake and Ryder proved the more general $b$-mesh version \cite[Theorem~1.4]{LR}. Thus
\[
	\mesh(p),\mesh(q)\ge1 \quad\Longrightarrow\quad \mesh\bigl(p\conv_{\Delta^+,u}q\bigr)\ge1.
\]
On the other hand, without the mesh assumption the convolution does not preserve real-rootedness; see \cite[Remark~1.5]{LR}.

Observe that the unit $u=\ffrac{x}{n}$, whose zeros are $0,1,\ldots,n-1$ and hence satisfy $\mesh(u)=1$, lies exactly on the boundary of the natural root-preserving class associated with this convolution.
\end{example}

Two further single-node convolutions, built from the heat flow, are presented at the end of this part, after the discussion of inverses (Examples~\ref{example:heattwist} and~\ref{example:heatdelta}). The data of all these examples are collected in Table~\ref{tab:examples-taylor}.

\medskip

\emph{Invertible elements and inverses.} In all these examples the jet $\pi_\ell$ has degree $\ell$. Hence, by Corollary~\ref{cor:taylor-inverse}, a polynomial $p\in\P_n$ is invertible if and only if $\deg p=n$, and the polynomials of degree at most $n-1$ are the nilpotent elements; by \eqref{eq:inverse}, the inverse $p^{\conv_n(-1)}=\Iop(1/\hat p)$ has as symbol the Taylor polynomial of $1/\hat p$ at $0$ of degree $n$. For $\adds_n$, the symbol of $p=\sum_ip_ix^i$ with respect to the pair $(\partial_x,x^n)$ is $\hat p(z)=\sum_{j=0}^n\frac{(n-j)!}{n!}\,p_{n-j}\,z^j$ (Example~\ref{ex:readadd}), and if $1/\hat p(z)=\sum_{j\ge0}d_jz^j$ near $z=0$, then
\begin{equation}\label{eq:addinverse}
	p^{\adds_n(-1)}=\sum_{j=0}^{n}d_j\,\frac{n!}{(n-j)!}\,x^{n-j},
\end{equation}
because the polynomial with symbol $z^j$ is $\partial_x^jx^n$. For the operators \eqref{eq:diagD}, the symbol with respect to the pair $(D,x^n)$ is $\tilde p(z)=\sum_{j=0}^n\frac{c_{n-j}}{c_n}\,p_{n-j}\,z^j$, and if $1/\tilde p(z)=\sum_{j\ge0}d_jz^j$ near $z=0$, then
\begin{equation*}\label{eq:diaginverse}
	p^{\conv_{D,x^n}(-1)}=\sum_{j=0}^{n}d_j\,\frac{c_n}{c_{n-j}}\,x^{n-j}, \qquad p^{\conv_n(-1)}=c_n^{-2}\,p^{\conv_{D,x^n}(-1)} ,
\end{equation*}
the second identity being the passage to the contour normalization (see \eqref{eq:scale-unit}). For $c_k=k!$ the first formula is \eqref{eq:addinverse}.

\begin{example}[Inverses in $(\P_n,\adds_n)$]\label{ex:addinverses}
	With respect to $(\partial_x,x^n)$, the symbols of three classical families are truncations of elementary functions, and \eqref{eq:addinverse} gives their $\adds_n$-inverses.
	\begin{enumerate}[label=\textup{(\alph*)},leftmargin=2.4em,topsep=2pt,itemsep=2pt]
			\item $p=(x-\lambda)^n$ has symbol $\ee^{-\lambda z}\bmod z^{n+1}$, so $p^{\adds_n(-1)}=(x+\lambda)^n$.
			\item For $\tau\in\C$ and $k\ge0$ let
\begin{equation}\label{eq:Htau}
	H^{[\tau]}_k:=\exp\Bigl(-\frac{\tau}{2}\,\partial_x^2\Bigr)x^k =\sum_{2i\le k}\frac{k!}{i!\,(k-2i)!} \Bigl(-\frac{\tau}{2}\Bigr)^i x^{k-2i}.
\end{equation}
For $\tau\neq0$,
\[
H^{[\tau]}_k(x) =\tau^{k/2}\,\mathrm{He}_k\bigl(x/\sqrt{\tau}\bigr),
\]
where $\mathrm{He}_k$ denotes the monic Hermite polynomial, orthogonal with respect to $\ee^{-x^2/2}$ on $\R$; see \cite[\S18.3, \S18.7]{DLMF}. By its definition, $H^{[\tau]}_n$ has symbol $\ee^{-\tau z^2/2}\bmod z^{n+1}$, so its inverse is $H^{[-\tau]}_n$. We return to this family below.

			\item The monic Laguerre polynomial \cite[\S9.12]{KLS}
			\[
			\widehat L^{(\alpha)}_n(x):=(-1)^n\,n!\,L^{(\alpha)}_n(x) =\sum_{j=0}^n(-1)^j\binom nj(\alpha+n-j+1)_j\,x^{n-j}
			\]
			has symbol $(1-z)^{n+\alpha}\bmod z^{n+1}$. Hence
			\[
			\widehat L^{(\alpha)}_n\adds_n\widehat L^{(\beta)}_n=\widehat L^{(\alpha+\beta+n)}_n, \qquad \bigl(\widehat L^{(\alpha)}_n\bigr)^{\adds_n(-1)}=\widehat L^{(-2n-\alpha)}_n =\sum_{j=0}^n\binom nj(n+\alpha)_j\,x^{n-j},
			\]
			for all $\alpha,\beta\in\C$; see also \cite[Section 6.2]{Ma21}.
		\end{enumerate}
Let $n\ge2$. In \textup{(b)} with $\tau>0$ and in \textup{(c)} with $\alpha>-1$, the polynomial has $n$ simple real zeros \cite[\S18.2(vi)]{DLMF}. Its inverse is not real-rooted: for $n=2$ the inverses are $x^2+\tau$ and a quadratic with discriminant $-4(\alpha+2)$. This is a general fact (Proposition~\ref{prop:addrealinverse}).
\end{example}

\medskip

\emph{Gaussian units and the heat flow.} The family of Example~\ref{ex:addinverses}\textup{(b)} leads to two more single-node convolutions. For $\tau,s\in\C$ consider
\begin{equation}\label{eq:heatfamily}
	F_{\tau,s}(z):=\exp\Bigl(-\frac{\tau}{2}z^2+sz\Bigr), \qquad D_{\tau,s}:=F_{\tau,s}(\partial_x)=\mathcal G_\tau\,\ee^{s\,\partial_x}, \qquad \mathcal G_\tau:=\exp\Bigl(-\frac{\tau}{2}\partial_x^2\Bigr),
\end{equation}
all sums being finite on $\P_n$; thus $\mathcal G_\tau\mathcal G_\sigma=\mathcal G_{\tau+\sigma}$ and $D_{\tau,s}p(x)=\mathcal G_\tau p(x+s)$. In this notation, the polynomials \eqref{eq:Htau} are $H^{[\tau]}_k=\mathcal G_\tau\,x^k$. For $\tau>0$, $\mathcal G_\tau$ is the backward heat flow, it preserves real-rootedness (its symbol $\ee^{-\tau z^2/2}$ lies in the Laguerre--P\'olya class), and $H^{[\tau]}_n$ has $n$ simple real zeros $\sqrt\tau\,\xi_j$, where $\xi_1,\dots,\xi_n$ are the zeros of $\mathrm{He}_n$. For $\tau<0$ the zeros of $H^{[\tau]}_n$ are purely imaginary, and $H^{[\tau]}_n$ is not real-rooted for $n\ge2$. By Example~\ref{ex:addinverses}\textup{(b)},
\begin{equation}\label{eq:heatmult}
	H^{[\tau]}_n\adds_np=\mathcal G_\tau\,p , \qquad H^{[\sigma]}_n\adds_nH^{[\tau]}_n=H^{[\sigma+\tau]}_n , \qquad \bigl(H^{[\tau]}_n\bigr)^{\adds_n(-1)}=H^{[-\tau]}_n .
\end{equation}
Thus $\mathcal G_\tau$ is $\adds_n$-multiplication by $H^{[\tau]}_n$, and the second identity is the finite free Gaussian semigroup.

\begin{example}[A Gaussian twist of $\adds_n$]\label{example:heattwist}
	Consider the pair $(\partial_x,H^{[\tau]}_n/n!)$; it is obtained from Example~\ref{example:additive} by the gauge transformation $\psi_z(x)=\ee^{xz-\tau z^2/2}$ (Corollary~\ref{cor:gauge}). Since $\psi_z=\mathcal G_\tau\,\ee^{xz}$, the jets at the node $0$ are $\pi_\ell=H^{[\tau]}_\ell/\ell!$, and the convolution is the truncated Cauchy product \eqref{eq:cauchy} in this basis.
\end{example}

\begin{example}[A Gaussian deformation of the finite difference convolution]\label{example:heatdelta}
	Let $s\neq0$. The exponentials are eigenfunctions of $D_{\tau,s}$, $D_{\tau,s}\ee^{\lambda x}=F_{\tau,s}(\lambda)\,\ee^{\lambda x}$, labeled by $\lambda$ and not by the eigenvalue. Since $F_{\tau,s}(0)=1$ and $F_{\tau,s}'(0)=s\neq0$, there is a holomorphic $\theta$ near $z=1$ with $F_{\tau,s}\bigl(\theta(z)\bigr)=z$, $\theta(1)=0$ and $\theta'(1)=1/s$, and
	\begin{equation*}\label{eq:heatkernel}
		\psi_z(x):=\ee^{x\theta(z)},\qquad D_{\tau,s}\psi_z=z\,\psi_z, \qquad \psi_{1+w}(x)=\sum_{k\ge0}b_k(x)\frac{w^k}{k!}, \quad b_k(x)=\frac{x^k}{s^k}+\cdots,
	\end{equation*}
	is a kernel near the single node $1$; this is the reparametrization of Remark~\ref{rem:reparam}. The jets $\pi_\ell=b_\ell/\ell!$ form a basis of $\P_n$, so the spanning hypothesis \eqref{eq:H} holds, and the contour unit is $e_n=b_n/n!$. We write $\conv_n^{(\tau,s)}:=\conv_{D_{\tau,s},\,b_n/n!}$. Comparing coefficients in $(D_{\tau,s}-I)\psi_{1+w}=w\,\psi_{1+w}$ gives
	\[
	Q:=D_{\tau,s}-I,\qquad Qb_k=k\,b_{k-1},
	\]
	and $b_k(0)=0$ for $k\ge1$, because $\psi_z(0)=1$; moreover, the $b_k$ are of binomial type, because $\ee^{(x+y)\theta}=\ee^{x\theta}\,\ee^{y\theta}$. Thus $Q$ is a delta operator in the sense of \cite{Rota}, and $(b_k)$ is its normalized basic sequence. For $\tau=0$, $s=1$ we have $\theta(z)=\log z$, $\psi_z(x)=z^x$ and $b_n=\ffrac xn$: by Proposition~\ref{prop:affine}, this is the finite difference additive convolution of Example~\ref{example:discreteadd}. In general, since $D_{\tau,s}=\mathcal G_\tau\,\ee^{s\partial_x}$, the convolution $\conv_n^{(\tau,s)}$ is a Gaussian deformation of the finite difference convolution with step $s$.

	The substitution $\mu=s\lambda$ gives $F_{\tau,s}(\lambda)=F_{\varkappa,1}(s\lambda)$ with $\varkappa:=\tau/s^2$, hence
	\begin{equation}\label{eq:heatscaling}
		b_n(x;\tau,s)=b_n(x/s;\varkappa,1),
	\end{equation}
	and the first basic polynomials are
	\[
	b_1(x;\varkappa,1)=x,\qquad b_2(x;\varkappa,1)=x\,(x-1+\varkappa),\qquad b_3(x;\varkappa,1)=x\bigl(x^2-3(1-\varkappa)x+2-3\varkappa+3\varkappa^2\bigr).
	\]
\end{example}

\subsubsection{Interconnections}

\begin{table}[tb]
	\footnotesize
	\setlength{\tabcolsep}{3pt}
	\renewcommand{\arraystretch}{1.35}
	\begin{tabular}{@{}>{\raggedright\arraybackslash}p{2.5cm}>{\raggedright\arraybackslash}p{2.4cm}>{\raggedright\arraybackslash}p{4.3cm}>{\raggedright\arraybackslash}p{2.3cm}>{\raggedright\arraybackslash}p{3.6cm}@{}}
		\toprule
		\emph{Taylor case} & relation to the model & mechanism & zeros of the unit & classes\\
		\midrule
		additive & --- & --- & $0$, $n$-fold & $\mesh=0$; $\P_n^{*}(\R)$ preserved, \eqref{eq:modelpreservation}\\
		rectangular, $\mfq$-additive, hypergeometric & conjugate; not a twist for $n\ge2$ & diagonal umbral maps $U$, \eqref{eq:diagumbral}; Remark~\ref{rem:notwist} & $0$, $n$-fold & $e_n\in\partial\mathcal S_n^+$; $U\bigl(\P_n^{*}(\R)\bigr)$ preserved (Corollary~\ref{cor:diagtransport})\\
		discrete additive & twist by $\ffrac{x}{n}$; also conjugate & same operator $\Delta^+=\ee^{\partial}-I$ (Corollary~\ref{cor:discaddtwist}); umbral map $x^k\mapsto\ffrac{x}{k}$ & $0,1,\dots,n-1$ & $\mesh=1$; $\P_n^{*}(\R)$ not preserved (Corollary~\ref{cor:realtwists})\\
		Gaussian twist & twist by $H^{[\tau]}_n$; also conjugate & same operator $\partial$; conjugating map $\mathcal G_\tau$ & $\sqrt\tau\,\xi_j$; real iff $\tau\ge0$ & $\P_n^{*}(\R)$ preserved iff $\tau\le0$ (Proposition~\ref{prop:heattwistzeros})\\
		Gaussian differences, $s\neq0$ & twist by $b_n$; also conjugate & $\C[D_{\tau,s}]=\C[\partial]$; umbral map $x^k\mapsto b_k$, \eqref{eq:heatumbral} & depend on $\varkappa=\tau/s^2$ & $n=3$: unit real-rooted iff $\varkappa\in\bigl[-1-\frac{2}{\sqrt3},-1+\frac{2}{\sqrt3}\bigr]$, and then $\P_3^{*}(\R)$ is not preserved (Section~\ref{sec:zerosforadditive})\\
		\bottomrule
	\end{tabular}
	\medskip
	\caption{Relation of the examples of Table~\ref{tab:examples-taylor} to their model $\adds_n=\conv_{\partial,x^n}$, up to the scalar normalizations of \eqref{eq:scale-unit}, and zeros of their units; statements about zeros are for $n\ge2$. ``Twist'' means the same operator, or commuting operators, with a different cyclic vector (Proposition~\ref{prop:twisting} and Theorem~\ref{prop:commtwist}). ``Conjugate'' means that there is an explicit algebra isomorphism, which intertwines the operators after a suitable change of generator (Theorem~\ref{prop:conjugacy}). Here $\xi_1,\dots,\xi_n$ are the zeros of the Hermite polynomial $\mathrm{He}_n$, and $U$ is the umbral map \eqref{eq:diagumbral}.}\label{tab:relations-taylor}
\end{table}

By Corollary~\ref{cor:twocasesconjugate}, all the convolutions above are linearly conjugate to one another. A conjugating map from $\adds_n$ is supplied by Lemma~\ref{lem:umbraltransport}: if $(b_k)$ is the normalized basic sequence of the operator $D$, then the umbral map $U(x^k)=b_k$ satisfies $U(p\adds_nq)=(Up)\conv_{D,b_n}(Uq)$. For the operators \eqref{eq:diagD}, this map is diagonal in the monomial basis:
\begin{equation}\label{eq:diagumbral}
	U(x^k)=\frac{k!}{c_k}\,x^k, \qquad DU=U\partial_x, \qquad U\bigl(p\adds_nq\bigr)=\frac{c_n}{n!}\,(Up)\conv_{D,x^n}(Uq).
\end{equation}
Thus all the convolutions \eqref{eq:diagconv} are conjugate to $\adds_n$ by a coefficient multiplier, and the sequence $(c_k)$ is invisible to the algebra. For instance, $U_\beta x^k=x^k/(\beta+1)_k$ for the rectangular convolution, and $U_\mfq(x^k)=k!\,x^k/\qraising{\mfq}{\mfq}{k}$ for the $\mfq$-additive one. For the forward difference, the umbral map $U(x^k)=\ffrac xk$ conjugates $\adds_n$ to $\conv_{\Delta^+,\ffrac xn}=\frac1{n!}\conv_n$; it is not diagonal in the monomial basis. In each case, $U$ is the map $U_e$ of Corollary~\ref{cor:flagTaylor} for the contour unit.

The umbral maps relate convolutions of different operators. A twist is a closer relation: by Theorem~\ref{prop:commtwist}, a convolution $\conv_{D,u}$ on $\P_n$ is a twist of $\adds_n$ if and only if $D$ commutes with $\partial_x$ on $\P_n$. The next proposition describes these operators.

\begin{proposition}[Operators that are functions of $\partial_x$]\label{rem:Fofd}
	Let $n\ge1$, and let $F$ be analytic at $0$.
	\begin{enumerate}[label=\textup{(\roman*)},topsep=2pt,itemsep=2pt]
		\item If $F'(0)\neq0$, then $F(\partial_x)$ is cyclic on $\P_n$, with nodal polynomial $(z-F(0))^{n+1}$, and its cyclic vectors are the polynomials of degree $n$. For every such $u$,
		\[
		\conv_{F(\partial_x),\,u}=\conv_{\partial_x,\,u} ,
		\]
		the twist of $\adds_n$ by $u$; in particular, $\conv_{F(\partial_x),\,x^n}=\adds_n$.
		\item If $F'(0)=0$, then $F(\partial_x)$ is not cyclic on $\P_n$: its minimal polynomial has degree at most $\lfloor n/2\rfloor+1<n+1$.
		\item Conversely, if $(D,u)$ is a cyclic pair on $\P_n$ and $\conv_{D,u}$ is a twist of $\adds_n$, then $D=F(\partial_x)$ on $\P_n$ for a polynomial $F$ with $F'(0)\neq0$.
	\end{enumerate}
\end{proposition}
\begin{proof}
	On $\P_n$ only the Taylor polynomial of $F$ through degree $n$ contributes to $F(\partial_x)$. It is the symbol of $F(\partial_x)x^n$ for the additive pair. If $F'(0)\ne0$, this element generates the algebra by Proposition~\ref{prop:generators}. Changing to this generator preserves the product and moves the single node to $F(0)$. The cyclic vectors are therefore the $\adds_n$-invertible elements, precisely the polynomials of degree $n$. Changing $x^n$ to any such $u$ gives the same twist for $F(\partial_x)$ and for $\partial_x$.

	If $F'(0)=0$, then $F(\partial_x)-F(0)I=\partial_x^2G(\partial_x)$. Its $m$-th power vanishes once $2m>n$, proving (ii). Conversely, a cyclic operator giving a twist of $\adds_n$ must be a polynomial in $\partial_x$ by Theorem~\ref{prop:commtwist}. Part (ii) forces its linear coefficient to be nonzero.
\end{proof}

The case $F(z)=\ee^z-1$ of \textup{(i)} is the forward difference, $\Delta^+=\ee^{\partial_x}-I$ on $\P_n$. So the finite difference convolution is related to $\adds_n$ in a second way.

\begin{corollary}\label{cor:discaddtwist}
	Normalize the finite difference additive convolution of Example~\ref{example:discreteadd} so that its identity is $u:=\ffrac{x}{n}=n!\binom xn$. Then it is the twist of $\adds_n$ by $u$:
	\begin{equation}\label{eq:discaddtwist}
		p\conv_{\Delta^+,\,u}q=p\adds_nq\adds_nu^{\adds_n(-1)},\qquad p,q\in\P_n ,
	\end{equation}
	and, conversely, $\adds_n$ is the twist of $\conv_{\Delta^+,u}$ by $x^n$. Equivalently, $\adds_n=\conv_{\Delta^+,x^n}$: the two convolutions are induced by the \emph{same} operator $\Delta^+$, with the same node $0$, and differ only in the cyclic vector.
\end{corollary}
\begin{proof}
	Example~\ref{ex:nodepreserving}(b) gives $\conv_{\Delta^+,x^n}=\adds_n$. Both $u$ and $x^n$ are cyclic for $\Delta^+$, since they have degree $n$ and $\Delta^+$ lowers degree by one. Applying Proposition~\ref{prop:twisting} to the change $x^n\mapsto u$ gives \eqref{eq:discaddtwist}. Changing the unit back gives the converse.
\end{proof}

Thus $\adds_n$ and $\conv_{\Delta^+,u}$ are related by two different isomorphisms: the umbral map $U\colon x^k\mapsto\ffrac xk$, and the multiplication operator $M_u\colon p\mapsto p\adds_nu$ of Proposition~\ref{prop:twisting}, which is a polynomial in $\partial_x$ and therefore commutes with translations, whereas $U$ does not. In agreement with Theorem~\ref{prop:conjugacy}, the two differ by an automorphism of $(\P_n,\adds_n)$, namely the substitution map $S_h$ of Example~\ref{ex:nodepreserving}\textup{(b)}: since $U\partial_x=\Delta^+U$ and $Ux^n=u$,
\[
U\bigl(\hat p(\partial_x)\,x^n\bigr)=\hat p(\Delta^+)\,u =M_u\bigl(\hat p(\Delta^+)\,x^n\bigr), \qquad\text{that is,}\qquad U=M_u\circ S_h .
\]

The Gaussian operators $D_{\tau,s}=F_{\tau,s}(\partial_x)$ of \eqref{eq:heatfamily} are of the same kind. Since $F_{\tau,s}'(0)=s$, the two parameters play different roles in Proposition~\ref{rem:Fofd}: $s$ decides whether the construction of Section~\ref{sec:background} applies at all, and $\tau$ only changes the placement of the algebra inside $\P_n$.

\smallskip
\emph{The driftless case $s=0$ is not cyclic.} Let $\tau\neq0$ and $n\ge1$. By Proposition~\ref{rem:Fofd}\textup{(ii)} and its proof, $\mathcal G_\tau$ has minimal polynomial $(z-1)^{\lfloor n/2\rfloor+1}$ on $\P_n$: it has two Jordan blocks at $z=1$, of sizes $\lfloor n/2\rfloor+1$ and $\lceil n/2\rceil$, carried by the monomials $x^{n-2j}$ and $x^{n-1-2j}$. Thus Theorem~\ref{thm:cyclic} does not apply to $(\mathcal G_\tau,x^n)$. By \eqref{eq:heatmult}, $\mathcal G_\tau$ is nevertheless a multiplication operator of $(\P_n,\adds_n)$, by an element $H^{[\tau]}_n$ that generates only the subalgebra $\{\hat p(\partial_x)x^n:\ \hat p\ \text{even}\}$. This shows that the hypothesis that $g$ generates the algebra in Proposition~\ref{lem:generator}\textup{(iii)} cannot be dropped.

\smallskip
\emph{Drift.} If $s\neq0$, then $D_{\tau,s}$ is cyclic on $\P_n$, with the single node $1$, and by Proposition~\ref{rem:Fofd}\textup{(i)} we have $\conv_{D_{\tau,s},u}=\conv_{\partial_x,u}$ for every $u$ of degree $n$. The operator plays no role, and the family contributes only through the choice of the unit. For $u=x^n$ one gets $\adds_n$ again; Examples~\ref{example:heattwist} and~\ref{example:heatdelta} use the two other natural units, the Gaussian polynomial $H^{[\tau]}_n$ and the contour unit of $D_{\tau,s}$. Thus both convolutions are twists of $\adds_n$, and hence of the finite difference convolution (Corollary~\ref{cor:discaddtwist}). For the Gaussian twist, \eqref{eq:heatmult} and Proposition~\ref{prop:twisting} give
\[
p\conv_{\partial_x,H^{[\tau]}_n}q=p\adds_nq\adds_nH^{[-\tau]}_n=\mathcal G_{-\tau}(p\adds_nq) =\mathcal G_\tau\bigl(\mathcal G_{-\tau}p\adds_n\mathcal G_{-\tau}q\bigr).
\]
Thus this twist is also the conjugate of $\adds_n$ by $\mathcal G_\tau$, which commutes with $\partial_x$ and sends $x^n$ to $H^{[\tau]}_n$.

Exactly as for the finite difference convolution, the convolution $\conv_n^{(\tau,s)}$ of Example~\ref{example:heatdelta} is related to $\adds_n$ in two ways: with $U(x^k):=b_k$,
\begin{equation}\label{eq:heatumbral}
	U\bigl(p\adds_nq\bigr)=\frac{1}{n!}\,(Up)\conv_n^{(\tau,s)}(Uq), \qquad p\conv_n^{(\tau,s)}q=n!\;p\adds_nq\adds_nb_n^{\adds_n(-1)} ,
\end{equation}
by Lemma~\ref{lem:umbraltransport} and by Proposition~\ref{rem:Fofd}\textup{(i)}, respectively. By the transfer formula of \cite{Rota},
\begin{equation}\label{eq:heatunit}
	b_n=F_{\tau,s}'(\partial_x) \left(\frac{\partial_x}{F_{\tau,s}(\partial_x)-1}\right)^{n+1}x^n , \qquad b_n^{\adds_n(-1)}=\frac{1}{F_{\tau,s}'(\partial_x)} \left(\frac{F_{\tau,s}(\partial_x)-1}{\partial_x}\right)^{n+1}x^n ,
\end{equation}
where the operators are the power series in $\partial_x$ of functions holomorphic at $0$. By \eqref{eq:heatscaling}, the dilation $p(x)\mapsto p(x/s)$ conjugates $\conv_n^{(\varkappa,1)}$ to $\conv_n^{(\tau,s)}$. So, for real $\tau$ and $s$, every question about zeros depends on $\varkappa$ alone.

The operators \eqref{eq:diagD} are not functions of $\partial_x$, apart from trivial cases. So the convolutions \eqref{eq:diagconv} are conjugate to $\adds_n$, but they are not twists of it.

\begin{remark}[Conjugate, but not twists]\label{rem:notwist}
	Let $n\ge2$, and let $D$ be as in \eqref{eq:diagD}, with $\eta_k:=c_k/c_{k-1}$. By Theorem~\ref{prop:commtwist}, the convolution $\conv_{D,x^n}$ is a twist of $\adds_n=\conv_{\partial_x,x^n}$, for this or for any other choice of the units, if and only if $D$ commutes with $\partial_x$ on $\P_n$. Since
	\[
	\bigl(\partial_xD-D\partial_x\bigr)x^k=\bigl((k-1)\,\eta_k-k\,\eta_{k-1}\bigr)\,x^{k-2}, \qquad 2\le k\le n,
	\]
	and both operators $\partial_xD$ and $D\partial_x$ vanish on $\P_1$, this happens if and only if $\eta_k=k\,\eta_1$ for $1\le k\le n$, that is, if and only if $D|_{\P_n}=\eta_1\,\partial_x$. In particular, neither the $\mfq$-additive convolution $\adds_{n,\mfq}=\conv_{\mathfrak d_\mfq,x^n}$ nor the rectangular convolution $\adds^\beta_n=\conv_{L_\beta,x^n}$ is a twist of $\adds_n$: for $k=2$ the bracket equals
	\[
	(1-\mfq^2)-2(1-\mfq)=-(1-\mfq)^2\neq0 \qquad\text{and}\qquad 2(2+\beta)-2(1+\beta)=2 ,
	\]
	respectively. These convolutions are related to $\adds_n$ only by the diagonal umbral conjugacies \eqref{eq:diagumbral}, which are intertwining maps between \emph{different} operators. For $n\le1$ there is nothing to distinguish: on $\P_1$ every operator \eqref{eq:diagD} is proportional to $\partial_x$.
\end{remark}

The computation in Remark~\ref{rem:notwist} applies to any two operators $D$ and $D'$ of the form \eqref{eq:diagD}, with coefficients $\eta_k$ and $\eta_k'$: since $(DD'-D'D)\,x^k=(\eta_k'\,\eta_{k-1}-\eta_k\,\eta_{k-1}')\,x^{k-2}$ for $2\le k\le n$, the convolutions $\conv_{D,x^n}$ and $\conv_{D',x^n}$ are twists of each other if and only if $D'$ is a multiple of $D$ on $\P_n$. Together with Proposition~\ref{rem:Fofd}, this describes the relations among the convolutions of this subsection for $n\ge2$.

The twists of $\adds_n$ are the convolutions of the operators $F(\partial_x)$ with $F'(0)\neq0$, among them the finite difference convolution and those of Examples~\ref{example:heattwist} and~\ref{example:heatdelta}. The convolutions $\adds_n$, $\adds_n^\beta$ with $\beta>-1$, and $\adds_{n,\mfq}$ with $0<\mfq<1$ are conjugate to one another by coefficient multipliers, but no two of them are twists of each other. For the pairs that contain $\adds_n$ this is Remark~\ref{rem:notwist}; for $D=L_\beta$ and $D'=\mathfrak d_\mfq$, the coefficient of the commutator above at $k=2$ is
\[
(1-\mfq^2)(1+\beta)-2(2+\beta)(1-\mfq) =(1-\mfq)\bigl(\mfq\,(1+\beta)-(3+\beta)\bigr)<0 .
\]
In the same way, different values of $\beta$, or of $\mfq$, give convolutions that are not twists of each other; see also Table~\ref{tab:relations-taylor}.

\begin{remark}\label{rem:bernoulli}
	The step-down map depends only on $D$ and on the flag; the units decide which products it connects. For example, $\adds_n=\conv_{\Delta^+,x^n}$ (Corollary~\ref{cor:discaddtwist}), and the lower unit of $x^n$ for $\Delta^+$ is $\Delta^+x^n$, not a multiple of $x^{n-1}$. By Theorem~\ref{thm:phi}, Proposition~\ref{rem:Fofd}\textup{(i)} and \eqref{eq:twisting}, for $p,q\in\P_n$,
	\[
	\Delta^+(p\adds_nq) =\tfrac1n\,(\Delta^+p)\adds_{n-1}(\Delta^+q)\adds_{n-1}B_{n-1},
	\]
	where $B_m=\frac{\partial_x}{\ee^{\partial_x}-1}\,x^m$ is the Bernoulli polynomial \cite[Chapter~24]{DLMF}; indeed, $\Delta^+x^n=n\,\frac{\ee^{\partial_x}-1}{\partial_x}\,x^{n-1}$, whose $\adds_{n-1}$-inverse is $\frac1n B_{n-1}$. The same holds for every $F(\partial_x)$ with $F(0)=0\neq F'(0)$, with $\frac{\partial_x}{F(\partial_x)}\,x^{n-1}$ in the place of $B_{n-1}$.
\end{remark}

\subsubsection{Zeros in the Taylor case} \label{sec:zerosforadditive}

The convolutions above are isomorphic as algebras, but they behave differently with respect to zeros. By Lemma~\ref{lem:transporttwist} and Corollary~\ref{cor:addtwistreal}, a conjugating map $U$ from $\adds_n$ carries the class $\P_n^{*}(\R)$ of \eqref{eq:modelpreservation} to $U\bigl(\P_n^{*}(\R)\bigr)$, which is closed under the conjugate product and is its own stabilizer, but need not consist of real-rooted polynomials; a twist by $u$ preserves $\P_n^{*}(\R)$ itself if and only if $u^{\adds_n(-1)}$ is real-rooted.

\medskip

\emph{Diagonal lowering operators.} For the operators \eqref{eq:diagD} the conjugating map \eqref{eq:diagumbral} is a coefficient multiplier, and hence a finite multiplicative convolution with a fixed polynomial.

\begin{corollary}[Diagonal umbral maps]\label{cor:diagtransport}
	Let $D$ and $U$ be as in \eqref{eq:diagD} and \eqref{eq:diagumbral}, and put
	\[
	g_n:=U\bigl((x-1)^n\bigr)=\sum_{k=0}^{n}(-1)^{n-k}\binom nk\,\tau_k\,x^k, \qquad \tau_k:=\frac{k!}{c_k}.
	\]
	Then $Up=p\muls_ng_n$ for $p\in\P_n$. Consequently, the class $U\bigl(\P_n^{*}(\R)\bigr)$, which is closed under $\conv_{D,x^n}$, contains $g_n$, and it consists of real-rooted polynomials whenever $g_n\in\mathcal S_n$.
\end{corollary}
\begin{proof}
	The identity $Up=p\muls_ng_n$ is \eqref{eq:ssnorm}. Closure is Lemma~\ref{lem:transporttwist}\textup{(i)} applied to \eqref{eq:diagumbral}, and the last assertion follows from \eqref{eq:modelpreservation}.
\end{proof}

In the hypergeometric case of Example~\ref{example:hypergeometric}, $\tau_k=\prod_i(a_i)_k\big/\prod_j(b_j)_k$ and
\[
g_n(x)=(-1)^n\,\pFq{r+1}{s}{-n,a_1,\dots,a_r}{b_1,\dots,b_s}{x},
\]
so the hypothesis $g_n\in\mathcal S_n$ is a statement about the zeros of a hypergeometric polynomial. It holds for the rectangular convolution and fails for the $\mfq$-additive one.

\begin{example}[Zeros for the rectangular convolution]\label{example:rect}
	For $D=L_\beta$, $\beta>-1$, we have $\tau_k=1/(\beta+1)_k$ and $g_n=(-1)^n\frac{n!}{(\beta+1)_n}\,L^{(\beta)}_n$, a Laguerre polynomial, with $n$ positive zeros. By Corollary~\ref{cor:diagtransport}, the class
	\[
	U_\beta\bigl(\P_n^{*}(\R)\bigr)=\bigl\{p\muls_nL^{(\beta)}_n:\ p\in\P_n^{*}(\R)\bigr\}
	\]
	consists of real-rooted polynomials and is closed under $\adds^\beta_n$. Already for $n=2$ it does not contain $\mathcal S_n^+$: the polynomial $U_\beta^{-1}(x-1)^2=(\beta+1)(\beta+2)x^2-2(\beta+1)x+1$ has discriminant $-4(\beta+1)<0$. However, the unit $x^n$ of $\adds^\beta_n$ lies on the boundary of $\mathcal S_n^+$, and the boundary heuristic of Section~\ref{sec:unittest} suggests that $\mathcal S_n^+$ is closed under $\adds^\beta_n$. This is known for $\beta\in\Z_{\ge0}$ \cite[Theorem~2.3]{gribinski2022rectangular} and for $\beta=-\tfrac12$ \cite[Corollary~3.14]{CMP}; the general case $\beta>-1$ was proved recently in \cite{Per}. The class $\mathcal S_n$ cannot replace $\mathcal S_n^+$: $(x-1)^2\adds_2^\beta(x+1)^2=x^2+\frac{2}{\beta+2}$ has non-real zeros for every $\beta>-1$.
\end{example}

\begin{remark}\label{rem:qumbral}
	For the $\mfq$-difference operator of Example~\ref{example:qadd} we have $\tau_k=k!/\qraising{\mfq}{\mfq}{k}$, and $g_n$ is not real-rooted for any $n\ge2$: otherwise Newton's inequalities \cite{Wagner1977} would give $\tau_1^2\ge\tau_0\tau_2$, whereas $\tau_1^2/(\tau_0\tau_2)=(1+\mfq)/2<1$. Thus $U_\mfq\bigl(\P_n^{*}(\R)\bigr)$, which is closed under $\boxplus_{n,\mfq}$, is not a class of real-rooted polynomials.
\end{remark}

\medskip

\emph{Twists of $\adds_n$.} When the unit of a twist is real-rooted, the test of Corollary~\ref{cor:addtwistreal} has a complete answer. For $p$ with simple zeros, the fact that $p^{\adds_n(-1)}$ is not real-rooted was observed in \cite[Corollary~2.15]{MFMPhyper}, as a consequence of the preservation of the mesh by $\adds_n$.

\begin{proposition}\label{prop:addrealinverse}
	Let $n\ge2$ and $p\in\P_n^{*}(\R)$. Then $p^{\adds_n(-1)}$ is real-rooted if and only if $p=c\,(x-\lambda)^n$ with $c\neq0$ and $\lambda\in\R$.
\end{proposition}
\begin{proof}
If $\lambda_1,\dots,\lambda_n$ are the zeros of $p$ and $\bar\lambda$ is their mean, the formula for $F_p$ in Remark~\ref{rem:marcus} and \eqref{eq:c2} give
\[
c_2(p)=-\frac{1}{2n(n-1)}\sum_{i=1}^n(\lambda_i-\bar\lambda)^2\le0,
\]
with equality only if all the zeros coincide. By \eqref{eq:cm-additivity}, $c_2(p)+c_2\bigl(p^{\adds_n(-1)}\bigr)=c_2(x^n)=0$, so if both polynomials are real-rooted, both have a single $n$-fold zero. The converse is Example~\ref{ex:addinverses}\textup{(a)}.
\end{proof}

\begin{corollary}[Twists of $\adds_n$ with a real-rooted unit]\label{cor:realtwists}
	Let $n\ge2$ and $u\in\P_n^{*}(\R)$. The class $\P_n^{*}(\R)$ is closed under the twist $\conv_{\partial_x,u}$ of $\adds_n$ if and only if $u=c\,(x-\lambda)^n$ with $c\neq0$ and $\lambda\in\R$. In that case, $\bigl(p\conv_{\partial_x,u}q\bigr)(x)=c^{-1}\,\bigl(p\adds_nq\bigr)(x+\lambda)$ for $p,q\in\P_n$.
\end{corollary}
\begin{proof}
	The equivalence is Corollary~\ref{cor:addtwistreal} combined with Proposition~\ref{prop:addrealinverse}. If $u=c\,(x-\lambda)^n$, then $u^{\adds_n(-1)}=c^{-1}(x+\lambda)^n$ has symbol $c^{-1}\ee^{\lambda z}\bmod z^{n+1}$, and \eqref{eq:twisting} reads $p\conv_{\partial_x,u}q=c^{-1}\ee^{\lambda\partial_x}(p\adds_nq)$.
\end{proof}

For $n\ge2$ the unit $u=\ffrac xn$ of the finite difference convolution \eqref{eq:discaddtwist} has simple real zeros, so by Corollary~\ref{cor:realtwists} the class $\P_n^{*}(\R)$ is not closed under it, cf.\ \cite[Remark~1.5]{LR}; for $n=2$, $x^2\conv_{\Delta^+,u}x^2=u^{\adds_2(-1)}=x^2+x+\tfrac12$. By Corollary~\ref{cor:addtwistreal}, the stabilizer of $\P_n^{*}(\R)$ for this product is $u\adds_n\P_n^{*}(\R)$; a class that it does preserve is $\{p\in\P_n^{*}(\R):\ \mesh(p)\ge1\}$, with $u$ on its boundary (Example~\ref{example:discreteadd}).

A twist by a unit that is not real-rooted may still preserve $\P_n^{*}(\R)$, as the Gaussian twist shows.

\begin{proposition}\label{prop:heattwistzeros}
	Let $n\ge2$ and $\tau\in\R$. The class $\P_n^{*}(\R)$ is closed under the convolution $\conv_{\partial_x,H^{[\tau]}_n}$ of Example~\ref{example:heattwist} if and only if $\tau\le0$.
\end{proposition}
\begin{proof}
	By \eqref{eq:heatmult}, the $\adds_n$-inverse of the unit is $H^{[-\tau]}_n$, which is real-rooted if and only if $\tau\le0$. Now apply Corollary~\ref{cor:addtwistreal}.
\end{proof}

Thus:
\begin{itemize}[leftmargin=2em,topsep=2pt,itemsep=1pt]
	\item for $\tau<0$ the convolution preserves real-rootedness, although its unit $H^{[\tau]}_n$ is not real-rooted;
	\item for $\tau>0$ the unit has $n$ simple real zeros, and real-rootedness is not preserved, in agreement with Corollary~\ref{cor:realtwists}: $x^n\conv_{\partial_x,H^{[\tau]}_n}x^n=H^{[-\tau]}_n$. The class that is closed, and equal to its own stabilizer, is the transported class $\mathcal G_\tau\bigl(\P_n^{*}(\R)\bigr) =\{p:\ \mathcal G_{-\tau}p\in\P_n^{*}(\R)\}\subsetneq\P_n^{*}(\R)$ (Lemma~\ref{lem:transporttwist}\textup{(i)} with $T=\mathcal G_\tau$), and the unit lies on its boundary (Remark~\ref{rem:unitlimits}\textup{(b)}).
\end{itemize}

\medskip

\emph{Gaussian differences.} Let $\tau$ and $s\neq0$ be real, and $\varkappa=\tau/s^2$. For $n\le2$ the unit of $\conv_n^{(\tau,s)}$ is real-rooted for every $\varkappa$. The quadratic factor of $b_3$ has discriminant $1-6\varkappa-3\varkappa^2$, so $e_3$ is real-rooted if and only if
\[
\varkappa\in\Bigl[-1-\tfrac{2}{\sqrt3},\,-1+\tfrac{2}{\sqrt3}\Bigr]\approx[-2.1547,\,0.1547].
\]
By \eqref{eq:heatumbral} and Corollary~\ref{cor:addtwistreal}, $\P_n^{*}(\R)$ is closed under $\conv_n^{(\tau,s)}$ if and only if $b_n^{\adds_n(-1)}$ is real-rooted. When the unit is real-rooted and $n\ge2$, Corollary~\ref{cor:realtwists} shows that this happens only if $b_n=c\,x^n$, because $b_n(0)=0$. For $n=2$ this singles out $\varkappa=1$, where $b_2=x^2$ and the convolution is a multiple of $\adds_2$; for $n=3$ it never happens. Hence, for $n=3$ and $\varkappa$ in the interval above, the unit is real-rooted and $\P_3^{*}(\R)$ is not preserved. For $\varkappa$ outside that interval, the unit is not real-rooted, and by Propositions~\ref{prop:unittest} and~\ref{prop:stabiliser} no real-rooted class satisfies the hypotheses of the unit test or is a full stabilizer for $\conv_3^{(\tau,s)}$. Nevertheless, $\P_3^{*}(\R)$ is preserved for some of these $\varkappa$: from \eqref{eq:heatunit}, with $s=1$,
\[
b_3^{\adds_3(-1)}=x^3+3(1-\varkappa)x^2+(3\varkappa^2-9\varkappa+4)x+6\varkappa^2-8\varkappa+2 .
\]
The discriminant of this cubic is
\[
-\bigl(27\varkappa^6-54\varkappa^4-108\varkappa^3+135\varkappa^2-36\varkappa+4\bigr).
\]
The Sturm sequence of the polynomial in brackets has four sign variations at $-\infty$ and two at $+\infty$, and its last remainder is a nonzero constant. Since this polynomial is positive at $\varkappa=0$, negative at $\varkappa=1$, and positive at $\varkappa=2$, its two real roots $\varkappa_-\approx0.6596$ and $\varkappa_+\approx1.6958$ are simple. Thus the inverse is real-rooted precisely for $\varkappa\in[\varkappa_-,\varkappa_+]$.

\subsection{The Lagrange case: multiplicative convolutions} \label{sec:simplenodes}

For simple nodes the eigenpolynomials diagonalize the convolution. The product weights are $\omega'(\alpha_k)$, and the coefficients of the unit in this basis are their reciprocals. Thus all the examples below are conjugate to $\muls_n=\conv_{x\partial_x,(x-1)^n}$ (Corollary~\ref{cor:twocasesconjugate}). What changes is the basis. As in Section~\ref{sec:confluent cases}, we first list the convolutions, with their operators, kernels, nodes and units. Then we describe how they are related to each other: a product diagonal in the monomials is a twist of $\muls_n$, and for the other examples we exhibit the change of basis. Finally, we discuss their behavior with respect to zeros.

\begin{table}[tp]
	\scriptsize
	\setlength{\tabcolsep}{2.5pt}
	\renewcommand{\arraystretch}{1.5}
	\begin{tabular}{@{}>{\raggedright\arraybackslash}p{2.35cm}>{\raggedright\arraybackslash}p{0.7cm}>{\raggedright\arraybackslash}p{2.6cm}>{\raggedright\arraybackslash}p{3.05cm}>{\raggedright\arraybackslash}p{1.55cm}>{\raggedright\arraybackslash}p{1.85cm}>{\raggedright\arraybackslash}p{3.0cm}@{}}
		\toprule
		\emph{Lagrange case} & Ex. & $D$ & $\psi_z$ & nodes &  $\psi_{\alpha_k}$ & unit $e_n$\\
		\midrule
		multiplicative & \ref{example:mult} & $x\partial$ & $x^{z}$ & $k$ & $x^k$ & $\dfrac{(x-1)^n}{n!}$\\[6pt]
		$\mfq$-multiplicative & \ref{example:qmult} & $x\,\mathfrak d_\mfq$ & $x^{\log_\mfq(1-z)}$ & $1-\mfq^k$ & $x^k$ & $\dfrac{\mfq^{-\binom n2}}{(\mfq;\mfq)_n}\prod_{i<n}(x-\mfq^i)$\\[6pt]
		discrete mult.\ (a) & \ref{example:discretemult} & $\Delta^{+}\!\circ x$ & $\dfrac{\Gamma(x+z)}{\Gamma(x+1)}$ & $k+1$ & $(x+1)_k$ & $\dfrac{(-1)^n}{n!}\,C_n(-x{-}1;-1)$\\[6pt]
		discrete mult.\ (b) & \ref{example:discretemultdirect} & $-x\Delta^{-}$ & $\dfrac{\Gamma(x+1)}{\Gamma(x+1+z)}$ & $-k$ & $\ffrac{x}{k}$ & $\dfrac{1}{n!}\,C_n(x;1)$\\[6pt]
		Jacobi, $\alpha,\beta>-1$ & \ref{example:jacobi} & $(1-x^2)\partial^2$ $+\bigl(\beta{-}\alpha{-}(c{+}1)x\bigr)\partial$ & $\pFq{2}{1}{-\sigma,\,\sigma{+}c}{\alpha+1}{\frac{1-x}{2}}$ & $-k(k{+}c)$ & $\dfrac{k!\,P^{(\alpha,\beta)}_k}{(\alpha+1)_k}$ & $\dfrac{1}{n!\,(\alpha+1)_n}\Bigl(\dfrac{1-x}{2}\Bigr)^{n}$\\[6pt]
		Laguerre, $\gamma>-1$ & \ref{example:laguerre} & $x\partial^2+(\gamma{+}1{-}x)\partial$ & $\pFq{1}{1}{z}{\gamma+1}{x}$ & $-k$ & $\dfrac{k!\,L^{(\gamma)}_k}{(\gamma+1)_k}$ & $\dfrac{x^n}{n!\,(\gamma+1)_n}$\\[6pt]
		Hermite, $\tau>0$ & \ref{example:hermite} & $D^{\mathrm B}_\tau=x\partial-\tau\partial^2$ & $\bigl(\tfrac\tau2\bigr)^{z/2}H_z\bigl(\tfrac{x}{\sqrt{2\tau}}\bigr)$ & $k$ & $H^{[\tau]}_k$ & $\dfrac{1}{n!}\,\mathcal G_\tau(x-1)^n$\\
		\bottomrule
	\end{tabular}
	\medskip
	\caption{Input data of the examples in the Lagrange case, with $0\le k\le n$ and $\partial=\partial_x$; the second column gives the number of the example, and the sixth column lists the eigenpolynomials $\psi_{\alpha_k}$. Here $\Delta^{\pm}$ are the forward and backward differences, $\Delta^{+}\!\circ x$ is the operator $g\mapsto\Delta^{+}(xg)$, $\mathfrak d_\mfq$ is normalized as in Table~\ref{tab:examples-taylor}, and $C_n(\cdot\,;s)$ is the Charlier polynomial. For the Hermite row, $\mathcal G_\tau=\exp\bigl(-\frac\tau2\partial^2\bigr)$, $H^{[\tau]}_k=\mathcal G_\tau x^k$, and $H_z$ is the Hermite function. For the Jacobi row, $c=\alpha+\beta+1$ and $\sigma=\sigma(z)$ is either root of $-\sigma(\sigma+c)=z$.}\label{tab:examples-lagrange}
\end{table}

\subsubsection{The convolutions}

\begin{example}[Finite free multiplicative convolution $\boxtimes_n$]\label{example:mult}
	Take $D=x\partial_x$ and $\psi_z(x)=x^{z}$, $x>0$. On $\P_n$ the nodes are $\alpha_k=k$, $0\le k\le n$, with $\psi_k=x^k$, and
	\begin{equation}\label{eq:wmult}
		\omega(z)=\prod_{k=0}^n(z-k), \qquad \omega'(k)=(-1)^{n-k}\,k!\,(n-k)!, \qquad e_n=\sum_{k=0}^n\frac{(-1)^{n-k}x^k}{k!\,(n-k)!}=\frac{(x-1)^n}{n!},
	\end{equation}
	in agreement with Example~\ref{ex:eulercoherent}. For $p=\sum_kp_kx^k$ and $q=\sum_kq_kx^k$, \eqref{eq:hadamard} gives
	\[
	p\conv_nq=\sum_{k=0}^{n}(-1)^{n-k}\,k!\,(n-k)!\,p_k\,q_k\,x^k=n!\,\bigl(p\muls_nq\bigr),
	\]
	where $\muls_n=\conv_{x\partial_x,(x-1)^n}$ is the finite free multiplicative convolution of \cite{MSS} (Example~\ref{ex:euler}). The realization of $\muls_n$ through $x\partial_x$ appears in \cite{Mir}; see also \cite[\S2.2]{AGVP}.
\end{example}

\begin{example}[Finite free $\mfq$-multiplicative convolution $\boxtimes_{n,\mfq}$]\label{example:qmult}
	In the notation of Example~\ref{example:qadd}, take
	\[
	D=x\,\mathfrak d_\mfq, \qquad \psi_z(x)=x^{\log_\mfq(1-z)}\quad(x>0,\ |z|<1), \qquad \alpha_k=1-\mfq^k .
	\]
	Since $x\mathfrak d_\mfq\,x^{\gamma}=(1-\mfq^{\gamma})x^{\gamma}$, we have $D\psi_z=z\psi_z$, and $\psi_{\alpha_k}=x^k$. Splitting $\mfq^j-\mfq^k$ at $j=k$,
	\begin{equation*}\label{eq:wqmult}
		\omega'(\alpha_k)=\prod_{j\neq k}(\mfq^{j}-\mfq^{k}) =(-1)^{n-k}\,\mfq^{\,kn-\binom{k+1}{2}}\, \qraising{\mfq}{\mfq}{k}\,\qraising{\mfq}{\mfq}{n-k} ,
	\end{equation*}
	and, by the $\mfq$-binomial theorem,
	\begin{equation}\label{eq:qunit}
		\qraising{\mfq}{\mfq}{n}\,e_n(x) =\sum_{k=0}^{n}(-1)^{n-k}\frac{\mfq^{\binom{k+1}{2}-kn}\qraising{\mfq}{\mfq}{n}}{\qraising{\mfq}{\mfq}{k}\qraising{\mfq}{\mfq}{n-k}}x^k =\mfq^{-\binom n2}\prod_{i=0}^{n-1}\bigl(x-\mfq^{i}\bigr)=:\widetilde u_\mfq(x).
	\end{equation}
    So the unit has zeros $1,\mfq,\dots,\mfq^{n-1}$, the $\mfq$-analog of the $n$-fold zero of $(x-1)^n$, with $\lmesh=\mfq^{-1}$. Equivalently, $\widetilde u_\mfq(x)=(-1)^n\,\pQq{1}{0}{\mfq^{-n}}{-}{\mfq}{\mfq x}$, a terminating basic hypergeometric series. Normalizing $\boxtimes_{n,\mfq}:=\qraising{\mfq}{\mfq}{n}^{-1}\conv_n=\conv_{x\mathfrak d_\mfq,\widetilde u_\mfq}$ we obtain the $\mfq$-multiplicative convolution studied in \cite{Lam,MFMPq}. The weights of $\boxtimes_{n,\mfq}$ are $(-1)^{n-k}\mfq^{kn-\binom{k+1}{2}}\binom{n}{k}_{\mfq}^{-1}$; they converge to $(-1)^{n-k}\binom nk^{-1}$ as $\mfq\to1$, so $\boxtimes_{n,\mfq}$ tends to $\muls_n$.

Using Theorem~\ref{thm:phi}, the step-down map is a $\mfq$-polar derivative. With $[n]_\mfq:=(1-\mfq^n)/(1-\mfq)$ and $\mathcal D_{0,\mfq}\,p:=[n]_\mfq\,p-x\,\mathcal D_\mfq p$,
		\[
		p\boxtimes_{n,\mfq}\widetilde u_{\mfq,n-1}=-\frac{1}{[n]_\mfq}\,\mathcal D_{0,\mfq}\,p ,
		\]
		which tends to \eqref{eq:mssmult} as $\mfq\to1$.
\end{example}

\emph{Two discrete analogs.} For $L=\partial_x$ the formal adjoint with respect to the standard inner product on $L^2(\R;dx)$ is $L^\dagger=-L$, and for $L=-x\partial_x$ it is $L^\dagger=I-L$. By \eqref{eq:affineinvariance}, passing to the adjoint preserves $\adds_n$ with unit $x^n$ and $\muls_n$ with unit $(x-1)^n$. Now replace $\partial_x$ in $-x\partial_x$ by the backward difference $\Delta^-f(x):=f(x)-f(x-1)$. Summation by parts on $\Z$ gives
\[
L=-x\Delta^-,\qquad L^\dagger=\Delta^+\!\circ x,\qquad (L^\dagger g)(x)=(x+1)g(x+1)-xg(x).
\]
By Corollary~\ref{cor:changegen}\textup{(ii)}, two operators that induce the same convolution must commute. Since $(LL^\dagger-L^\dagger L)x=1$, the two operators induce distinct convolutions on $\P_n$ for every $n\ge1$.

\begin{example}[Discrete multiplicative convolution \textup{(a)}: the adjoint construction]\label{example:discretemult}
	Take
	\[
	D=L^\dagger=\Delta^+\!\circ x, \qquad \psi_z(x)=\frac{\Gamma(x+z)}{\Gamma(x+1)}\quad(x\ge0,\ \operatorname{Re}z>0), \qquad \alpha_k=k+1,\quad 0\le k\le n .
	\]
	Indeed, $D\psi_z=\frac{\Gamma(x+z)}{\Gamma(x+1)}\bigl[(x+z)-x\bigr]=z\,\psi_z$, and $\psi_{k+1}(x)=(x+1)_k$. The node set is a shift of that of Example~\ref{example:mult}, so the weights are those of \eqref{eq:wmult},
	\begin{equation}\label{eq:wdisc}
		\omega'(k+1)=(-1)^{n-k}\,k!\,(n-k)!,
	\end{equation}
	and
	\begin{equation}\label{eq:ex14unit}
		e_n(x)=\frac{1}{n!}\sum_{k=0}^{n}(-1)^{n-k}\binom{n}{k}(x+1)_{k} =\frac{(-1)^n}{n!}\,C_n(-x-1;-1),
	\end{equation}
	where
	\[
	C_n(y;s):=\sum_{k=0}^n\binom nk\,\ffrac{y}{k}\Bigl(-\frac1s\Bigr)^{k},
	\]
	is the Charlier polynomial.
\end{example}

\begin{example}[Discrete multiplicative convolution \textup{(b)}: the direct construction]\label{example:discretemultdirect}
	Take
	\[
	D=L=-x\,\Delta^{-}, \qquad \psi_z(x)=\frac{\Gamma(x+1)}{\Gamma(x+1+z)}\quad(x\in\R\setminus\Z,\ z\in\C), \qquad \alpha_k=-k,\quad 0\le k\le n .
	\]
	Here $D\psi_z=z\,\psi_z$, $\psi_{-k}(x)=\ffrac xk$, and
	\begin{equation}\label{eq:wdisc2}
		\omega'(-k)=(-1)^{k}\,k!\,(n-k)!, \qquad e_n(x)=\frac{1}{n!}\sum_{k=0}^{n}(-1)^k\binom{n}{k}\ffrac{x}{k}=\frac{1}{n!}\,C_n(x;1).
	\end{equation}
\end{example}

\emph{Classical orthogonal polynomials.} The Jacobi, Laguerre, and Hermite differential operators provide three more simple-node examples. We use $\lambda_k$ for the eigenvalue in degree $k$.

\begin{example}[Jacobi convolution]\label{example:jacobi}
	Fix $\alpha,\beta>-1$, put $c:=\alpha+\beta+1$, and take
	\[
	D=(1-x^2)\partial_x^2+\bigl[\beta-\alpha-(\alpha+\beta+2)x\bigr]\partial_x, \qquad \lambda_k=-k(k+c),\quad 0\le k\le n .
	\]
	The nodes are distinct, since $\lambda_k-\lambda_j=(j-k)(j+k+c)$ and $c>-1$. For $z=-\sigma(\sigma+c)$ we have $(-\sigma)_m(\sigma+c)_m=\prod_{i<m}(z-\lambda_i)=\omega_{m-1}(z)$, so the hypergeometric function
	\begin{equation}\label{eq:jacobikernel}
		\psi_z(x):=\pFq{2}{1}{-\sigma,\ \sigma+c}{\alpha+1}{\frac{1-x}{2}} =\sum_{m=0}^{\infty}\omega_{m-1}(z)\,\frac{1}{m!\,(\alpha+1)_m}\Bigl(\frac{1-x}{2}\Bigr)^{m}, \qquad |1-x|<2,
	\end{equation}
	is an entire function of $z$, and the hypergeometric differential equation gives $D\psi_z=z\,\psi_z$. At the nodes the series terminates, and $\psi_{\lambda_k}=\frac{k!}{(\alpha+1)_k}\,P_k^{(\alpha,\beta)}$ in terms of the Jacobi polynomials. The series \eqref{eq:jacobikernel} is the Newton series of $\psi_z$, so, by Proposition~\ref{prop:newtonkernel}\textup{(ii)},
	\[
	e_n(x)=\frac{1}{n!\,(\alpha+1)_n}\Bigl(\frac{1-x}{2}\Bigr)^n , \qquad \omega'(\lambda_k)=(-1)^k\,k!\,(n-k)!\,(k+c)_k\,(2k+c+1)_{n-k}.
	\]
	For $p=\sum_kp_kP_k^{(\alpha,\beta)}$ and $q=\sum_kq_kP_k^{(\alpha,\beta)}$, \eqref{eq:hadamard} gives
	\[
	p\conv_nq=\sum_{k=0}^n\frac{(\alpha+1)_k}{k!}\,\omega'(\lambda_k)\,p_k\,q_k\,P_k^{(\alpha,\beta)}.
	\]
	The unit has an $n$-fold zero at $1$, the common endpoint of $[-1,1]$ and $[1,\infty)$. The Legendre convolution is the case $\alpha=\beta=0$.

    	For the degree lowering of Theorem~\ref{thm:phi}, with $L^{[1]}_\alpha:=(x-1)\partial_x^2+(\alpha+1)\partial_x$ and $\mathcal D_1p:=np-(x-1)p'$,
	\[
	D+n(n+c)\,I=-2\,L^{[1]}_\alpha+\mathcal D_1\circ\bigl((x-1)\partial_x+n+c\bigr).
	\]

    Further properties of this convolution are the object of a forthcoming paper in preparation.
\end{example}

\begin{example}[Laguerre convolution]\label{example:laguerre}
	Fix $\gamma>-1$ and take
	\[
	D=x\partial_x^2+(\gamma+1-x)\partial_x, \qquad \psi_z(x)=\pFq{1}{1}{z}{\gamma+1}{x}=\sum_{m=0}^\infty(z)_m\,\frac{x^m}{m!\,(\gamma+1)_m}, \qquad \lambda_k=-k .
	\]
	The kernel is entire in $z$ and $x$, the confluent hypergeometric equation gives $D\psi_z=z\,\psi_z$, and $\psi_{-k}=\frac{k!}{(\gamma+1)_k}L_k^{(\gamma)}$. Since $(z)_m=\omega_{m-1}(z)$, the series is again a Newton series, and
	\[
	e_n(x)=\frac{x^n}{n!\,(\gamma+1)_n}, \quad \omega'(-k)=(-1)^k\,k!\,(n-k)! , \quad p\conv_nq=\sum_{k=0}^n(-1)^k\,(n-k)!\,(\gamma+1)_k\,p_k\,q_k\,L_k^{(\gamma)}
	\]
	for $p=\sum_kp_kL_k^{(\gamma)}$ and $q=\sum_kq_kL_k^{(\gamma)}$. Note that $D=L_\gamma-x\partial_x$, and that the unit coincides with that of the rectangular convolution of Example~\ref{example:rectangular} with $\beta=\gamma$, although one convolution belongs to the Lagrange case and the other to the Taylor case: the unit alone carries no information on the algebra. Using Theorem~\ref{thm:phi} we get that $D-\lambda_nI$ is the sum of a degree-lowering operator and a polar derivative, $L_\gamma+\mathcal D_0$. Thus, we have the identity
		\[
		n(n+\gamma)\;p\conv_{D,x^n}x^{n-1} =n(n+\gamma)\;p\adds_n^\gamma x^{n-1}-n\;p\muls_n(x-1)^{n-1}.
		\]
\end{example}

\begin{example}[The Hermite convolution: a conjugate of $\muls_n$]\label{example:hermite}
	In Examples~\ref{example:heattwist} and~\ref{example:heatdelta} the heat flow $\mathcal G_\tau$ of \eqref{eq:heatfamily} entered through the unit. Here it moves the operator. Since $\mathcal G_\tau$ commutes with $\partial_x$ and $\mathcal G_\tau\,x\,\mathcal G_\tau^{-1}=x-\tau\partial_x$,
	\[
	D_\tau^{\mathrm B}:=\mathcal G_\tau(x\partial_x)\mathcal G_\tau^{-1} =x\partial_x-\tau\partial_x^2, \qquad D^{\mathrm B}_\tau H^{[\tau]}_k=k\,H^{[\tau]}_k ,
	\]
	the Hermite operator. The nodes $\alpha_k=k$ and the weights \eqref{eq:wmult} are those of Example~\ref{example:mult}; only the eigenbasis has changed, from $\{x^k\}$ to $\{H^{[\tau]}_k\}$:
	\begin{equation}\label{eq:heatbochner}
		\Bigl(\sum_ka_kH^{[\tau]}_k\Bigr)\conv_n\Bigl(\sum_kb_kH^{[\tau]}_k\Bigr) =\sum_{k=0}^n\omega'(k)\,a_kb_k\,H^{[\tau]}_k , \qquad e_n=\frac{1}{n!}\,\mathcal G_\tau(x-1)^n=\frac{1}{n!}\,H^{[\tau]}_n(x-1).
	\end{equation}
	For $\tau>0$, a kernel in the sense of Section~\ref{sec:ana-properties} is supplied by the Hermite function $H_\nu$, the solution of $H_\nu''-2yH_\nu'+2\nu H_\nu=0$ that is entire in $\nu$ and $y$ and reduces to the Hermite polynomial $H_k$ for $\nu=k\in\N$:
	\begin{equation*}\label{eq:hermkernel}
		\psi_z(x):=\Bigl(\frac\tau2\Bigr)^{z/2}H_z\Bigl(\frac{x}{\sqrt{2\tau}}\Bigr), \qquad D^{\mathrm B}_\tau\psi_z=z\,\psi_z , \qquad \psi_k=H^{[\tau]}_k .
	\end{equation*}
	For $\tau=\frac12$, omitting the gauge factor $(\tau/2)^{z/2}$ gives the kernel $H_z(x)$ of $x\partial_x-\frac12\partial_x^2$, with $\psi_k=H_k$, unit $\frac1{n!}H_n\bigl(x-\frac12\bigr)$ and product $\sum_k(-1)^{n-k}k!\,(n-k)!\,p_kq_kH_k$ for $p=\sum_kp_kH_k$, $q=\sum_kq_kH_k$; by Corollary~\ref{cor:gauge}, it is a twist of \eqref{eq:heatbochner}.

	As for the Laguerre convolution of Example~\ref{example:laguerre}, Theorem~\ref{thm:phi} shows that $D^{\mathrm B}_\tau-\lambda_nI$, with $\lambda_n=n$, is the sum of a degree-lowering operator and a polar derivative: $D^{\mathrm B}_\tau-nI=-(\tau\partial_x^2+\mathcal D_0)$.
\end{example}

The data of all these examples is collected in Table~\ref{tab:examples-lagrange}.

\medskip

\emph{Invertible elements and inverses.} By Corollary~\ref{cor:lagrange-inverse}, a polynomial is invertible if and only if all its coefficients in the eigenbasis are nonzero. For $\muls_n$ the eigenbasis is $\{x^k\}$: a polynomial $p=\sum_kp_kx^k\in\P_n$ is $\muls_n$-invertible if and only if all its $n+1$ coefficients are nonzero; in particular, every polynomial of degree $n$ whose zeros are nonzero and of one sign is invertible. By \eqref{eq:ssnorm},
\begin{equation}\label{eq:multinverse}
	[x^k]\,p^{\muls_n(-1)}=\binom nk^{2}\frac{1}{p_k}, \qquad 0\le k\le n .
\end{equation}
For instance, $\bigl((x-a)^n\bigr)^{\muls_n(-1)}=(x-1/a)^n$ for $a\neq0$. Moreover, $\muls_n$-multiplication by $(x-b)^n$, $b\neq0$, is a dilation: by \eqref{eq:ssnorm},
\begin{equation}\label{eq:multdilation}
	\bigl(p\muls_n(x-b)^n\bigr)(x)=b^{\,n}\,p(x/b),\qquad p\in\P_n .
\end{equation}
The product $\boxtimes_{n,\mfq}$ is also diagonal in the monomial basis, with identity $\widetilde u_\mfq$, see \eqref{eq:qunit}; hence it has the same invertible elements, and
\[
[x^k]\,p^{\boxtimes_{n,\mfq}(-1)}=\frac{\bigl([x^k]\widetilde u_\mfq\bigr)^2}{p_k}, \qquad 0\le k\le n .
\]

\subsubsection{Interconnections}

\begin{table}[tb]
	\footnotesize
	\setlength{\tabcolsep}{3pt}
	\renewcommand{\arraystretch}{1.35}
	\begin{tabular}{@{}>{\raggedright\arraybackslash}p{2.5cm}>{\raggedright\arraybackslash}p{2.4cm}>{\raggedright\arraybackslash}p{4.3cm}>{\raggedright\arraybackslash}p{2.3cm}>{\raggedright\arraybackslash}p{3.6cm}@{}}
		\toprule
		\emph{Lagrange case} & relation to the model & mechanism & zeros of the unit & classes\\
		\midrule
		multiplicative & --- & --- & $1$, $n$-fold & $\lmesh=1$; $\P_n^{*}(\R)\muls_n\mathcal S_n\subseteq\P_n^{*}(\R)$, \eqref{eq:modelpreservation}\\
		$\mfq$-multiplicative & twist by $\widetilde u_\mfq$ & commuting operators $x\partial$, $x\mathfrak d_\mfq$ (Corollary~\ref{cor:qmulttwist}) & $1,\mfq,\dots,\mfq^{n-1}$ & $\lmesh=\mfq^{-1}$; $\mathcal S_n$ not preserved (Remark~\ref{cor:qmultnotclosed})\\
		discrete mult.\ (a) & conjugate & $x^k\mapsto(x+1)_k$ (Proposition~\ref{prop:varumbral}) & non-real zeros for $2\le n\le11$ & fails the unit test (Proposition~\ref{prop:unitanotreal})\\
		discrete mult.\ (b) & conjugate & $x^k\mapsto\ffrac{x}{k}$ (Proposition~\ref{prop:varumbral}) & real, simple, positive & $\mesh>1$ (Remark~\ref{rem:charliermesh})\\
		Jacobi & conjugate & $E_k\mapsto E_k$ (Corollary~\ref{cor:twocasesconjugate}\textup{(i)}) & $1$, $n$-fold & endpoint of $[-1,1]$ and of $[1,\infty)$\\
		Laguerre & conjugate & $E_k\mapsto E_k$ (Corollary~\ref{cor:twocasesconjugate}\textup{(i)}) & $0$, $n$-fold & same unit as the rectangular convolution\\
		Hermite, $\tau>0$ & conjugate, nodes matched & $\mathcal G_\tau$, by \eqref{eq:conjpair} & $1+\sqrt\tau\,\xi_j$, simple & $\mathcal A_\tau\conv_n\mathcal B_\tau\subseteq\mathcal A_\tau$; $e_n\in\partial\mathcal B_\tau$\\
		\bottomrule
	\end{tabular}
	\medskip
	\caption{Relation of the examples of Table~\ref{tab:examples-lagrange} to their model $\muls_n=\conv_{x\partial,(x-1)^n}$, up to the scalar normalizations of \eqref{eq:scale-unit}, and zeros of their units; statements about zeros are for $n\ge2$. ``Twist'' and ``conjugate'' have the same meaning as in Table~\ref{tab:relations-taylor}; ``nodes matched'' means that the conjugating isomorphism intertwines the operators of Table~\ref{tab:examples-lagrange} themselves. Here $\xi_1,\dots,\xi_n$ are the zeros of the Hermite polynomial $\mathrm{He}_n$, and $\mathcal A_\tau=\mathcal G_\tau\bigl(\P_n^{*}(\R)\bigr)$ and $\mathcal B_\tau=\mathcal G_\tau(\mathcal S_n)$ are the classes of Section~\ref{sec:zerosformultiplicative}.}\label{tab:relations-lagrange}
\end{table}

By Corollary~\ref{cor:twocasesconjugate}\textup{(i)}, all the convolutions above are linearly conjugate to one another: a conjugating map sends the primitive idempotents of one product, which are the components of its identity in the eigenbasis, to those of the other. For the two discrete analogs one can take umbral maps. Both convolutions are Hadamard products with the weights of $\muls_n$, up to the constant $(-1)^n$ in case \textup{(b)}, but in the bases $\{(x+1)_k\}$ and $\{\ffrac xk\}$ instead of $\{x^k\}$.

\begin{proposition}\label{prop:varumbral}
	Let $V,U\in\operatorname{GL}(\P_n)$ be the umbral maps $V(x^k)=(x+1)_k$ and $U(x^k)=\ffrac xk$, and let $\conv^{(a)}_n$ and $\conv^{(b)}_n$ be the convolutions of Examples~\ref{example:discretemult} and~\ref{example:discretemultdirect}. For $p,q\in\P_n$,
	\[
	V(p)\conv^{(a)}_nV(q)=n!\,V\bigl(p\muls_nq\bigr), \qquad U(p)\conv^{(b)}_nU(q)=(-1)^n\,n!\,U\bigl(p\muls_nq\bigr).
	\]
	Consequently:
	\begin{enumerate}[label=\textup{(\roman*)},topsep=2pt,itemsep=2pt]
		\item the units are $e^{(a)}_n=V\bigl((x-1)^n\bigr)/n!$ and $e^{(b)}_n=(-1)^nU\bigl((x-1)^n\bigr)/n!$;
		\item $V\bigl(\P_n^{*}(\R)\bigr)\conv^{(a)}_nV(\mathcal S_n)\subseteq V\bigl(\P_n^{*}(\R)\bigr)$ and $U\bigl(\P_n^{*}(\R)\bigr)\conv^{(b)}_nU(\mathcal S_n)\subseteq U\bigl(\P_n^{*}(\R)\bigr)$; moreover, $V(\mathcal S_n)$ is closed under $\conv^{(a)}_n$ and $U(\mathcal S_n)$ under $\conv^{(b)}_n$;
		\item the map $W:=V\circ U^{-1}$, $W(\ffrac xk)=(x+1)_k$, satisfies $W\bigl(p\conv^{(b)}_nq\bigr)=(-1)^n\,W(p)\conv^{(a)}_nW(q)$.
	\end{enumerate}
\end{proposition}
\begin{proof}
	Write $p=\sum_ka_kx^k$ and $q=\sum_kb_kx^k$. By \eqref{eq:hadamard} and \eqref{eq:wdisc},
	\[
	V(p)\conv^{(a)}_nV(q)=\sum_{k=0}^n(-1)^{n-k}k!\,(n-k)!\,a_kb_k\,(x+1)_k =n!\,V\bigl(p\muls_nq\bigr),
	\]
	by \eqref{eq:ssnorm}. The second identity is proved in the same way, using \eqref{eq:wdisc2} and $(-1)^k=(-1)^n(-1)^{n-k}$. 
    
    Thus $T_a:=V/n!$ and $T_b:=(-1)^nU/n!$ are the conjugating maps from $\muls_n$ to $\conv_n^{(a)}$ and $\conv_n^{(b)}$, respectively. Since conjugating maps send identities to identities, this proves (i). Part (ii) follows from Lemma~\ref{lem:transporttwist}\textup{(i)}, from \eqref{eq:modelpreservation} and from the fact that $\mathcal S_n$ is closed under $\muls_n$ \cite[\S5.5]{RS} (the scalar factors do not affect the zero-defined classes in (ii)). Part (iii) follows from the two displayed identities.
\end{proof}

For the Jacobi and Laguerre convolutions, the normalized eigenpolynomials give the primitive idempotents, hence an explicit algebraic identification with $\muls_n$. For the Hermite convolution the conjugating map is the heat operator $\mathcal G_\tau$.

Indeed, by Proposition~\ref{prop:intertwiner}, for a cyclic pair $(D,e)$ and $T\in\operatorname{GL}(\P_n)$,
\begin{equation}\label{eq:conjpair}
	p\conv_{TDT^{-1},\,Te}\,q=T\bigl(T^{-1}p\conv_{D,e}T^{-1}q\bigr), \qquad p,q\in\P_n ,
\end{equation}
and the two pairs have the same nodes. The pair of Example~\ref{example:hermite} is obtained in this way from the pair $(x\partial_x,(x-1)^n/n!)$ of Example~\ref{example:mult}, with $T=\mathcal G_\tau$; hence its convolution is $p\conv_nq=n!\,\mathcal G_\tau\bigl(\mathcal G_{-\tau}p\muls_n\mathcal G_{-\tau}q\bigr)$: this is the Schur--Szeg\H o composition written in the generalized Hermite basis.

A twist is a closer relation. Recall that, for a polynomial $u$ with all coefficients nonzero, the twist of $\muls_n$ by $u$ is $\conv_{x\partial_x,u}$, the product that is diagonal in the monomial basis and has identity $u$ (Proposition~\ref{prop:twisting}). Both $\muls_n$ and $\boxtimes_{n,\mfq}$ are diagonal in the monomial basis. They are the same product up to a twist.

\begin{corollary}\label{cor:qmulttwist}
	With $\widetilde u_\mfq$ as in \eqref{eq:qunit},
	\[
	\boxtimes_{n,\mfq}=\conv_{x\mathfrak d_\mfq,\,\widetilde u_\mfq}=\conv_{x\partial_x,\,\widetilde u_\mfq}, \qquad [x^k]\bigl(p\boxtimes_{n,\mfq}q\bigr)=\frac{[x^k]p\;[x^k]q}{[x^k]\widetilde u_\mfq},
	\]
	and $p\boxtimes_{n,\mfq}q=p\muls_nq\muls_n\widetilde u_\mfq^{\,\muls_n(-1)}$. Thus $\muls_n$ and $\boxtimes_{n,\mfq}$ are twists of each other: both are convolutions of $x\partial_x$ and of $x\mathfrak d_\mfq$, and $x\mathfrak d_\mfq$ is $\muls_n$-multiplication by the generator of Example~\ref{ex:readmult}\textup{(c)}. Consequently, $\operatorname{St}_{\boxtimes_{n,\mfq}}(\mathcal A) =\widetilde u_\mfq\muls_n\operatorname{St}_{\muls_n}(\mathcal A)$ for every $\mathcal A\subseteq\P_n$; in particular, $\P_n^{*}(\R)\boxtimes_{n,\mfq}\bigl(\widetilde u_\mfq\muls_n\mathcal S_n\bigr) \subseteq\P_n^{*}(\R)$.
\end{corollary}
\begin{proof}
	The operators $x\partial_x$ and $x\mathfrak d_\mfq$ are diagonal in the monomial basis, so they commute. Theorem~\ref{prop:commtwist}, applied to the cyclic pairs $(x\partial_x,(x-1)^n)$ and $(x\mathfrak d_\mfq,\widetilde u_\mfq)$, gives the twist formula; since the twist of $\muls_n$ by $\widetilde u_\mfq$ is $\conv_{x\partial_x,\widetilde u_\mfq}$ (Proposition~\ref{prop:twisting}), this gives $\conv_{x\mathfrak d_\mfq,\widetilde u_\mfq}=\conv_{x\partial_x,\widetilde u_\mfq}$. The coefficient formula follows from the twist formula and \eqref{eq:ssnorm}. The last assertion is Lemma~\ref{lem:transporttwist}\textup{(ii)} and \eqref{eq:modelpreservation}.
\end{proof}

The other convolutions of this subsection are conjugate to $\muls_n$, but they are not twists of it.

\begin{remark}[Conjugate, but not twists]\label{rem:multnotwist}
	Let $(D,e_n)$ be a cyclic pair of the Lagrange case. By Theorem~\ref{prop:commtwist}, the convolution $\conv_{D,e_n}$ is a twist of $\muls_n=\conv_{x\partial_x,(x-1)^n}$, for this or for any other choice of the units, if and only if $D$ commutes with $x\partial_x$ on $\P_n$. Since $x\partial_x$ has the simple eigenvalues $0,1,\dots,n$, with eigenvectors $x^k$, this happens if and only if every monomial $x^k$, $0\le k\le n$, is an eigenvector of $D$, that is, if and only if $\conv_{D,e_n}$ is diagonal in the monomial basis. For $n\ge2$ this fails for the two discrete analogs of $\muls_n$, for the Jacobi and Laguerre convolutions, and for the Hermite convolution of Example~\ref{example:hermite} with $\tau\neq0$: their eigenpolynomials of degree $2$ are $(x+1)(x+2)$, $x(x-1)$, $P_2^{(\alpha,\beta)}$, $L_2^{(\gamma)}$ and $H_2^{[\tau]}=x^2-\tau$, and each of them has two distinct zeros. These convolutions are related to $\muls_n$ only by conjugating maps, which do not preserve the eigenbasis.
\end{remark}

The argument of Remark~\ref{rem:multnotwist} applies to any two cyclic pairs of the Lagrange case: their convolutions are twists of each other if and only if the two operators have the same eigenvectors in $\P_n$, up to scalar factors. Thus the twists of each of the convolutions above are the products that are diagonal in their eigenbases; see also Table~\ref{tab:relations-lagrange}. In particular, for $n\ge2$, Hermite convolutions with different values of $\tau$ are not twists of each other.

\subsubsection{Zeros in the Lagrange case}\label{sec:zerosformultiplicative}

The convolutions above are isomorphic as algebras, but they behave differently with respect to zeros. As in Section~\ref{sec:confluent cases}, a conjugating map $T$ transports the statements \eqref{eq:modelpreservation} for $\muls_n$ to the classes $T\bigl(\P_n^{*}(\R)\bigr)$ and $T(\mathcal S_n)$ (Lemma~\ref{lem:transporttwist}\textup{(i)}), and a twist by $u$ keeps $\mathcal S_n$ closed if and only if $u^{\muls_n(-1)}\in\mathcal S_n$ (Lemma~\ref{lem:transporttwist}\textup{(ii)}).

\medskip

\emph{Twists of $\muls_n$.} When the unit of a twist lies in $\mathcal S_n$ and does not vanish at the origin, this test has a complete answer.

\begin{proposition}\label{prop:multrealinverse}
	Let $n\ge2$ and let $p\in\mathcal S_n$ with $p(0)\neq0$. Then $p^{\muls_n(-1)}$ is real-rooted if and only if $p=c\,(x-a)^n$ with $c\neq0$ and $a\in\R\setminus\{0\}$.
\end{proposition}
\begin{proof}
	Multiplying $p$ by a scalar rescales its inverse reciprocally so that we may take $p$ monic. Set $u_k=p_k/\binom nk$. Since the roots are nonzero and have a common sign, all $u_k$ are nonzero and $u_{k-1}u_{k+1}>0$. Newton's inequalities \cite{Wagner1977} give $u_k^2\ge u_{k-1}u_{k+1}$ for $1\le k<n$. If the inverse has real zeros, apply the same inequalities to its normalized coefficients $1/u_k$ from \eqref{eq:multinverse}. This gives the reverse inequality. Hence all ratios $u_k/u_{k-1}$ have the same value $r$, and $p=u_0(1+rx)^n$. Conversely, the inverse of $c(x-a)^n$ is $c^{-1}(x-1/a)^n$ by \eqref{eq:multinverse}.
\end{proof}

For polynomials with simple positive zeros, a weaker form of this statement is \cite[Corollary~2.18]{MFMPhyper}. Proposition~\ref{prop:multrealinverse} plays for $\muls_n$ the role that Proposition~\ref{prop:addrealinverse} plays for $\adds_n$.

\begin{corollary}[Twists of $\muls_n$ with a unit in $\mathcal S_n$]\label{cor:multrealtwists}
	Let $n\ge2$, and let $u\in\mathcal S_n$ with $u(0)\neq0$. Then all the coefficients of $u$ are nonzero, so that $(x\partial_x,u)$ is a cyclic pair, and:
	\begin{enumerate}[label=\textup{(\roman*)},topsep=2pt,itemsep=2pt]
		\item $(x-1)^n\conv_{x\partial_x,u}(x-1)^n=u^{\muls_n(-1)}$. Hence, unless $u=c\,(x-a)^n$ with $c\neq0$ and $a\in\R\setminus\{0\}$, no class of real-rooted polynomials that contains $(x-1)^n$ is closed under $\conv_{x\partial_x,u}$.
		\item The class $\mathcal S_n$ is closed under $\conv_{x\partial_x,u}$ if and only if $u=c\,(x-a)^n$ with $c\neq0$ and $a\in\R\setminus\{0\}$. In that case,
		\[
		\bigl(p\conv_{x\partial_x,u}q\bigr)(x)=c^{-1}a^{-n}\,\bigl(p\muls_nq\bigr)(ax), \qquad p,q\in\P_n .
		\]
	\end{enumerate}
\end{corollary}
\begin{proof}
	The zeros of $u$ are nonzero and have the same sign, so its coefficients are nonzero. Hence $u$ is $\muls_n$-invertible and cyclic for $x\partial_x$ (Proposition~\ref{prop:twisting}). Since $(x-1)^n$ is the identity of $\muls_n$, \eqref{eq:twisting} gives the identity in \textup{(i)}, and by Proposition~\ref{prop:multrealinverse} the polynomial $u^{\muls_n(-1)}$ is real-rooted only if $u=c\,(x-a)^n$. This proves \textup{(i)} and, because $(x-1)^n\in\mathcal S_n$, the necessity in \textup{(ii)}. Conversely, if $u=c\,(x-a)^n$, then $u^{\muls_n(-1)}=c^{-1}(x-1/a)^n$, and \eqref{eq:twisting} and \eqref{eq:multdilation} give the displayed formula. The class $\mathcal S_n$ is closed under $\muls_n$ \cite[\S5.5]{RS} and under the real dilations $x\mapsto ax$, $a\neq0$.
\end{proof}

The analogy with the additive case is now precise. Among real-rooted polynomials of degree $n$, the ones with a real-rooted additive inverse are the powers of a real linear factor, up to a scalar. For the multiplicative inverse the same conclusion holds within $\mathcal S_n$ when the roots are nonzero. The corresponding twists act by translation in the first case and dilation in the second.

\begin{remark}[$\boxtimes_{n,\mfq}$ does not preserve real-rootedness]\label{cor:qmultnotclosed}
	Let $n\ge2$. The unit $\widetilde u_\mfq\in\mathcal S_n^+$ has the distinct nonzero zeros $1,\mfq,\dots,\mfq^{n-1}$, and $\boxtimes_{n,\mfq}=\conv_{x\partial_x,\widetilde u_\mfq}$ (Corollary~\ref{cor:qmulttwist}). Hence, by Corollary~\ref{cor:multrealtwists}\textup{(i)} and \eqref{eq:multinverse}, the polynomial
	\[
	(x-1)^n\boxtimes_{n,\mfq}(x-1)^n=\widetilde u_\mfq^{\,\muls_n(-1)} =\sum_{k=0}^n\binom nk^{2}\frac{x^k}{[x^k]\widetilde u_\mfq}
	\]
	is not real-rooted; for $n=2$ it is $\mfq\,x^2-\frac{4\mfq}{1+\mfq}\,x+1$, with discriminant $-4\mfq(1-\mfq)^2/(1+\mfq)^2<0$. Thus neither $\mathcal S_n$ nor any other class of real-rooted polynomials that contains $(x-1)^n$ is closed under $\boxtimes_{n,\mfq}$. This does not concern the class suggested by the unit, the polynomials with positive zeros and logarithmic mesh at least $\mfq^{-1}$ (see \cite{KSV}), since $\lmesh\bigl((x-1)^n\bigr)=1$.
\end{remark}

For $\mathcal A=\P_n^{*}(\R)$, Corollary~\ref{cor:qmulttwist} provides the acting class $\widetilde u_\mfq\muls_n\mathcal S_n$.

\medskip

\emph{The two discrete analogs.}

Proposition~\ref{prop:varumbral} gives preservation theorems for the transported classes; the two units show that these classes are of a different nature in the two cases.

\begin{proposition}[The unit of the adjoint construction]\label{prop:unitanotreal}
	The monic polynomial $P_n:=n!\,e^{(a)}_n$ has the generating function $\sum_{n\ge0}P_n(x)\,t^n/n!=\ee^{-t}(1-t)^{-x-1}$, and
	\[
	P_n(x)=x^n+\frac{n(n-1)}{2}\,x^{n-1}+\frac{n(n-1)(3n^2-7n+14)}{24}\,x^{n-2}+\cdots .
	\]
	If $\zeta_1,\dots,\zeta_n$ are its zeros and $\bar\zeta=-\frac{n-1}2$ is their mean, then
	\begin{equation}\label{eq:unitavariance}
		\sum_{j=1}^n(\zeta_j-\bar\zeta)^2=\frac{n(n-1)(n-11)}{12}.
	\end{equation}
	In particular, $e^{(a)}_n$ has non-real zeros for $2\le n\le11$.
\end{proposition}
\begin{proof}
	By \eqref{eq:ex14unit}, $\sum_nP_n\,t^n/n!=\ee^{-t}\sum_k(x+1)_k\,t^k/k!=\ee^{-t}(1-t)^{-x-1}$. Write $(x+1)_k=x^k+\sigma_1(k)x^{k-1}+\sigma_2(k)x^{k-2}+\cdots$, where $\sigma_1(k)=\binom{k+1}2$ and $\sigma_2(k)=\frac1{24}k(k+1)(k-1)(3k+2)$ are the first two elementary symmetric functions of $1,\dots,k$. The terms $k=n,n-1,n-2$ of \eqref{eq:ex14unit} give
	\[
	[x^{n-1}]P_n=\sigma_1(n)-n, \qquad [x^{n-2}]P_n=\sigma_2(n)-n\,\sigma_1(n-1)+\tbinom n2,
	\]
	which are the stated coefficients; denote them by $A$ and $B$. Then $\bar\zeta=-A/n$ and $\sum_j(\zeta_j-\bar\zeta)^2=\sum_j\zeta_j^2-n\bar\zeta^2=A^2-2B-A^2/n$, which is \eqref{eq:unitavariance}. For real zeros the left-hand side of \eqref{eq:unitavariance} is nonnegative, and it vanishes only if $P_n=(x-\bar\zeta)^n$; this excludes $2\le n\le10$, and also $n=11$, since $P_{11}(-5)=-12585\neq0$.
\end{proof}

The first two examples are $P_2=x^2+x+1$ and $P_3=x^3+3x^2+5x+2$. Their numbers of real zeros are zero and one, respectively. Thus, for $2\le n\le11$, the class $V(\mathcal S_n)$ is closed under $\conv^{(a)}_n$ and contains its unit, but it is not a class of real-rooted polynomials, and by Propositions~\ref{prop:unittest} and~\ref{prop:stabiliser} no real-rooted class satisfies the hypotheses of the unit test or is a full stabilizer for $\conv^{(a)}_n$. Since a real affine substitution $x\mapsto ax+b$ preserves real-rootedness and a conjugating map sends the unit to the unit, no such substitution conjugates $\conv^{(a)}_n$ to $\conv^{(b)}_n$ for these $n$, although the node sets $\{k+1\}$ and $\{-k\}$ are related by $z\mapsto1-z$: the two constructions are formal adjoints of one another; they are linearly conjugate by Proposition~\ref{prop:varumbral}\textup{(iii)}, and they have different zero geometry. For $n\ge12$ the right-hand side of \eqref{eq:unitavariance} is positive. One can continue the check in exact arithmetic: the generating function gives $P_0=1$, $P_1=x$, and $P_{n+1}=(x+n)P_n+nP_{n-1}$. Counting the distinct real zeros by Sturm's rule gives fewer than $\deg(P_n/\gcd(P_n,P_n'))$ for each $12\le n\le40$. An argument for all $n\ge2$ remains open here.

\begin{remark}[The unit of the direct construction]\label{rem:charliermesh}
	Here the unit is a Charlier polynomial for the Poisson weight with parameter $1$. Its zeros are positive, and for $n\ge2$ their ordinary spacing exceeds one. See also \cite{AreaDimitrovGodoyPaschoa2013}. There is a short way to see this here. For $a>0$ put $Q_n(x)=(-a)^n C_n(x;a)$. The definition of $C_n$ in Example~\ref{example:discretemult} gives $\sum_{n\ge0}Q_n(x)t^n/n!=\ee^{-at}(1+t)^x$, whence
	\[
	Q_{n+1}(x)=x Q_n(x-1)-a Q_n(x).
	\]
	Start with $Q_1(x)=x-a$. If $0<r_1<\cdots<r_n$ are the zeros of $Q_n$, spaced more than one apart, the recurrence gives opposite signs for $Q_{n+1}$ at the ends of each interval $(0,r_1)$ and $(r_j+1,r_{j+1})$, $1\le j<n$. Also $Q_{n+1}(r_n+1)<0$ and $Q_{n+1}$ is monic. The $n+1$ zeros are therefore found one in each of these intervals and in $(r_n+1,\infty)$. This proves the spacing by induction.

	Even this strict spacing does not identify the transported class of Proposition~\ref{prop:varumbral}, and neither does any lower bound on the mesh. For $p=(x-a)(x-a-d)$ with $a,d>0$ we have $\mesh(p)=d$, while $U^{-1}p=x^2+(1-2a-d)\,x+a(a+d)$ has discriminant $(d-1)^2-4a$, and hence nonreal zeros as soon as $a>(d-1)^2/4$; for instance, $p=(x-1)(x-3)$ gives $U^{-1}p=x^2-3x+3$. An intrinsic description of $U(\mathcal S_n)$ and $U(\P_n^*(\R))$ in terms of zeros remains open here.
\end{remark}

\medskip

\emph{Classical orthogonal polynomials.} For the Jacobi and Laguerre convolutions, the effect of the identification with $\muls_n$ on zeros is a separate question. For the Hermite convolution $\conv_n$ of Example~\ref{example:hermite}, the conjugating map is explicit: by Lemma~\ref{lem:transporttwist}\textup{(i)}, \eqref{eq:conjpair} and \eqref{eq:modelpreservation}, for every $\tau$,
\[
\mathcal A_\tau\conv_n\mathcal B_\tau\subseteq\mathcal A_\tau, \qquad \mathcal A_\tau:=\mathcal G_\tau\bigl(\P_n^{*}(\R)\bigr), \quad \mathcal B_\tau:=\mathcal G_\tau(\mathcal S_n).
\]
For $\tau>0$ we have $\mathcal A_\tau\subsetneq\P_n^{*}(\R)$ when $n\ge2$ ($x^n\notin\mathcal A_\tau$), so this is a preservation theorem for a proper subclass of the real-rooted polynomials, with hypotheses imposed on $\mathcal G_{-\tau}p$ and $\mathcal G_{-\tau}q$. For $n\ge2$ the unit, whose zeros $1+\sqrt\tau\,\xi_j$ are simple, is interior to the real-rooted class. It lies on the boundary of $\mathcal B_\tau$: its preimage is $(x-1)^n/n!$, a boundary point of $\mathcal S_n$. The inclusion for the transported classes holds also for $\tau<0$, when $\mathcal A_\tau$ contains polynomials with nonreal zeros for $n\ge2$.

\section*{Acknowledgements}

The first author was partially supported by MICIU/AEI/10.13039/501100011033 of Spain, grant PID2025-170285NB-I00, as well as by Junta de Andaluc\'{\i}a, Spain (through the research group FQM-229 and Instituto Interuniversitario Carlos I de F\'{\i}sica Te\'orica y Computacional). The third author was partially supported by the AMS-Simons Travel Grant. The fourth author was supported by the grant KAW 2023.0216 from the Knut and Alice Wallenberg Foundation.

\section*{AI Use Declaration}

This project originated, and its central mathematical ideas and results were developed, before the recent widespread use of generative AI in mathematical research. During the final stages of manuscript preparation, the authors used ChatGPT (OpenAI; models 6.1 and 6.2) and Claude (Anthropic; models Opus~5.5 and Fable~5.2) as auxiliary tools for brainstorming, numerical exploration and verification of conjectures, assistance with drafting, and checking mathematical arguments. Several parts of the manuscript were also reviewed with the aid of these tools for typographical errors, notational inconsistencies, and expository issues.

The most substantial AI-assisted work concerned calculations and examples in Section~\ref{sec:examples1} and the organization and presentation of the Introduction. All AI-assisted mathematical arguments, calculations, and textual revisions were independently reviewed by the authors, who take full responsibility for the correctness and content of the manuscript.

 \end{document}